\documentclass[a4paper,11pt]{article}
\usepackage{geometry}
\usepackage[numbers,sort&compress]{natbib}
\usepackage{amsmath,amssymb,amsthm,mathtools}
\usepackage{amsfonts,bm,mathrsfs}
\usepackage{graphicx,subcaption,booktabs,multirow,float}
\usepackage[shortlabels]{enumitem}
\usepackage{microtype,xcolor,placeins}
\usepackage{url,hyperref,bookmark}
\newcommand{\cref}[1]{\autoref{#1}}

\usepackage{indentfirst}
\mathtoolsset{showonlyrefs}
\AtBeginDocument{
  \setlength{\abovedisplayskip}{8pt plus 2pt minus 2pt}
  \setlength{\belowdisplayskip}{8pt plus 2pt minus 2pt}
  \setlength{\abovedisplayshortskip}{0pt}
  \setlength{\belowdisplayshortskip}{4pt}
}
\usepackage[numbers,sort&compress]{natbib}
\theoremstyle{plain}
\newtheorem{theorem}{Theorem}[section]
\newtheorem{proposition}[theorem]{Proposition}
\newtheorem{lemma}[theorem]{Lemma}
\newtheorem{corollary}[theorem]{Corollary}
\theoremstyle{definition}
\newtheorem{definition}[theorem]{Definition}
\newtheorem{assumption}[theorem]{Assumption}
\theoremstyle{remark}
\newtheorem{remark}[theorem]{Remark}

\newif\ifshowchanges
\showchangesfalse
\ifshowchanges
  \DeclareRobustCommand{\rev}[1]{\textcolor{blue}{#1}}
\else
  \DeclareRobustCommand{\rev}[1]{#1}
\fi
\title{Numerical Propagation of Chaos in a Stochastic\\
Interacting Particle-Field Method for the 3D\\
Parabolic-Parabolic Keller-Segel System}
\newcommand{\email}[1]{\href{mailto:#1}{\nolinkurl{#1}}}
\author{Liangcai Huang\thanks{Division of Mathematical Sciences, School of
Physical and Mathematical Sciences, Nanyang Technological University,
21 Nanyang Link, Singapore 637371 (\email{lhuang037@e.ntu.edu.sg}).}
\and Zhongjian Wang\thanks{Corresponding author. Division of Mathematical
Sciences, School of Physical and Mathematical Sciences, Nanyang
Technological University, 21 Nanyang Link, Singapore 637371
(\email{zhongjian.wang@ntu.edu.sg}).}
\and Jack Xin\thanks{Department of Mathematics, University of California
at Irvine, Irvine, CA 92697, USA (\email{jack.xin@uci.edu}).}
\and Zhiwen Zhang\thanks{Department of Mathematics, The University of
Hong Kong, Pokfulam Road, Hong Kong SAR, P.R. China; Materials Innovation
Institute for Life Sciences and Energy (MILES), HKU-SIRI, \mbox{Shenzhen 518045}, P.R. China (\email{zhangzw@hku.hk}).}}
\date{\today}
\hypersetup{
  pdftitle={Numerical Propagation of Chaos in a Stochastic Interacting Particle-Field Method for the 3D Parabolic-Parabolic Keller-Segel System},
  pdfauthor={Liangcai Huang, Zhongjian Wang, Jack Xin, Zhiwen Zhang},
  pdfkeywords={Fully parabolic Keller-Segel system, stochastic interacting particle-field algorithm, convergence analysis, propagation of chaos, singular PDE systems}
}

\makeatletter
\let\originalfnsymbol\@fnsymbol
\renewcommand*{\@fnsymbol}[1]{\ensuremath{\originalfnsymbol{#1}}}
\makeatother
\begin{document}
\maketitle

\begin{abstract}
\setlength{\parindent}{2em}
\hspace*{\dimexpr\parindent-\itemindent\relax}%
We analyze the stochastic interacting particle-field (SIPF) method for the three-dimensional (3D) parabolic-parabolic Keller-Segel system on a periodic domain. The method couples Brownian particles with a Fourier approximation of the chemical field and retains the singular Yukawa interaction without additional kernel mollification. Assuming that the exact solution is sufficiently smooth on a fixed time interval, we derive bounds on the mean particle-position error and the expected $C^1$-error of the chemical field. Under explicit conditions on the Fourier resolution and the particle number, we prove first-order convergence in
time and establish the quantitative propagation of chaos. In particular, a sufficient particle count grows at most polynomially in the Fourier resolution and the number of time steps. The analysis relies on an intermediate discrete mean-field system to separate deterministic discretization errors from finite-particle fluctuations. A key ingredient is the combination of conditional Gaussian smoothing and local particle concentration estimates to control the singular interaction. Together with a stability estimate for the chemical history that incurs only a logarithmic loss in the time step, these estimates allow us to close the error recursion through stopping-time localization and an Osgood-type growth bound. Finally, numerical experiments illustrate the convergence rates and investigate the dependence of blow-up behavior on the initial mass.
\end{abstract}

\noindent\textbf{Keywords:} {Fully parabolic Keller-Segel system, stochastic interacting particle-field algorithm, convergence analysis, propagation of chaos, singular PDE systems.}

\noindent\textbf{MSC 2020:} {35K51, 65C05, 65M12, 65M75, 65T50.}

\section{Introduction}
Chemotaxis is the directed motion of cells along the gradient of a chemical signal that, in many situations, is produced by the cells themselves. Two mechanisms then compete: diffusion disperses the
population, whereas the drift along the chemical gradient promotes aggregation. The classical models of Patlak \cite{patlak1953random} and
of Keller and Segel \cite{keller1970initiation} describe this
competition. In this paper, we consider the
3D parabolic-parabolic (fully parabolic)
Keller-Segel system
\begin{equation}\label{ks_system}
\begin{split}
\rho_t&=\nabla\cdot(\mu\nabla\rho-\chi\rho\nabla c),\\
\epsilon c_t&=\Delta c-k^2c+\rho,
\quad \mathbf{x}\in\mathbb T_L^3,\quad t\in[0,T],
\end{split}
\end{equation}
where $\mathbb T_L^3=\mathbb R^3/(L\mathbb Z^3)$ is the periodic domain,
$\rho$ and $c$ denote the population density and chemical
concentration, and $\mu,\chi,\epsilon,k>0$ are the diffusion,
chemotactic sensitivity, chemical relaxation, and degradation
parameters, respectively. When $\epsilon=0$, the chemical field adjusts
instantaneously to the density, and \eqref{ks_system} reduces to the
parabolic-elliptic system. For $\epsilon>0$, $c(t)$ depends on the whole history of $\rho$ up to
time $t$, introducing a memory effect that is central to the developing computational algorithms and their analysis later.

It is well known that the competition between diffusion and attraction
can produce sharply concentrated densities and, in suitable regimes,
finite-time blow-up \cite{blanchet2006two,Winkler2013Blowup}. Blow-up criteria and profiles remain incompletely understood for the 3D fully parabolic system \cite{wang2025novel}, and numerical simulation has become an important
tool for resolving aggregation and investigating the approach to
singularities. Many mesh-based methods have been developed for this
purpose. They discretize the density and the chemical field by finite
differences, finite volumes, or finite elements, and are designed to
preserve positivity, mass, or energy dissipation; examples include
high-order positivity-preserving schemes \cite{chertock2018high},
bound-preserving energy-dissipative time discretizations
\cite{shen2020unconditionally}, conservative schemes that preserve the
quasi-static limit \cite{liu2018positivity}, finite element methods for
the 2D parabolic-elliptic system \cite{ChenLiuShen2022},
and difference-potential methods on irregular 3D domains
\cite{EpshteynXia2019}. The accuracy of these methods depends on resolving the localized peaks that form during
aggregation. Near blow-up, however, resolving increasingly narrow peaks on a fixed mesh is costly, especially
in three dimensions.

As an alternative to the Eulerian discretizations mentioned above,
particle methods represent the density by the empirical measure of
interacting particles. The computational particles then accumulate
automatically where the density concentrates, and positivity and mass
conservation hold by construction. For the parabolic-elliptic system,
the chemical field at time $t$ is determined by the density at the same
instant, and the particle drift reduces to an instantaneous pair
interaction with a singular kernel. Convergence analyses in this setting
include regularized stochastic particle methods
\cite{havskovec2009stochastic,havskovec2011convergence} and random
particle blob methods with mollified Newtonian interactions
\cite{liu2017random}; in both cases, the singularity is removed by a
regularization parameter that tends to zero as the number of particles
grows. It is important to note that these methods do not extend directly
to the fully parabolic system. For the fully parabolic system, eliminating the chemical field leads
to a drift that depends on past particle positions \cite{wang2025novel}.
Stevens \cite{stevens2000derivation} derived this system as a limit of
moderately interacting particles. Fatkullin \cite{fatkullin2012study}
coupled stochastic particles to a finite-difference approximation
of the chemical field.
In \cite{wang2025novel}, we introduced the stochastic interacting
particle-field (SIPF) method to avoid storing the particle history. An implicit Euler step for the chemical
equation yields a one-step recursion for the particles and the Fourier
coefficients of the field. The field carries the memory of the system,
so the cost per step does not grow with time. The random-batch variant
SIPF-r admits high-probability convergence estimates under regularity
and numerical boundedness assumptions \cite{HuWangXinZhang2026SIPFr}.
Here we derive error
bounds in expectation without assuming a priori bounds on the numerical
solution.

Since the SIPF particles interact through their empirical measure, a second question arises beyond convergence: do finitely many numerical particles become independent in the limit? This property is known as propagation of chaos (PoC) \cite{Sznitman1991}.
As an illustration, we consider a simplified system
$\mathrm dX_t^{p}=\frac1P\sum_{q\ne p}K(X_t^{p}-X_t^{q})\,\mathrm dt
+\sqrt{2\mu}\,\mathrm dW_t^p$, $p=1,\ldots,P$, on $\mathbb R^d$, with
an interaction kernel $K$, i.i.d.\ initial data of law $f_0$, and
Brownian motions independent of each other and of the initial data.
PoC states that
$\mathcal L(X_t^{1},\ldots,X_t^{\ell})\rightharpoonup f(t)^{\otimes\ell}$ as
$P\to\infty$ for every fixed $\ell$ and $t$, where $\mathcal L$ denotes
the law and $f(t)=\mathcal L(X_t)$ is the law of the nonlinear process
\begin{equation}\label{202610271}
 \mathrm dX_t=(K*f(t))(X_t)\,\mathrm dt+\sqrt{2\mu}\,\mathrm dW_t,
 \quad X_0\sim f_0 .
\end{equation}
In a synchronous coupling \cite{Sznitman1991}, each particle $X^p$ is paired
with a solution $\bar X^p$ of \eqref{202610271} driven by the same Brownian motion and
starting from the same position. For bounded Lipschitz $K$, Gronwall's inequality gives $\mathbb E\sup_{t\le T}|X_t^p-\bar X_t^p|\le CP^{-1/2}$
\cite{Sznitman1991}.

Returning to \eqref{ks_system}, the
target law is $f(t)=\rho(t)/M_0$ with 
$M_0=\int_{\mathbb T_L^3}\rho_0\,d\mathbf{x}>0$,
and the corresponding McKean–Vlasov process has drift $\chi\nabla c$, which depends on the history of $f$ through the chemical equation. 
However, the singular Keller-Segel interaction rules out a direct application
of the Lipschitz argument in \cite{Sznitman1991}. 
In this direction, Godinho and Qui\~ninao \cite{godinho2015propagation} established propagation of chaos for a 2D Keller-Segel model
with a less singular interaction kernel. Fournier and Jourdain \cite{FournierJourdain2017} analyzed the unregularized 2D particle system in a strongly subcritical regime, where particle collisions occur with positive probability. For the fully parabolic Keller-Segel system, whose particle drift involves a time-integrated kernel, Jabir, Talay, and
Toma\v{s}evi\'c \cite{JabirTalayTomasevic2018} established
a mean-field limit without smoothing in 1D. To handle the singularity of the Newtonian force, Liu and Yang
\cite{liu2019propagation} introduced a blob regularization with
a cut-off parameter of order $(\ln P)^{-1/d}$ and employed
the Osgood lemma to exploit the log-Lipschitz continuity of
the mean-field drift. In a related setting, Carrillo, Choi, and Salem
\cite{CarrilloChoiSalem2019} established quantitative propagation
of chaos for the Vlasov-Poisson-Fokker-Planck system with
a polynomial cut-off. More recently, Bresch, Jabin, and Wang
\cite{BreschJabinWang2023} proved a quantitative mean-field
limit for the 2D Patlak-Keller-Segel system
in the subcritical regime without regularization, using a
modulated free energy. For the 2D fully parabolic Keller-Segel system, Fournier and Toma\v{s}evi\'c \cite{FournierTomasevic2023}
established a mean-field limit for a singular non-Markovian
particle system under a small-sensitivity condition.
While these studies have substantially advanced the mean-field
analysis of singular particle systems, they concern \emph{continuous-time}
dynamics. For fully discrete particle methods, an additional
difficulty arises from the interplay between finite-particle
and discretization errors. Of particular interest is how the
number of particles should grow as the time step decreases
and the spatial resolution increases.

In discrete time, Vuckovic \cite{Vuckovic2026} established quantitative PoC for nonlinear Markov chains very recently, with an
application to the Euler-Maruyama discretization of
McKean-Vlasov diffusions \cite{BossyTalay1997}.
The analysis relies on the Lipschitz continuity of the
one-step evolution map on probability measures, together with
moment bounds and Wasserstein estimates for empirical measures
\cite{FournierGuillin2015}.
Similar Lipschitz arguments
have been employed in the analysis of Feynman-Kac particle models \cite{DelMoral2004},
McKean-Vlasov particle systems \cite{BolleyGuillinVillani2007}, random
batch methods \cite{jin2020random,cai2024convergence}, and
chemotaxis-type models with smooth interaction kernels
\cite{BudhirajaDelMoralRubenthaler2013,BudhirajaFan2017}. For the SIPF considered in this work, the
singularity of the Yukawa force precludes a uniform Lipschitz bound on
the pair interaction. Moreover, the chemical field carries the influence
of all past empirical measures into the next particle update.
Singular kernels
in discrete time were treated by Cazacu \cite{Cazacu2026}, who analyzed
Euler-Maruyama particle approximations of nonlinear Fokker-Planck
equations with singular convolution kernels and obtained convergence
rates that are polynomial in the particle number and the time step for
the mollified empirical measure and the one-particle density. The proposed scheme in \cite{Cazacu2026} is different from an SIPF algorithm in practice: it uses a particle-number-dependent mollifier and a
bounded, smooth cut-off of the drift, calibrated to leave the limiting
drift unchanged, and its interaction is an instantaneous convolution on
$\mathbb R^d$ rather than a coupled, time-dependent chemical field.

In this paper, we analyze the SIPF method on the periodic
domain $\mathbb T_L^3$. The following regularity assumption on
the continuous-time solution suffices for our analysis of the discrete scheme.

\begin{assumption}\label{assump1}
    Fix $\epsilon>0, k>0$, and an integer $r \geq 3$. Assume $\rho(\mathbf x,0) \geq 0, M_0=\int_{\mathbb{T}_L^3} \rho(\mathbf x,0)d\mathbf{x}>0$, and that the periodic Keller-Segel system \eqref{ks_system} has a classical solution on $[0, T]$ satisfying
\begin{equation*}
\sup _{0 \leq t \leq T}  (\|\rho(t)\|_{H^{r+4}}+\|c(t)\|_{H^{r+6}})<\infty .
\end{equation*}
\end{assumption}

The proof uses an intermediate discrete mean-field system whose
particles are independent. Comparing this system with the
Keller-Segel solution isolates the time and spatial discretization
errors, which are controlled by consistency and stability estimates
for the density and field. We then compare SIPF with this intermediate
system to estimate the finite-particle error.

The main difficulty is that two nearby particles can exert a large
force on each other. To handle this singularity, we first average
over the latest Brownian increments, a procedure we call \emph{Gaussian
smoothing}. However, a direct estimate deteriorates as the time step
decreases. To avoid this loss, we exploit the spatial decay of the
Gaussian and estimate the number of intermediate particles within
distance $O(\sqrt{\delta t})$ of each point before adding these
increments (Lemmas~\ref{lem:kernel} and~\ref{lem:concentration}),
which yields a log-Lipschitz bound for the force error up to a
stopping time.
Meanwhile, diffusion in the chemical equation limits the
accumulation of past errors to a logarithmic factor
(Lemma~\ref{lem:memory}). Combining this estimate with the
log-Lipschitz bound for the force error, we obtain a nonlinear
error recursion, which we control by an Osgood comparison. Estimating the probability of
stopping yields the unconditional error bounds in
Proposition~\ref{prop:particle-final}. Together with the estimates
for the intermediate system, these bounds lead to the following
theorem.

\begin{theorem}[Full convergence and numerical propagation of chaos]\label{main_thm}
Suppose Assumption~\ref{assump1} holds. There exists a constant
$C_B\ge1$, depending only on $\mu$, $\chi$, $\epsilon$, $k$, $L$,
$r$, $T$, $M_0$, and the solution bound in Assumption~\ref{assump1},
with the following property. Let $n_T\in\mathbb N$, set
$\delta t=T/n_T$ and $\beta=(k^2+\epsilon/\delta t)^{1/2}$, and let
$H\ge2$ be the even number of Fourier indices retained in each
coordinate direction. Assume that
\begin{align}
 &\delta t^{-1/2}\mathscr D_{H,\delta t}\le 1/{(4C_B)},
 \quad
 \Theta_{H,\beta}:=\left({\beta L}/{H}\right)^{1/2}\log^3(2H)\le1,\qquad \text{where} \label{202612101} \\ 
    &\mathscr{D}_{H, \delta t}:= \delta t+H^{-3}  +\frac{\epsilon L^2}{\delta t H^2}\Big(1+\log \Big(1+\frac{H}{\beta L}\Big)\Big).\label{202611174}
\end{align}
Let $P\in\mathbb N$ satisfy $P\ge C_*\beta^{3/\alpha_T}$, where
\begin{equation}\label{202612042}
     \alpha_T=e^{-2C_BT},\quad
 C_*=8k^{\,3-3/\alpha_T}
          \exp\big(6(\alpha_T^{-1}-1)\big),\quad
 c_B={3}/{(8C_B)}.
\end{equation}
Then, for the SIPF particles in
\eqref{202609143}-\eqref{202610251} and the solutions of
\eqref{2026073010}, we have
\begin{subequations}
\begin{align}
 &\max_{n\delta t\le T}\frac1P\sum_{p=1}^P
       \mathbb E|\widetilde{ X}_{t_n}^p- X^p(t_n)|
 \le C\Big(\mathscr D_{H,\delta t}
       +\frac{\beta^6}{P^{\alpha_T/3}}+\beta^7e^{-c_BP/\beta^3}\Big),
       \label{202612102}\\
 &\max_{n\delta t\le T}\mathbb E\|\widetilde c_n-c(t_n)\|_{C^1}
 \le C\Big(\mathscr D_{H,\delta t}+\frac{H^3\beta^4}{P^{\alpha_T/3}}+\frac{H^2}{P^{1/2}}+H^3\beta^5e^{-c_BP/\beta^3}\Big).
       \label{202612103}
\end{align}
\end{subequations}
Moreover, for $1\le\ell\le P$,
\begin{equation}\label{202612104}
\begin{aligned}
 &\max_{n\delta t\le T}W_1^{(\ell)}\big(
  \mathcal L([\widetilde{ X}_{t_n}^1]_L,\ldots,[\widetilde{ X}_{t_n}^{\ell}]_L),
                      (\rho(t_n)/M_0)^{\otimes\ell}\big)\\
 &\quad\le C\ell\big(\mathscr D_{H,\delta t}
       +\beta^4P^{-\alpha_T/3}+\beta^5e^{-c_BP/\beta^3}\big).
\end{aligned}
\end{equation}
The metric $W_1^{(\ell)}$ is defined in \eqref{eq:W1}. The constant $C$
is independent of $P,H,\delta t,\ell$.
\end{theorem}
 The proof is
given in Subsection~\ref{sec:proof-main}. Corollary~\ref{cor:polynomial} gives explicit sufficient choices for
first-order convergence in $\delta t$: $H$ grows like
$\beta L\,\delta t^{-\eta}$ with $\eta>1/2$, and $P$ grows polynomially
in $\delta t^{-1}$. For each fixed $\ell$, \eqref{202612104}
then gives convergence of the $\ell$-particle marginal to the product
law, uniformly over the grid times in $[0,T]$.

The rest of the work is organized as follows.
Section~\ref{sec:sipf} describes the SIPF method and introduces an intermediate system for which we state error estimates and uniform
regularity bounds. Section~\ref{sec:reference-continuous} details Gaussian smoothing,
a stopping time argument, and an Osgood comparison to control the finite-particle error and complete the proof of Theorem~\ref{main_thm}. Section~\ref{numerical} presents numerical experiments, and
Section~\ref{con} concludes the paper.
\rev{We defer the more straightforward proofs, including that of Corollary~\ref{cor:polynomial}, as well as the details of the
numerical implementation, to the Supplementary Materials.}

\section{The SIPF method and its intermediate system}\label{sec:sipf}
In this section, we briefly review the SIPF method of \cite{wang2025novel} and fix the notation. We then introduce an intermediate system and analyze its convergence to the continuous-time system \eqref{ks_system}. \rev{To keep our focus on the numerical PoC, we leave the proof of these convergence results to section \ref{sm:intermediateproofs} of the Supplementary Materials.}

\subsection{The SIPF method}\label{202612192}
For $\mathbf{x} \in \mathbb{R}^3$, let $[\mathbf{x}]_L \in [-L/2, L/2)^3$ denote
the unique point with $\mathbf{x} - [\mathbf{x}]_L \in L\mathbb{Z}^3$; thus
$\mathbf{x}$ and $[\mathbf{x}]_L$ represent the same point of $\mathbb{T}_L^3$.
We store particle positions in $\mathbb{R}^3$, and evaluate
periodic functions at their representatives, writing
$f(\mathbf{x}) := f([\mathbf{x}]_L)$. The periodic distance is
$d_{\mathbb{T}_L^3}(\mathbf{x}, \mathbf{y}) := |[\mathbf{x} - \mathbf{y}]_L|$.
For $\ell \ge 1$ and $\mathbf{X} = (\mathbf{x}_1, \ldots, \mathbf{x}_\ell)$,
$\mathbf{Y} = (\mathbf{y}_1, \ldots, \mathbf{y}_\ell)$ with
$\mathbf{x}_j, \mathbf{y}_j \in \mathbb{R}^3$, we equip
$(\mathbb{T}_L^3)^\ell$ with the product metric
$d_\ell(\mathbf{X}, \mathbf{Y}) := \sum_{j=1}^{\ell}
    d_{\mathbb{T}_L^3}(\mathbf{x}_j, \mathbf{y}_j)$,
and write $W_1^{(\ell)}$ for the associated $1$-Wasserstein distance,
\begin{equation}\label{eq:W1}
  W_1^{(\ell)}(\mu, \nu) := \inf_{\pi \in \Pi(\mu, \nu)}
    \int_{(\mathbb{T}_L^3)^\ell \times (\mathbb{T}_L^3)^\ell}
    d_\ell(\mathbf{X}, \mathbf{Y})\, \pi(d\mathbf{X}, d\mathbf{Y}),
\end{equation}
where $\Pi(\mu, \nu)$ is the set of couplings of $\mu$ and $\nu$.

Unless indicated otherwise, norms are over
$\mathbb T_L^3$. For $1\le q<\infty$, the Lebesgue norms are
$
 \|f\|_{L^q}=(\int_{\mathbb T_L^3}|f(\mathbf x)|^q\,d\mathbf x)^{1/q}$ and $
 \|f\|_{L^\infty}=\operatorname*{ess\,sup}_{\mathbf x\in\mathbb T_L^3}|f(\mathbf x)|$.
With the Fourier convention
\begin{equation}\label{eq:fourier-convention}
 \omega_{\mathbf j}=\frac{2\pi\mathbf j}{L},\quad
 \mathcal F_{\mathbf j}[f]=\frac1{L^3}\int_{\mathbb T_L^3}
                  f(\mathbf x)e^{-i\omega_{\mathbf j}\cdot\mathbf x}\,d\mathbf x,
 \quad\mathbf j\in\mathbb Z^3,
\end{equation}
the Sobolev norm and inner product are given by
\begin{equation}\label{eq:sobolev-norms}
 \|f\|_{H^s}^2
  =L^3\sum_{\mathbf j\in\mathbb Z^3}
       (1+|\omega_{\mathbf j}|^2)^s|\mathcal F_{\mathbf j}[f]|^2,\quad
 \langle f,g\rangle_{H^s}
  =L^3\sum_{\mathbf j\in\mathbb Z^3}
       (1+|\omega_{\mathbf j}|^2)^s
           \mathcal F_{\mathbf j}[f]\,\overline{\mathcal F_{\mathbf j}[g]}.
\end{equation}
For $1\le q\le\infty$ and integers $j\ge0$, we also use
$\|f\|_{W^{j,q}}=\sum_{|\gamma|\le j}\|\partial^\gamma f\|_{L^q}$ and $\|f\|_{C^1}=\|f\|_{L^\infty}+\|\nabla f\|_{L^\infty}$.

\textbf{\emph{Particle representation.}} Let $t_n = n\delta t$ for $0\le n\le n_T$. The density equation in \eqref{ks_system} admits
the stochastic differential equation
\begin{equation}\label{2026073010}
    dX_t^p
    =
    \chi\nabla c([X_t^p]_L,t)dt
    +
    \sqrt{2\mu}\,dW_t^p,
    \quad
    p=1,\ldots,P,
\end{equation}
where \(\{W_t^p\}_{p=1}^{P}\) are independent Brownian motions. We have $\mathcal{L}([X_t^p]_L)=\rho(t)/M_0$, where $\mathcal{L}$ denotes the law.
 The density $\rho$ at $t=t_n$ is approximated by the empirical particles $\{\widetilde{X}_{t_n}^p\}_{p=1:P}$, i.e.,
\begin{equation}\label{2026073012}
    {\rho}(t_n)\approx \frac{M_0}{P}\sum_{p=1}^P\delta(\mathbf{x}-[\widetilde{X}_{t_n}^p]_L):= \widetilde{\rho}_n,
\end{equation}
where $\delta(\cdot)$ is the Dirac measure. We set $\widetilde X_{t_0}^p=X^p(0)$, $p=1,\ldots,P$. 

\textbf{\emph{Chemical update.}} Let \(H\ge 2\) be an even field discretization parameter, and
\begin{equation}\label{eq:node_X}
    \mathcal H
    =
    \{
    \mathbf j=(j_1,j_2,j_3)\in\mathbb Z^3:
    - H/2\le j_\ell\le H/2-1, \ell=1,2,3
    \}.
\end{equation}
 The exact concentration $c(\mathbf{x},t)$ can be approximated by a truncated spatial Fourier series expansion as follows:
    \begin{equation}\label{eq:ex_c_fourier}
     c(\mathbf x,t_n) = \sum_{\mathbf j\in\mathbb{Z}^3}
    \alpha_{n;\mathbf j}
    e^{i\omega_{\mathbf j}\cdot\mathbf x}
    \approx \Pi_H c(\mathbf x,t_n):=
    \mathrm{Re}\sum_{\mathbf j\in\mathcal H}
    \alpha_{n;\mathbf j}
    e^{i\omega_{\mathbf j}\cdot\mathbf x},
\end{equation}
where $\omega_{\mathbf j}$ are defined in \eqref{eq:fourier-convention}. 

Initialize $\widetilde \alpha_{0;\mathbf{j}}=\mathcal{F}_{\mathbf{j}}[c_0]$ for $\mathbf{j}\in \mathcal{H}$, 
so that $\widetilde{c}_0=\Pi_H c_0$. 
 Given \(\widetilde\rho_n\) and \(\widetilde c_{n-1}\), the concentration
\(\widetilde c_n\) is updated by applying the implicit Euler method to
\eqref{ks_system}:
\begin{equation}\label{eq:c_ie}
    \epsilon(\widetilde c_n-\widetilde c_{n-1})/{\delta t}
    =
    \Delta\widetilde c_n
    -
    k^2\widetilde c_n
    +
    \Pi_H \widetilde\rho_n .
\end{equation}
Similar to \eqref{eq:ex_c_fourier}, we update the coefficients of $\widetilde c_n$. By \eqref{2026073012} and \eqref{eq:c_ie},
\begin{align}
\widetilde c_n &= \mathrm{Re}\sum_{\mathbf j\in\mathcal H}
    \widetilde\alpha_{n;\mathbf j}
    e^{i\omega_{\mathbf j}\cdot\mathbf x},\label{eq:c_fourier}\\
(
        1+
        \tfrac{\delta t}{\epsilon}
        (
            |\omega_{\mathbf j}|^2+k^2
        )
    )
    \widetilde\alpha_{n;\mathbf j}
    &=
    \widetilde\alpha_{n-1;\mathbf j}
    +
   \tfrac{\delta t}{\epsilon}
    \mathcal{F}_{\mathbf{j}}[\widetilde\rho_n],
    \quad
\mathcal{F}_{\mathbf{j}}[\widetilde\rho_n]
    =\frac{M_0}{PL^3}\sum_{p=1}^{P}
    e^{-i\omega_{\mathbf j}\cdot \widetilde X_{t_n}^p}.\label{eq:rhohat_empirical}
\end{align}

\textbf{\emph{Particle update.}} 
Denote $\beta^2=k^2+\epsilon/\delta t$ and define the periodic Yukawa kernel and force by
\begin{equation}\label{eq:green}
    Y_\beta^L(\mathbf x)=\sum_{\ell \in \mathbb{Z}^3} Y_\beta(\mathbf x+L \ell), \quad G_{\delta t}=\nabla Y_\beta^L,
\end{equation}
where \(Y_{\beta}= Y_{\beta}(\mathbf x)
    =
    \frac{e^{-\beta|\mathbf x|}}
    {4\pi|\mathbf x|}\) is the free-space Green's function of $-(\Delta-\beta^2)$. Thus 
\begin{equation}\label{202609142}
G_{\delta t} * f=\tfrac{\delta t}{\epsilon} \nabla R_{\delta t} f ,\quad R_{\delta t}=(I+\tfrac{\delta t}{\epsilon}A)^{-1},\quad A=-\Delta+k^2,
\end{equation}
    where $*$ is the spatial convolution operator. Then we derive from \eqref{eq:c_ie} that
\begin{equation}\label{eq:c_green}
    \widetilde c_n
    =
    Y_{\beta}^L
    *
    (
        {\epsilon}\widetilde c_{n-1}/{\delta t}
        +
        \Pi_H\widetilde\rho_n 
    )=R_{\delta t}\widetilde c_{n-1}+ \Pi_H Y_{\beta}^L *\widetilde\rho_n .
\end{equation}
In the gradient of \eqref{eq:c_green},
$\nabla\widetilde c_n
    =
    G_{\delta t}
    *
    (
        {\epsilon}\widetilde c_{n-1}/{\delta t}
        +
        \Pi_H\widetilde\rho_n
    )$. For the current interaction it replaces the projected source $\Pi_H\widetilde \rho_n$ by the empirical measure and excludes the particle’s own contribution. At $\widetilde X_{t_n}^p$ this gives
\begin{equation}\label{eq:pairwise_interaction}
\frac{M_0}{P}\sum_{q\ne p}
 G_{\delta t}(\widetilde X_{t_n}^p-\widetilde X_{t_n}^q).
\end{equation}
The history term
$G_{\delta t}*(\epsilon\widetilde c_{n-1}/\delta t)$ is computed by the shifted midpoint rule
\begin{equation}\label{202609304}
 \mathcal{Z}_H=\{(\mathbf{j}+\tfrac12\mathbf{1})L/H:\ \mathbf{j}\in \mathcal{H}\},
\end{equation}
with $\mathcal H$ from \eqref{eq:node_X}; that is, for a periodic function $f$, we define the quadrature rule
\begin{equation}\label{202609295}
 \mathcal{Q}_H[G_{\delta t},f](\mathbf x)
 :=\tfrac{L^3}{H^3}\sum_{\mathbf z\in\mathcal{Z}_H}G_{\delta t}(\mathbf z)f(\mathbf x-\mathbf z)
 \approx(G_{\delta t}*f)(\mathbf x).
\end{equation}
Every node satisfies $|\mathbf z|\ge\sqrt3L/(2H)$, so the rule never
evaluates $G_{\delta t}$ at its singularity. Based on \eqref{2026073010} and \eqref{eq:c_green}-\eqref{202609295}, the resulting SIPF update for $1\le n<n_T$ is
\begin{equation}\label{202609143}
\widetilde{X}_{t_{n+1}}^p=\widetilde{X}_{t_n}^p+\chi \epsilon \mathcal{Q}_H[G_{\delta t}, \widetilde{c}_{n-1}](\widetilde{X}_{t_n}^p) +\chi \delta t \frac{M_0}{P} \sum_{q \neq p} G_{\delta t}(\widetilde{X}_{t_n}^p-\widetilde{X}_{t_n}^q)+\sqrt{2 \mu \delta t} N_n^p,
\end{equation}
where $
    N_n^p
    :=
    ({W_{t_{n+1}}^p-W_{t_n}^p})/{\sqrt{\delta t}}$.  The first particle step is
\begin{equation}\label{202610251}
\widetilde{X}_{t_1}^p=\widetilde{X}_{t_0}^p+\chi \delta t \nabla \Pi_H c_0(\widetilde{X}_{t_0}^p)+\sqrt{2 \mu \delta t} N_0^p .
\end{equation}

\subsection{An intermediate system and convergence argument}\label{section_convergence}
In this subsection, we introduce an intermediate system by replacing the
empirical measure in the SIPF update by the common particle law multiplied by $M_0$:
\begin{equation}\label{202609262}
\bar\rho_n=M_0\mathcal L([\bar X_{t_n}^p]_L).
\end{equation}
The reference particles start from the same positions and use the same Brownian increments as the SIPF particles. Set $\bar c_0=\Pi_Hc_0$ and $\bar\alpha_{0;\mathbf j}=\widetilde\alpha_{0;\mathbf j}=\mathcal F_{\mathbf j}[c_0]$. Define $\bar c_n$ and $\bar\alpha_{n;\mathbf j}$ by \eqref{eq:c_fourier} and \eqref{eq:rhohat_empirical} with $\bar \rho_n$ in place of $\widetilde \rho_n$.

Since $\bar\rho_n$ and $\bar c_n$ are deterministic, each
particle depends only on its own initial position and noise. Thus the
particles remain i.i.d. We write the reference drift as
\begin{equation}\label{202609271}
V_n^H(\mathbf{x}):= \chi \tfrac{\epsilon}{\delta t} \mathcal{Q}_H[G_{\delta t}, \bar{c}_{n-1}](\mathbf{x})+\chi(G_{\delta t} * \bar{\rho}_n)(\mathbf{x}),\quad n\ge 1, 
\end{equation}
and $V_0^H(\mathbf{x}):=\chi\nabla\Pi_Hc_0(\mathbf{x})$, consistent with \eqref{202610251}. The reference particles satisfy
\begin{equation}\label{202609272}
    \bar{ X}_{t_{n+1}}^p=\bar{ X}_{t_n}^p+\delta t V_n^H(\bar{ X}_{t_n}^p)+\sqrt{2 \mu \delta t} N_n^p.
\end{equation}
In particular, $\bar X_{t_1}^p=\widetilde X_{t_1}^p$. For $t>0$, define the periodic heat kernel by
\begin{equation}\label{202609287}
\Gamma_t^{\mu}(\mathbf{x})
:=
\sum_{\boldsymbol{\ell}\in\mathbb{Z}^3}
\frac{1}{(4\pi\mu t)^{3/2}}
e^{\big(
-\frac{|\mathbf{x}+L\boldsymbol{\ell}|^2}{4\mu t}
\big)} =
\frac{1}{L^3}
\sum_{\mathbf{j}\in\mathbb{Z}^3}
e^{-\mu|{\omega}_{\mathbf{j}}|^2t}
e^{i{\omega}_{\mathbf{j}}\cdot\mathbf{x}}.
\end{equation}
We derive from \eqref{202609272} that the reference density evolves by
\begin{equation}\label{202610012}
 \bar\rho_{n+1}(\mathbf x)=\int_{\mathbb T_L^3}
 \Gamma_{\delta t}^{\mu}(\mathbf x-\mathbf y-\delta t V_n^H(\mathbf y))
  \bar\rho_n(\mathbf y)\,d\mathbf y.
\end{equation}

We first estimate the quadrature error in the drift \eqref{202609271}, where we need the following estimates for $G_{\delta t}$, and then show how the drift error affects the density update \eqref{202610012}. 
\begin{lemma}\label{lemma_G}
    Let \(G_{\delta t}\) denote the periodic Yukawa force associated with the resolvent \(R_{\delta t}\); these are given in \eqref{eq:green} and \eqref{202609142}, respectively. Then
\begin{equation}\label{202609251}
    \|G_{\delta t}\|_{L^1} \leq \frac{2}{\beta}, \quad \int_{d_{\mathbb{T}_L^3}(\mathbf x, 0) \leq r}|G_{\delta t}(\mathbf x)| \mathrm{d} \mathbf x \leq C_{L, k} r \quad(0<r<L / 4),
\end{equation}
where $d_{\mathbb{T}_L^3}$ is defined in \rev{\cref{202612192}}. Moreover, if $d_{\mathbb{T}_L^3}(\mathbf x, 0)>0$, then
\begin{equation}\label{202609252}
|D^m G_{\delta t}(\mathbf x)| \leq C_{L, k} e^{- \beta d_{\mathbb{T}_L^3}(\mathbf x, 0)/2} \sum_{\ell=0}^{m+1} \frac{\beta^{\ell}}{d_{\mathbb{T}_L^3}(\mathbf x, 0)^{m+2-\ell}},\quad m=0,1,2,
\end{equation}
where $D^m$ denotes the $m$th spatial derivative. For $\xi\in \mathbb{R}^3$, set $d=|[\xi]_L|$. Then
\begin{equation}\label{202609253}
\|G_{\delta t}(\cdot-\xi)-G_{\delta t}\|_{L^1} \leq C_{L, k} \min \Big\{\frac{1}{\beta}, d\Big(1+\log _{+} \frac{1}{\beta d}\Big)\Big\} ,
\end{equation}
where $\log_+(\cdot)=\max\{\log(\cdot) ,0\}$, with the bound understood as zero for $d=0$.
\end{lemma}

\rev{A detailed proof is given in Section~\ref{202611253}; as an application of Lemma~\ref{lemma_G},}

\begin{lemma}[Shifted quadrature]\label{lem:shifted-quadrature}
For any integer $j\ge0$ and $f\in W^{j+2,\infty}$,
\begin{equation*}
\| \mathcal{Q}_H {[G_{\delta t}, f]-G_{\delta t} * f \|_{H^j} } 
\leq C_{L, k, j} \tfrac{L^2}{H^2}\big( (1+\log (1+\tfrac{H}{\beta L}))\|f\|_{W^{j+1, \infty}}  +\tfrac{1}{\beta}\|f\|_{W^{j+2, \infty}} \big).
\end{equation*}
The constant $C_{L,k,j}$ is independent of $H$, $\delta t$, and $f$.
\end{lemma}

By the oddness of $G_{\delta t}$, we subtract $f(\mathbf x)$ from
$f(\mathbf x-\mathbf z)$ in both the quadrature sum and the
convolution integral to reduce the singularity.
We then estimate the near-field contribution directly and apply
the midpoint rule in the far field.
See \rev{Section~\ref{202611258}} for the detailed proof.

To isolate the time error, we apply \eqref{202610012} to the exact density $\rho$ and drift $\nabla c$.

\begin{lemma}[Local consistency of the density update]\label{202610087}
    Suppose Assumption~\ref{assump1} holds. For $0\le n< n_T$, define 
\begin{equation}\label{2026100425}
\rho_{n+1}^*(\mathbf x)=\int_{\mathbb T_L^3}
 \Gamma_{\delta t}^{\mu}\big(\mathbf x-\mathbf y-\chi\delta t\nabla c(\mathbf y,t_n)\big)
 \rho(\mathbf y,t_n)\,d\mathbf y
  ,
\end{equation}
where $\operatorname{Id}(\mathbf{x})=\mathbf{x}$ and $\#$ denotes pushforward.
For all sufficiently small $\delta t>0$,
\begin{equation}\label{2026100426}
\|\rho_{n+1}^*-\rho(t_{n+1})\|_{H^r} \leq C_{T, \epsilon}\delta t^2 .
\end{equation}
\end{lemma}

Noticing that
$\rho_{n+1}^*=e^{\mu\delta t\Delta}
(\operatorname{Id}+\chi\delta t\nabla c(\cdot,t_n))_\#
\rho(t_n)$, we analysis the pushforward measure $\#$.
Applying the heat semigroup and  Duhamel's formula for $\rho(t_{n+1})$ yields the desired estimate.
Details are given in \rev{Section~\ref{2026112510}}. 

We next estimate the difference between $\bar\rho_{n+1}$
and $\rho_{n+1}^*$.

\begin{lemma}[Stability of the density update]\label{lem:density-step}
Let $0\le n<n_T$. Under Assumption~\ref{assump1},
if $\bar\rho_n\in H^r$ and $\|V_n^H\|_{H^{r+1}}\le B$, then for sufficiently small $\delta t$,
\[
 \|\bar\rho_{n+1}-\rho_{n+1}^*\|_{H^r}^2
 \le e^{C\delta t}\|\bar\rho_n-\rho(t_n)\|_{H^r}^2+C\delta t\|V_n^H-\chi\nabla c(t_n)\|_{H^r}^2 .
\]
Here $C$ may depend on $B$ but is independent of $n,H,\delta t$.
\end{lemma}

The proof combines a standard energy estimate for the transport
equation with the smoothing property of the heat semigroup.
Details are given in \rev{Sections~\ref{2026112511}-\ref{2026112512}}.
We are now ready to establish the error estimates for the
intermediate system.

\begin{proposition}\label{prop:uniform-intermediate}
    Suppose Assumption~\ref{assump1} holds. Then there are constants $C_B>0$ and $\delta t_0>0$, such that, for $0<\delta t \leq \delta t_0$ and all even $H$ satisfying
\begin{equation}\label{2026100417}
\delta t^{-1 / 2} \mathscr{D}_{H, \delta t} \leq (4C_B)^{-1}, 
\end{equation}
where $\mathscr{D}_{H, \delta t}$ is defined in \eqref{202611174}, we have
\begin{align}
& \max_{0\le n \le n_T}(\|\bar{\rho}_n-\rho(t_n)\|_{H^r}+\|\bar{c}_n-c(t_n)\|_{H^{r+1}}) \leq C_{T, \epsilon} \mathscr{D}_{H, \delta t},  \label{2026100415}\\
& \max_{0\le n \le n_T}
  (\mathbb E|\bar{ X}_{t_n}^p- X^p(t_n)|^2)^{1/2}
  \le C_{T,\epsilon}\mathscr D_{H,\delta t},
  \quad p=1,\ldots,P, \label{2026100416}\\
&\max_{0\le n \le n_T}(\|\bar\rho_n\|_{H^r}
       +\|\bar c_n\|_{H^{r+2}}+\|V_n^H\|_{H^{r+1}})\le C_B,\label{eq:reference-uniform}
\end{align}
where $V_n^H$ is defined in \eqref{202609271}.
The constants depend only on the fixed physical parameters, $r,T$, and
the solution bound. 
\end{proposition}

The proof relies on a bootstrap argument combining
Lemmas~\ref{lem:shifted-quadrature}-\ref{lem:density-step}
with the energy estimate for the chemical field.
The particle error estimate then follows by a synchronous coupling
argument. See \rev{Section~\ref{2026112513}} for the detailed proof.

\section{Finite-particle error and propagation of chaos}\label{sec:reference-continuous}
We now compare the interacting SIPF particles \eqref{202609143} with the independent reference particles \eqref{202609272}. The particle update contains two errors: the current-force error and the chemical history error. We first separate their displacement and sampling contributions, then estimate each contribution and combine the bounds into a particle-error recursion.

For the synchronously coupled particles in \eqref{202609143} and
\eqref{202609272}, define
\begin{equation}\label{2026092810}
  e_n^p=\widetilde{ X}_{t_n}^p-\bar{ X}_{t_n}^p,
 \quad 0\le n\le n_T,\quad 1\le p\le P.
\end{equation}
The common initialization and first step give
$ e_0^p= e_1^p=0$. Subtracting the two updates \eqref{202609143} and \eqref{202609272} cancels
their common Brownian increment. Thus,
\begin{align}
    e_{n+1}^p &= e_n^p+\chi \delta t\mathcal{E}_{1,n}^p+\chi \epsilon\mathcal{E}_{2,n}^p,\quad 1\le n<n_T,\qquad \mathrm{where }\label{2026092811}\\
    \mathcal{E}_{1,n}^p &= \frac{M_0}{P} \sum_{q \neq p} G_{\delta t}(\widetilde{X}_{t_n}^p-\widetilde{X}_{t_n}^q)-
(
G_{\delta t}*\bar\rho_n
)
(\bar X_{t_n}^p), \label{202609297}\\
\mathcal{E}_{2,n}^p &=   \mathcal{Q}_H[G_{\delta t}, \widetilde{c}_{n-1}](\widetilde{X}_{t_n}^p)  -
\mathcal Q_H
[
G_{\delta t},\bar c_{n-1}
]
(\bar X_{t_n}^p).\label{2026092911}
\end{align}

\subsection{Current-force error}

For the current force $\mathcal{E}_{1,n}^p$, we can split it as
\begin{align}
 &\quad\mathcal E_{1,n}^p=A_n^p+B_n^p+D_n^p,\qquad \text{where}\label{202609283}\\
 A_n^p
 &=\frac{M_0}{P}\sum_{q\ne p}
 \bigl[G_{\delta t}(\widetilde{ X}_{t_n}^p-\widetilde{ X}_{t_n}^q)
       -G_{\delta t}(\bar{ X}_{t_n}^p-\bar{ X}_{t_n}^q)\bigr],
       \label{eq:A}\\
 B_n^p
 &=\frac{M_0}{P}\sum_{q\ne p}
       G_{\delta t}(\bar{ X}_{t_n}^p-\bar{ X}_{t_n}^q)
       -\frac{P-1}{P}(G_{\delta t}*\bar\rho_n)(\bar{ X}_{t_n}^p),
       \label{eq:B-definition}\\
 D_n^p
 &=-\frac1P(G_{\delta t}*\bar\rho_n)(\bar{ X}_{t_n}^p).
       \label{eq:D-definition}
\end{align}
The singular kernel prevents a direct Lipschitz estimate of $A_n^p$. To handle this difficulty, we present the Gaussian smoothing induced by averaging over the latest Brownian increments.

\subsubsection{Gaussian smoothing and local mass control}
We condition on the sigma-field preceding that increment:
\begin{equation}\label{eq:filtration}
 \mathscr F_n^-=\sigma(X_{t_0}^q:1\le q\le P)\vee
 \sigma(N_j^q:1\le q\le P,\ 0\le j\le n-2),\quad n\ge1.
\end{equation}
For $n=1$, the Gaussian list is empty. Define the reference centres by
\begin{equation}\label{eq:centres}
 \bar{ Z}_n^p=\bar{ X}_{t_{n-1}}^p
       +\delta t V_{n-1}^H(\bar{ X}_{t_{n-1}}^p).
\end{equation}
The reference update \eqref{202609272} and the error
\eqref{2026092810} give
\begin{equation}\label{eq:fresh}
 \bar{ X}_{t_n}^p
   =\bar{ Z}_n^p+\sqrt{2\mu\delta t}\,N_{n-1}^p,\quad
 \widetilde{ X}_{t_n}^p
   =\bar{ Z}_n^p+ e_n^p
                         +\sqrt{2\mu\delta t}\,N_{n-1}^p.
\end{equation}
The centres and errors are $\mathscr F_n^-$-measurable, whereas
$N_{n-1}^p-N_{n-1}^q\sim\mathcal N(0,2I_3)$ is independent of
$\mathscr F_n^-$ for $p\ne q$. Averaging over the latest increments
therefore gives
\begin{align}
 &\mathbb E\bigl[\bigl|
   G_{\delta t}(\widetilde{ X}_{t_n}^p-\widetilde{ X}_{t_n}^q)
     -G_{\delta t}(\bar{ X}_{t_n}^p-\bar{ X}_{t_n}^q)
                    \bigr|\,\bigm|\,\mathscr F_n^-\bigr]=J_{\delta t}(\bar{ Z}_n^p-\bar{ Z}_n^q,
                                       e_n^p- e_n^q),\label{202611212}\\
    &J_{\delta t}(z,\xi)
 =\int_{\mathbb T_L^3}\Gamma_{2\delta t}^\mu(y-z)
              |G_{\delta t}(y+\xi)-G_{\delta t}(y)|\,dy,
 \quad z,\xi\in\mathbb R^3.\label{eq:conditional-kernel-definition}
\end{align}
Here $\Gamma_t^\mu$ is the periodic heat kernel defined in
\eqref{202609287}. For fixed $\xi$, this integral is a Gaussian
convolution in the centre separation $z$. 

To estimate $J_{\delta t}$, we use a modulus for the displacement
$\xi$ and a weight for the centre separation $z$. The modulus follows
the spatial translation bound \eqref{202609253}; the weight retains
the spatial decay of the Gaussian. Recall that
$\beta^2=k^2+\epsilon/\delta t$.

\begin{definition}[Translation modulus]
For $s\ge0$, define
\begin{equation}\label{eq:phi}
 \phi_\beta(s)=\min\Big\{\beta^{-1},
       s\Big(1+\log_+\frac1{\beta s}\Big)\Big\}\quad(s>0),
 \quad\phi_\beta(0)=0.
\end{equation}
The function $\phi_\beta$ is nondecreasing, concave, and subadditive:
$\phi_\beta(s+t)\le\phi_\beta(s)+\phi_\beta(t)$ for $s,t\ge0$.
\end{definition}

\begin{definition}[Spatial weight]
For $x\in\mathbb R^3$, define the nonnegative, even, $L$-periodic weight
\begin{equation}\label{eq:w}
 w_\beta(x)=\beta^3\sum_{\ell\in\mathbb Z^3}e^{-\beta|x+L\ell|/8}.
\end{equation}
Its mass, supremum, and translations satisfy
\begin{equation}\label{eq:w-properties}
\begin{aligned}
 &\int_{\mathbb T_L^3}w_\beta(x)\,dx=4096\pi,
 \quad\|w_\beta\|_{L^\infty}\le C_{L,k}\beta^3,\\
 &w_\beta(x+y)\le e^{\beta|y|/8}w_\beta(x),
 \quad x,y\in\mathbb R^3.
\end{aligned}
\end{equation}
For $0<\delta t\le T$, the weight also controls the periodic heat kernels:
\begin{equation}\label{eq:gauss-weight}
 \Gamma_{\delta t}^\mu(x)+\Gamma_{2\delta t}^\mu(x)
 \le Cw_\beta(x),\quad x\in\mathbb R^3,
\end{equation}
where $\Gamma_{ t}^\mu$ is defined in \eqref{202609287}, and, after translation,
\begin{equation}\label{eq:weighted-gauss}
 \Gamma_{2\delta t}^\mu(y-z)
 \le Cw_\beta(y-z)
 \le Ce^{\beta|y|/8}w_\beta(z),
 \quad y,z\in\mathbb R^3.
\end{equation}
The constants are independent of $H,P,\delta t$.
\end{definition}

We can now estimate the conditional force difference in \eqref{202611212}.
\begin{lemma}[Localized conditional kernel bounds]\label{lem:kernel}
For the conditional kernel $J_{\delta t}$ defined in
\eqref{eq:conditional-kernel-definition}, uniformly in $H,P,\delta t$,
\begin{align}
 J_{\delta t}(z,\xi)&\le C\phi_\beta(|\xi|)\,w_\beta(z),
                          &&|\xi|\le\beta^{-1},\label{eq:J-small}\\
 J_{\delta t}(z,\xi)&\le C\beta^{-1}
                       [w_\beta(z)+w_\beta(z+\xi)]\le C\beta^2,
                          &&\xi\in\mathbb R^3.\label{eq:J-global}
\end{align}
\end{lemma}

For small displacements we integrate the force near the singularity
and its derivative away from it. For arbitrary displacements we
bound the two forces separately, which gives the two weights in
\eqref{eq:J-global}. See \rev{Section~\ref{202611279}} for details.

\begin{remark}
A direct use of the uniform bound in \eqref{eq:J-global} would
lead to a particle count exponential in $1/\delta t$. By exploiting the sharper estimate \eqref{eq:J-small} for small
displacements and the spatial decay of $w_\beta$, we show that
polynomial growth of $P$ in $1/\delta t$ suffices for fixed $T$. Moreover, this also motivates the introduction of the stopping time
in \eqref{eq:rstop}, which allows us to control both the local
concentration of the reference centres and the mean particle error.\qed
\end{remark}

Lemma~\ref{lem:kernel}
reduces the estimate of $\frac1P\sum_{q=1}^PJ_{\delta t}(\bar{ Z}_n^p-\bar{ Z}_n^q,
                               e_n^p- e_n^q)$
to weighted sums over the reference centres $\bar{ Z}_n^p$. We therefore need a bound for
$\sup_{x\in\mathbb T_L^3}\frac1P\sum_{q=1}^P
                     w_\beta(x-\bar{ Z}_n^q)$.
For the integer $r\ge3$ in Assumption~\ref{assump1}, let
$C_{\rm emb}$ be the embedding constant of
$H^r(\mathbb T_L^3)\hookrightarrow L^\infty(\mathbb T_L^3)$.
Set $C_{\rm loc}:=e^{1/8}
 (4096\pi{C_{\rm emb}C_B}/{M_0}+1)$,
where $C_B$ is the constant in \eqref{eq:reference-uniform}. We define the event
\begin{equation}\label{eq:Gevent}
 \mathcal G_n=
 \Big\{\sup_{x\in\mathbb T_L^3}\frac1P\sum_{q=1}^P
               w_\beta(x-\bar{ Z}_n^q)\le C_{\mathrm{loc}}\Big\}.
\end{equation}
This event is \(\mathscr F_n^-\)-measurable. Since $w_\beta(y)\ge e^{-1/8}\beta^3$ for $d_{\mathbb T_L^3}(y,0)\le \beta^{-1}$, on $\mathcal G_n$ every ball of that radius contains at most a fraction $e^{1/8}C_{\rm loc}\beta^{-3}$ of the centres.

\begin{lemma}[Concentration failure probability]\label{lem:concentration}
For $1\le n\le n_T$, we have
\begin{equation}\label{eq:Gfailure}
 \mathbb P(\mathcal G_n^c)\le C(1+\beta L)^3e^{-c_BP/\beta^3}.
\end{equation}
Here $c_B=3/(8C_B)$ as in Theorem~\ref{main_thm}. In particular, for
\begin{equation}\label{eq:piG}
 \pi_{P,\delta t}:=\min\{1,\;Cn_T(1+\beta L)^3e^{-c_BP/\beta^3}\},
\end{equation}
one has \(\mathbb P(\bigcup_{n=1}^{n_T}\mathcal G_n^c)\le\pi_{P,\delta t}\).
\end{lemma}

We apply Bernstein's inequality at each point of a finite grid. Then a union bound over the grid points, together with the
translation estimate \eqref{eq:w-properties}, yields the desired
uniform estimate on $\mathbb T_L^3$.
Details are given in \rev{Section~\ref{202612012}}.

\subsubsection{Displacement and sampling errors}
Returning to the error decomposition \eqref{202609283}, we first combine the localized kernel estimate in Lemma~\ref{lem:kernel} with the concentration event \eqref{eq:Gevent}
to control the force-displacement error $A_n^p$ defined in \eqref{eq:A}.

\begin{proposition}[Conditional force-displacement estimate]\label{prop:A}
Under \eqref{eq:reference-uniform}, for \(1\le n<n_T\), we have
\begin{equation}\label{eq:A-improved}
\mathbb E\Big[
  \frac1P\sum_{p=1}^P |A_n^p|
  \,\big|\, \mathscr F_n^-
\Big]
\le
\begin{cases}
 C\phi_\beta(2a_n^{\mathrm{emp}})
 +C\beta^4(a_n^{\mathrm{emp}})^2,
 & \text{on }\mathcal G_n,\\[3pt]
 C\beta^2,
 & \text{a.s.},
\end{cases}
\end{equation}
where $A_n^p$, $\mathscr F_n^-$ and $\phi_\beta$ are defined by
\eqref{eq:A}, \eqref{eq:filtration} and \eqref{eq:phi}. The empirical error is
\begin{equation}\label{eq:emp-error}
 a_n^{\mathrm{emp}}=\frac1P\sum_{p=1}^P| e_n^p|.
\end{equation}
\end{proposition}
\begin{proof}
We condition on $\mathscr F_n^-$, so that the centres
$\bar{ Z}_n^p$ and errors $ e_n^p$ in \eqref{eq:fresh} are fixed.
Equation \eqref{202611212} gives
\begin{equation}\label{eq:A-pairs}
 \mathbb E\Big[\frac1P\sum_p|A_n^p|\,\big|\,\mathscr F_n^-\Big]
 \le\frac{M_0}{P^2}\sum_{p\ne q}
 J_{\delta t}(\bar{ Z}_n^p-\bar{ Z}_n^q,
                               e_n^p- e_n^q),
\end{equation}
where $J_{\delta t}$ is defined in
\eqref{eq:conditional-kernel-definition}.
Separate the labels according to their error size:
\begin{equation}\label{eq:goodbad}
 I_n=\{p:| e_n^p|\le(4\beta)^{-1}\},\quad
 b_n={\#I_n^c}/{P}\le\min\{1,4\beta a_n^{\rm emp}\}.
\end{equation}
For $q,p\in I_n$, we have $| e_n^p- e_n^q|\le(2\beta)^{-1}$.
By \eqref{eq:J-small} and subadditivity of $\phi_\beta$, defined in
\eqref{eq:phi}, we have
\[
\begin{aligned}
 J_{\delta t}(\bar{ Z}_n^p-\bar{ Z}_n^q,
                                     e_n^p- e_n^q)\le C[\phi_\beta(| e_n^p|)+\phi_\beta(| e_n^q|)]
                   w_\beta(\bar{ Z}_n^p-\bar{ Z}_n^q).
\end{aligned}
\]
On $\mathcal G_n$, defined in \eqref{eq:Gevent}, we have
 $\sup_p\sum_qw_\beta(\bar{ Z}_n^p-\bar{ Z}_n^q)
       \le PC_{\rm loc}$. Therefore, Jensen's inequality gives
\begin{equation}\label{eq:gg}
\frac{M_0}{P^2}\sum_{\substack{p,q\in I_n\\p\ne q}}
 J_{\delta t}(\bar{ Z}_n^p-\bar{ Z}_n^q,
                               e_n^p- e_n^q)
 \le\frac{C}{P}\sum_p\phi_\beta(| e_n^p|)
       \le C\phi_\beta(a_n^{\rm emp}).
\end{equation}
For $p\in I_n$ and $q\notin I_n$. 
Since $ e_n^q$ need not be small, we use estimate \eqref{eq:J-global}:
\[
J_{\delta t}(\bar{ Z}_n^p-\bar{ Z}_n^q,
                   e_n^p- e_n^q)
\le C\beta^{-1}\big[
w_\beta(\bar{ Z}_n^p-\bar{ Z}_n^q)
+
w_\beta(\bar{ Z}_n^p+ e_n^p
        -\bar{ Z}_n^q- e_n^q)
\big].
\]
We bound these two terms separately. On $\mathcal G_n$, we have
$\sum_{p\in I_n}
w_\beta(\bar{ Z}_n^p-\bar{ Z}_n^q)
\le PC_{\rm loc}$.
For the second term, $p\in I_n$ implies
$\beta| e_n^p|\le1/4$. Hence, by
\eqref{eq:w-properties} and \eqref{eq:Gevent},
\[
\sum_{p\in I_n}
w_\beta(\bar{ Z}_n^p+ e_n^p
        -\bar{ Z}_n^q- e_n^q)\le e^{1/32}\sum_{p\in I_n}
w_\beta(\bar{ Z}_n^p
        -(\bar{ Z}_n^q+ e_n^q))\le e^{1/32}PC_{\rm loc}.
\]
From \eqref{eq:goodbad}, there are $Pb_n$ choices of $q\notin I_n$.
The reverse ordering gives the same contribution since
$J_{\delta t}(-z,-\xi)=J_{\delta t}(z,\xi)$ by oddness of $G_{\delta t}$
and symmetry of the Gaussian. Therefore, we obtain
\begin{equation*}
\frac{M_0}{P^2}
\sum_{q\notin I_n}\sum_{p\in I_n}
J_{\delta t}(\bar{ Z}_n^p-\bar{ Z}_n^q,
                  e_n^p- e_n^q)
                 \le C\beta^{-1}b_n
\le C\min\{\beta^{-1},4a_n^{\rm emp}\}\le C\phi_\beta(2a_n^{\rm emp}).
\end{equation*}
Finally, at most $P^2b_n^2$
pairs satisfy $p,q\notin I_n$. Combining the bound $J_{\delta t}\le C\beta^2$
in \eqref{eq:J-global} with \eqref{eq:goodbad} gives
\begin{equation}\label{eq:bb}
 \frac{M_0}{P^2}\sum_{\substack{p,q\notin I_n,\;p\ne q}}
 J_{\delta t}(\bar{ Z}_n^p-\bar{ Z}_n^q,
                               e_n^p- e_n^q)\le\frac C{P^2}\beta^2(Pb_n)^2
 \le C\beta^4(a_n^{\rm emp})^2.
\end{equation}
 Substitution of \eqref{eq:gg}-\eqref{eq:bb} into \eqref{eq:A-pairs} proves the first bound in
\eqref{eq:A-improved}. Without restricting to $\mathcal G_n$, we use $J_{\delta t}\le C\beta^2$ for all $P(P-1)$ ordered pairs:
\[
 \mathbb E\Big[\frac1P\sum_p|A_n^p|\,\big|\,\mathscr F_n^-\Big]
 \le\frac{M_0}{P^2}P(P-1)C\beta^2\le C\beta^2.
\]
This proves the second bound in \eqref{eq:A-improved}.
\end{proof}

The remaining difficulty is the quadratic term
$\beta^4(a_n^{\rm emp})^2$ in \eqref{eq:A-improved}.
To absorb it, we restrict the estimate to times when
$a_n^{\rm emp}$ is small and $\mathcal G_n$ holds. We define
\begin{equation}\label{eq:rstop}
    \tau=\inf \big\{1 \leq n \leq n_T: a_n^{\mathrm{emp}}>{k^3}/{(2\beta^4)} \text { or } \mathcal{G}_n^c\big\}, \quad \inf \varnothing=n_T+1 .
\end{equation}
For the stopped process, with \(a_n^{\mathrm{emp}}\) as in \eqref{eq:emp-error}, we set
\begin{equation}\label{eq:stopped}
    a_n^\tau=\mathbb{E} a_{n \wedge \tau}^{\operatorname{emp}}, \quad m_n^\tau=\max _{0 \leq j \leq n} a_j^\tau.
\end{equation}
 By \eqref{eq:filtration}, \eqref{eq:Gevent}, and \eqref{eq:rstop},
the indicators $\mathbf1_{\{n<\tau\}}$ are
$\mathscr F_n^-$-measurable. Then we can give the stopped current-force estimate as follows.

\begin{proposition}\label{cor:current-stopped}
For $1\le n<n_T$, let $\mathcal E_{1,n}^p$, $\phi_{\beta}$ and $a_n^\tau$ be as in \eqref{202609297}, \eqref{eq:phi} and \eqref{eq:stopped}, respectively. Then
\begin{equation}\label{eq:current-stopped}
 \frac1P\sum_p\mathbb E[\mathbf1_{\{n<\tau\}}|\mathcal E_{1,n}^p|]
 \le C\phi_\beta(2a_n^\tau)+CP^{-1/3}.
 \end{equation}
\end{proposition}
\begin{proof}
 On $\{n<\tau\}$, we have
  $2a_n^{\rm emp}\le\beta^{-1}$ and
$a_n^{\rm emp}\le\phi_\beta(2a_n^{\rm emp})/2$.
We multiply \eqref{eq:A-improved} by $\mathbf1_{\{n<\tau\}}$
and take expectations. By concavity of $\phi_\beta$ and $\phi_\beta(0)=0$,
\begin{equation}\label{eq:Astop}
\begin{aligned}
 \frac1P\sum_p\mathbb E[\mathbf1_{\{n<\tau\}}|A_n^p|]
 &\le C\mathbb E[\mathbf1_{\{n<\tau\}}\phi_\beta(2a_n^{\rm emp})]=C\mathbb E[\phi_\beta(2\mathbf1_{\{n<\tau\}}a_n^{\rm emp})]\\
 &\le C\phi_\beta(2\mathbb E[\mathbf1_{\{n<\tau\}}a_n^{\rm emp}])
 \le C\phi_\beta(2a_n^\tau).
\end{aligned}
\end{equation}
The last step uses $\mathbf1_{\{n<\tau\}}a_n^{\rm emp}\le a_{n\wedge\tau}^{\rm emp}$. Then we split the centred sum \(B_n^p\) into \(B_n^{p,\mathrm{near}}+B_n^{p,\mathrm{far}}\) by using the kernels \(G_{\delta t}\mathbf{1}_{\{d_{\mathbb T_L^3}(\cdot,0)\le a\}}\) and \(G_{\delta t}\mathbf{1}_{\{d_{\mathbb T_L^3}(\cdot,0)>a\}}\), respectively, where \(0<a\le L/8\). The Yukawa force estimate \eqref{202609251} and \eqref{eq:reference-uniform}
 give
\[
 \mathbb E[|B_n^{p,\rm near}|\mid\bar{X}_{t_n}^p=\mathbf x]
 \le C\int_{d_{\mathbb T_L^3}(y,0)\le a}|G_{\delta t}(y)|\,dy
 \le Ca.
\]
For the far part, the reference particles with $q\ne p$ remain independent
under this conditioning. For $r=d_{\mathbb{T}_L^3}(\mathbf{y}, 0)>0$, the case $m=0$ of \eqref{202609252} and the mean value theorem give
    $|G_{\delta t}(\mathbf{y})| \leq C_{L, k} e^{-\beta r / 2}(r^{-2}+\beta r^{-1}) \leq {C_{L, k}}r^{-2}$, thus
\[
\begin{aligned}
 \mathbb E[|B_n^{p,\rm far}|^2\mid\bar{ X}_{t_n}^p=\mathbf x]
 \le\frac{C}{P}\int_{d_{\mathbb T_L^3}(\mathbf y,0)>a}|G_{\delta t}(\mathbf y)|^2\,d\mathbf y\le\frac{C}{P}\int_a^{\sqrt3L/2}r^{-2}\,dr
 \le\frac{C}{Pa}.
\end{aligned}
\]
Taking square roots and choosing
$a=\min\{L/8,P^{-1/3}\}$ gives
\begin{equation}\label{202612241}
     \mathbb E|B_n^p|\le C(a+(Pa)^{-1/2})\le CP^{-1/3}.
\end{equation}
 For the term $D_n^p$ in \eqref{eq:D-definition}, we have
\begin{equation}\label{202612242}
     \mathbb E|D_n^p|
 \le P^{-1}\|G_{\delta t}\|_{L^1}\|\bar\rho_n\|_{L^\infty}
 \le C(\beta P)^{-1}.
\end{equation}
Thus, based on \eqref{202609283}, \eqref{eq:Astop}-\eqref{202612242} prove \eqref{eq:current-stopped}.
\end{proof}

\subsection{Chemical-history error}

To estimate the chemical-history error $\mathcal{E}_{2,n}^p$ in
\eqref{2026092911}, we first separate the field difference:
\begin{equation}\label{eq:history-error-decomposition}
 \mathcal E_{2,n}^p
 =\mathcal Q_H[G_{\delta t},\widetilde c_{n-1}-\bar c_{n-1}](\widetilde{ X}_{t_n}^p)+\mathcal Q_H[G_{\delta t},\bar c_{n-1}](\widetilde{ X}_{t_n}^p)
       -\mathcal Q_H[G_{\delta t},\bar c_{n-1}](\bar{ X}_{t_n}^p).
\end{equation}
Since $\widetilde c_0=\bar c_0$, iterating \eqref{eq:c_green} and
its counterpart for $\bar c_n$ gives
\begin{equation}\label{202612243}
     \widetilde c_{n-1}-\bar c_{n-1}
 =\sum_{m=1}^{n-1}\Pi_HR_{\delta t}^{n-1-m}Y_\beta^L*
(\widetilde\rho_m-\bar\rho_m).
\end{equation}
To bound the quantity in \eqref{eq:history-error-decomposition}, we define the deterministic history kernels
\begin{equation}\label{eq:memory-kernel}
 \mathcal K_s=\mathcal Q_H[G_{\delta t},\Pi_HR_{\delta t}^{\,s}Y_\beta^L],
                                              \quad s=0,1,\dots \;.
\end{equation}

Now we estimate the gradients of the kernels as follows.

\begin{lemma}\label{lem:memory}
Uniformly for even \(H\ge2\) and \(0<\delta t\le T\),
\begin{align}
 \epsilon\sum_{s=0}^{\infty}\|\nabla\mathcal K_s\|_{L^1}
 &\le C\delta t\Big(
  1+\log\big(1+\frac{\epsilon}{k^2\delta t}\big)
    +\Theta_{H,\beta}\Big),\label{eq:memory-L1}\\
\sum_{s\ge0}\|\mathcal K_s\|_{L^2}
       &\le C(\delta t/\epsilon)^{3/4}.\label{eq:history-L2}
\end{align}
where \(C\) is independent of \(H,\delta t\) and $\Theta_{H,\beta}$ is defined in \eqref{202612101}.
\end{lemma}

\rev{See detailed proof in Section~\ref{2026112717}.}

Then we apply both estimates to the chemical-history error.

\begin{proposition}
\label{prop:history-stopped}
For $1\le n<n_T$, with $\tau$ and $m_n^\tau$ defined in
\eqref{eq:rstop}-\eqref{eq:stopped},
\begin{equation}\label{eq:history-stopped}
\frac{\epsilon}{P}\sum_p
   \mathbb E(
      \mathbf1_{\{n<\tau\}}|\mathcal E_{2,n}^p|
   )
 \le
 C\delta t
 \Big(
  1+\log\big(1+\frac{\epsilon}{k^2\delta t}\big)
       +\Theta_{H,\beta}
 \Big)m_n^\tau
 +C\delta t^{3/4}P^{-1/2},
\end{equation}
where $\mathcal E_{2,n}^p$ and $\Theta_{H,\beta}$ are defined in \eqref{eq:history-error-decomposition} and \eqref{202612101}.
\end{proposition}

\begin{proof}
Recall $I_n,b_n$ from \eqref{eq:goodbad}.
For $p\in I_n$, \eqref{eq:w-properties} and
\eqref{eq:gauss-weight} imply $\Gamma_{\delta t}^{\mu}
   (\mathbf x-\bar{ Z}_n^p- e_n^p)
 \le Ce^{1/32}
       w_\beta(\mathbf x-\bar{ Z}_n^p)$.
For $p\notin I_n$, we use
$\|\Gamma_{\delta t}^{\mu}\|_{L^\infty}\le C\beta^3$.
Consequently, on $\{n<\tau\}$,
\begin{equation*}
 \frac1P\sum_p
   \Gamma_{\delta t}^{\mu}
      (\mathbf x-\bar{ Z}_n^p- e_n^p)\le
 \frac CP\sum_{p\in I_n}
       w_\beta(\mathbf x-\bar{ Z}_n^p)
       +C\beta^3b_n
 \le CC_{\mathrm{loc}}+C\beta^4a_n^{\rm emp}
       \le C.
\end{equation*}
Let $v\in L^1(\mathbb T_L^3)$ be
$\mathscr F_n^-$-measurable. The Gaussian
representation \eqref{eq:fresh} gives
\begin{equation}\label{eq:conditional-L1}
\begin{aligned}
 &\frac1P\sum_p
 \mathbb E\bigl[
  \mathbf1_{\{n<\tau\}}
  |v(\widetilde{ X}_{t_n}^p)|
  \,\big|\,\mathscr F_n^-
 \bigr]\\
 =\;&
 \mathbf1_{\{n<\tau\}}
 \int_{\mathbb T_L^3}|v(\mathbf x)|
 \Big(
  \frac1P\sum_p
   \Gamma_{\delta t}^{\mu}
    (\mathbf x-\bar{ Z}_n^p- e_n^p)
 \Big)\,d\mathbf x
 \le
 C\mathbf1_{\{n<\tau\}}\|v\|_{L^1}.
\end{aligned}
\end{equation}
Based on \eqref{202609295} and \eqref{202612243},
applying \eqref{eq:conditional-L1} and using the
triangle inequality yields
\begin{equation}\label{eq:history-spatial-reduction}
\begin{aligned}
 &\frac{\epsilon}{P}\sum_p
 \mathbb E[
  \mathbf1_{\{n<\tau\}}
  |
   \mathcal Q_H[G_{\delta t},
      \widetilde c_{n-1}-\bar c_{n-1}]
      (\widetilde{ X}_{t_n}^p)
  \bigr|
 ]\\
 \le\;&
 C\epsilon\sum_{m=1}^{n-1}
 \mathbb E\Big[
  \mathbf1_{\{n<\tau\}}
  \Big\|
   \frac{M_0}{P}\sum_q
   \big(
    \mathcal K_{n-1-m}
       (\cdot-\widetilde{ X}_{t_m}^q)
    -\mathcal K_{n-1-m}
       (\cdot-\bar{ X}_{t_m}^q)
   \big)
  \Big\|_{L^1}
 \Big]\\
 &+
 C\epsilon\sum_{m=1}^{n-1}
 \mathbb E\Big[
  \mathbf1_{\{n<\tau\}}
  \Big\|
   \frac{M_0}{P}\sum_q
    \mathcal K_{n-1-m}
       (\cdot-\bar{ X}_{t_m}^q)
    -\mathcal K_{n-1-m}*\bar\rho_m
  \Big\|_{L^1}
 \Big].
\end{aligned}
\end{equation}
Fix $1\le m<n$ and set $s=n-1-m$.
Since $\mathcal K_s$ is a smooth finite Fourier sum,
the translation estimate gives
\begin{equation*}
 \Big\|
  \frac{M_0}{P}\sum_q
  \big[
   \mathcal K_s(\cdot-\widetilde{ X}_{t_m}^q)
   -\mathcal K_s(\cdot-\bar{ X}_{t_m}^q)
  \big]
 \Big\|_{L^1}
 \le
 \frac{M_0}{P}\sum_q
   \|\nabla\mathcal K_s\|_{L^1}| e_m^q|
 =
 M_0\|\nabla\mathcal K_s\|_{L^1}a_m^{\rm emp}.
\end{equation*}
Moreover, $m<n<\tau$ on the event in the indicator, thus
$\mathbb E[
  \mathbf1_{\{n<\tau\}}a_m^{\rm emp}
 ]
 \le
 \mathbb E a_{m\wedge\tau}^{\rm emp}
 =
 a_m^\tau
 \le m_n^\tau$.
Substitution into the first sum of
\eqref{eq:history-spatial-reduction} bounds that sum by
\begin{equation}\label{eq:history-displacement-bound}
\begin{aligned}
 &C\epsilon\sum_{m=1}^{n-1}
   \|\nabla\mathcal K_{n-1-m}\|_{L^1}
   \mathbb E[
      \mathbf1_{\{n<\tau\}}a_m^{\rm emp}
   ]\\
   \le\;&
 C\epsilon\sum_{s\ge0}
   \|\nabla\mathcal K_s\|_{L^1}m_n^\tau\le
 C\delta t
 \Big(
  1+\log\big(1+\frac{\epsilon}{k^2\delta t}\big)
       +\Theta_{H,\beta}
 \Big)m_n^\tau,
\end{aligned}
\end{equation}
where Lemma~\ref{lem:memory} applies. At each fixed $m$, the reference particles are i.i.d. with law
$\bar\rho_m/M_0$. 
We apply
$\|v\|_{L^1}\le L^{3/2}\|v\|_{L^2}$ and
Cauchy-Schwarz in probability:
\[
\begin{aligned}
 &\mathbb E\Big[
  \mathbf1_{\{n<\tau\}}
  \Big\|
   \frac{M_0}{P}\sum_q
    \mathcal K_s(\cdot-\bar{ X}_{t_m}^q)
    -\mathcal K_s*\bar\rho_m
  \Big\|_{L^1}
 \Big]\\
 \le\;&
 L^{3/2}
 \Big(
  \mathbb E\Big\|
   \frac{M_0}{P}\sum_q
    \mathcal K_s(\cdot-\bar{ X}_{t_m}^q)
    -\mathcal K_s*\bar\rho_m
  \Big\|_{L^2}^2
 \Big)^{1/2}\le
 \frac{M_0L^{3/2}}{\sqrt P}
       \|\mathcal K_s\|_{L^2},
\end{aligned}
\]
where the last inequality follows from the Hilbert-space variance identity \cite[Equation~(3)]{DGVW}. Thus Lemma~\ref{lem:memory} bounds the second sum in
\eqref{eq:history-spatial-reduction} by
\begin{equation}\label{eq:history-sampling-bound}
 C\epsilon P^{-1/2}
       \sum_{s\ge0}\|\mathcal K_s\|_{L^2}
 \le
 C\epsilon P^{-1/2}
       (\delta t/\epsilon)^{3/4}
 \le
 C\delta t^{3/4}P^{-1/2}.
\end{equation}
It remains to estimate the last difference in
\eqref{eq:history-error-decomposition}. By \eqref{eq:reference-uniform}
and the embedding $H^{r}(\mathbb T_L^3)\hookrightarrow L^\infty(\mathbb T_L^3)$,
$\|\nabla^2\bar c_{n-1}\|_{L^\infty}\le C\|\bar c_{n-1}\|_{H^{r+2}}\le C$.
Applying \eqref{202609303} to the first derivatives of $\bar c_{n-1}$ and
using $\epsilon\beta^{-2}\le\delta t$, which follows from
$\beta^2\ge\epsilon/\delta t$, we obtain
\[
 \epsilon\|\nabla\mathcal Q_H[G_{\delta t},\bar c_{n-1}]\|_{L^\infty}
 \le C\epsilon\beta^{-2}\|\nabla^2\bar c_{n-1}\|_{L^\infty}\le C\delta t,
\]
where $\epsilon\beta^{-2}\le\delta t$.
The mean value theorem then gives
\begin{equation}\label{eq:history-evaluation-bound}
\begin{aligned}
 &\frac{\epsilon}{P}\sum_p
 \mathbb E\Big[
  \mathbf1_{\{n<\tau\}}
  \big|
   \mathcal Q_H[G_{\delta t},\bar c_{n-1}]
                        (\widetilde{ X}_{t_n}^p)
   -\mathcal Q_H[G_{\delta t},\bar c_{n-1}]
                        (\bar{ X}_{t_n}^p)
  \big|
 \Big]\\
 \le\;&
 C\delta t\,
 \mathbb E[
   \mathbf1_{\{n<\tau\}}a_n^{\rm emp}
 ]
 \le C\delta t\,a_n^\tau
 \le C\delta t\,m_n^\tau.
\end{aligned}
\end{equation}
Combining \eqref{eq:history-error-decomposition} and
\eqref{eq:history-spatial-reduction}-\eqref{eq:history-evaluation-bound} proves
\eqref{eq:history-stopped}.
\end{proof}

\subsection{Removal of stopping}
The estimates \eqref{eq:current-stopped} and \eqref{eq:history-stopped}
control the two force errors while $n<\tau$. We first insert them into
the stopped particle update and solve the resulting scalar recursion.

\begin{proposition}[Stopped particle bound]\label{prop:stopped-rate}
Assume \eqref{202612101} and $P\ge C_*\beta^{3/\alpha_T}$. For $\tau$ and $m_n^\tau$ defined in \eqref{eq:rstop}-\eqref{eq:stopped},
\begin{equation}\label{eq:stopped-rate}
 m_{n_T}^\tau\le CP^{-\alpha_T/3},
\end{equation}
where $\alpha_T$ and $C_*$ are given by \eqref{202612042}.
\end{proposition}
\begin{proof}
Recall $ e_n^p$ and $a_n^\tau$ from
\eqref{2026092810} and \eqref{eq:stopped}.
For $1\le n<n_T$, 
$e_{(n+1)\wedge\tau}^p- e_{n\wedge\tau}^p
 =\mathbf1_{\{n<\tau\}}( e_{n+1}^p- e_n^p)$.
Averaging \eqref{2026092811} and taking expectations gives
\begin{equation*}
 a_{n+1}^\tau-a_n^\tau
 \le\frac{\chi\delta t}{P}\sum_p
       \mathbb E[\mathbf1_{\{n<\tau\}}|\mathcal E_{1,n}^p|]+\frac{\chi\epsilon}{P}\sum_p
       \mathbb E[\mathbf1_{\{n<\tau\}}|\mathcal E_{2,n}^p|].
\end{equation*}
We insert \eqref{eq:current-stopped} and \eqref{eq:history-stopped}
into this inequality. Since $\beta^2\delta t=\epsilon+k^2\delta t$, we have
$\delta t^{-1/4}\le\epsilon^{-1/4}\beta^{1/2}$.
Taking one common constant $C_B\ge1$ gives
\begin{equation}\label{eq:rec-coefficients}
\begin{aligned}
 a_{n+1}^\tau &\le a_n^\tau+\delta t
 (K_{H,\delta t}m_n^\tau+C_B\phi_\beta(2a_n^\tau)+R_{P,\delta t}),\qquad \text{where}\\
 K_{H,\delta t}
 &=C_B(1+\log(1+\epsilon/(k^2\delta t))+\Theta_{H,\beta}),\\
 R_{P,\delta t}&=C_B(P^{-1/3}+\beta^{1/2}P^{-1/2}).
\end{aligned}
\end{equation}
By \eqref{eq:stopped}, $a_n^\tau\le m_n^\tau$ and
$m_{n+1}^\tau=\max\{m_n^\tau,a_{n+1}^\tau\}$.
Monotonicity of $\phi_\beta$ and nonnegativity of the added terms yield
\begin{equation}\label{eq:closed-rec}
 m_{n+1}^\tau\le m_n^\tau+\delta t
 (K_{H,\delta t}m_n^\tau+C_B\phi_\beta(2m_n^\tau)+R_{P,\delta t}),
 \quad 1\le n<n_T.
\end{equation}
Here $m_0^\tau=m_1^\tau=0$. Set
$K=2C_B(1+\log(\beta/k))$ and $R=R_{P,\delta t}$.
Since $\Theta_{H,\beta}\le1$ and $\log(1+\epsilon/(k^2\delta t))=2\log(\beta/k)$,
$K_{H,\delta t}\le K$. Set $y_n=m_n^\tau+R/K$ to absorb the additive
term. The recursion \eqref{eq:closed-rec} then gives
\[
 y_{n+1}\le y_n+\delta t(Ky_n+C_B\phi_\beta(2y_n)),
 \quad y_0=R/K.
\]
For the Osgood comparison, let $z$ solve
\begin{equation}\label{202612245}
    z'=Kz+C_B\phi_\beta(2z),\quad z(0)=R/K.
\end{equation}
The right-hand side is nonnegative and nondecreasing in $z$.
Hence $z(t_{n+1})-z(t_n)\ge\delta t\,z'(t_n)$.
Since $y_0=y_1=R/K$, induction gives $y_n\le z(t_n)$.

We now solve \eqref{202612245}. By the definition of $\phi_\beta$ in \eqref{eq:phi}, whenever
$0<2\beta z(t)\le1$, \eqref{202612245} reduces to
$z'=Kz+2C_Bz(1-\log(2\beta z))$. Setting $v=\log(2\beta z)$, we obtain the linear
equation $v'+2C_Bv=K+2C_B$. Solving this equation by the integrating factor $e^{2C_Bt}$
yields
\begin{equation}\label{202611271}
 v(t)=\alpha(t)\log(2\beta R/K)
      +\left(1+{K}/{(2C_B)}\right)(1-\alpha(t)),
\end{equation}
where $\alpha(t)=e^{-2C_Bt}$. It remains to verify that $v(t)$ given by \eqref{202611271}
satisfies $v(t)\le0$ for all $t\in[0,T]$. Since $P\ge C_*\beta^{3/\alpha_T}\ge\beta^3$, we have
$\beta^{1/2}P^{-1/2}\le P^{-1/3}$ and hence
$R\le2C_BP^{-1/3}$.
Using $K\ge2C_B$ and the definition of $C_*$ in
\eqref{202612042}, we obtain
\[
 {2\beta R}/{K}
 \le 2C_*^{-1/3}\beta^{1-\alpha_T^{-1}}
 =\exp(-(1+{K}/{(2C_B)})
                    (\alpha_T^{-1}-1)).
\]
Substituting this bound into \eqref{202611271} gives
\[
 v(t)
 \le(1+{K}/{(2C_B)})
 (1-\alpha(t)-\alpha(t)(\alpha_T^{-1}-1))
 \le0,
\]
where the last inequality follows from
$\alpha(t)\ge\alpha_T$ for $0\le t\le T$.
Consequently, $z(t)=e^{v(t)}/(2\beta)$ satisfies
$0<2\beta z(t)\le1$ and solves \eqref{202612245} throughout $[0,T]$.
Finally, using $1+K/(2C_B)=2+\log(\beta/k)$ and
$2\beta R/K\le2\beta P^{-1/3}$, we conclude that
\[
\begin{aligned}
 m_{n_T}^\tau
 &\le z(T)=\frac1{2\beta}
   ({2\beta R}/{K})^{\alpha_T}
   \exp((1+{K}/{(2C_B)})
                       (1-\alpha_T))\\
 &\le\frac1{2\beta}
   (2\beta P^{-1/3})^{\alpha_T}
   \exp({2(1-\alpha_T)})(\beta/k)^{1-\alpha_T}\le CP^{-\alpha_T/3},
\end{aligned}
\]
which proves \eqref{eq:stopped-rate}.
\end{proof}

 We then bound the probability of exit
using the stopped estimate.

\begin{lemma}\label{lem:exit-probability}
For the stopping time $\tau$ in \eqref{eq:rstop},
\begin{equation}\label{eq:exit}
 \mathbb P(\tau\le n_T)
 \le\frac{2\beta^4}{k^3}m_{n_T}^\tau+\pi_{P,\delta t},\quad
 \pi_{P,\delta t}\le C\beta^5e^{-c_BP/\beta^3},
\end{equation}
where $c_B$, $\pi_{P,\delta t}$, and $m_n^\tau$ are defined in \eqref{202612042}, \eqref{eq:piG}, and \eqref{eq:stopped}, respectively.
\end{lemma}
\begin{proof}
Since the stopped error retains the first exit state,
$\{\tau\le n_T\}
 \subset\bigcup_{j=1}^{n_T}\mathcal G_j^c
       \ \cup\ \{a_{n_T\wedge\tau}^{\rm emp}>\frac{k^3}{2\beta^4}\}$.
Using \eqref{eq:piG}, Markov's inequality, and \eqref{eq:stopped} gives
\[
\begin{aligned}
 \mathbb P(\tau\le n_T)
 \le\pi_{P,\delta t}
        +\frac{2\beta^4}{k^3}\mathbb E a_{n_T\wedge\tau}^{\rm emp}\le\pi_{P,\delta t}+\frac{2\beta^4}{k^3}m_{n_T}^\tau.
\end{aligned}
\]
Finally, $n_T\le T/\delta t\le C\beta^2$ and $\beta\ge k$ imply
\[
 \pi_{P,\delta t}
 \le Cn_T(1+\beta L)^3e^{-c_BP/\beta^3}
 \le C\beta^5e^{-c_BP/\beta^3}.
\]
This proves \eqref{eq:exit}.
\end{proof}

We next remove the stopping time. Let $m_n
     =\max_{0\le j\le n}\mathbb E a_j^{\mathrm{emp}}.$

\begin{proposition}[Unconditional particle bounds]\label{prop:particle-final}
Assume \eqref{202612101} and
$P\ge C_*\beta^{3/\alpha_T}$, with $\alpha_T$,
$C_*$ and $c_B$ defined in \eqref{202612042}.
Then
\begin{align}
 &m_{n_T}=\max _{0 \leq n \leq n_T} \frac{1}{P} \sum_{p=1}^P \mathbb{E}|\widetilde{{X}}_{t_n}^p-\bar{{X}}_{t_n}^p|\le C\beta^6P^{-\alpha_T/3}
                       +C\beta^7e^{-c_BP/\beta^3},\label{eq:unwrapped-rate}\\
 &\max_{n\le n_T}\frac1P\sum_p
 \mathbb E\,d_{\mathbb T_L^3}(\widetilde{ X}_{t_n}^p,\bar{ X}_{t_n}^p)
 \le C\beta^4P^{-\alpha_T/3}
                       +C\beta^5e^{-c_BP/\beta^3}.\label{eq:torus-rate}
\end{align}
\end{proposition}
\begin{proof}
From \eqref{2026092811} and \eqref{202609271}, we obtain
\begin{equation}\label{202611274}
{e}_{n+1}^p-{e}_n^p= \frac{\chi \delta t M_0}{P} \sum_{q \neq p} G_{\delta t}(\widetilde{{X}}_{t_n}^p-\widetilde{{X}}_{t_n}^q) +\chi \epsilon \mathcal{Q}_H[G_{\delta t}, \widetilde{c}_{n-1}](\widetilde{{X}}_{t_n}^p)-\delta t V_n^H(\bar{{X}}_{t_n}^p) .
\end{equation}
For $p\ne q$, applying the second identity in \eqref{eq:fresh}
to the two particle labels gives
\[
\begin{aligned}
 \widetilde{ X}_{t_n}^p
 -\widetilde{ X}_{t_n}^q
 =\bar{ Z}_n^p-\bar{ Z}_n^q
       + e_n^p- e_n^q+\sqrt{2\mu\delta t}\,
       (N_{n-1}^p-N_{n-1}^q).
\end{aligned}
\]
The centres and errors are $\mathscr F_n^-$-measurable. Hence
$\mathcal L(
  \sqrt{2\mu\delta t}\,(N_{n-1}^p-N_{n-1}^q)
  \,|\,\mathscr F_n^-
 )
 =\mathcal N(0,4\mu\delta t\,I_3)$.
Using the periodic heat kernel defined in \eqref{202609287},
we obtain the conditional density
\[
\begin{aligned}
 \mathbb P\big(
  [\widetilde{ X}_{t_n}^p
    -\widetilde{ X}_{t_n}^q]_L\in d y
  \,\big|\,\mathscr F_n^-
 \big)=
 \Gamma_{2\delta t}^{\mu}
 \big( y-\bar{ Z}_n^p+\bar{ Z}_n^q
                    - e_n^p+ e_n^q\big)
 \,d y,
 \quad  y\in\mathbb T_L^3.
\end{aligned}
\]
Since $G_{\delta t}$ is periodic, integration against this
conditional density yields
\begin{equation*}
    \begin{aligned}
 \mathbb E\big[
  |G_{\delta t}
   (\widetilde{ X}_{t_n}^p
    -\widetilde{ X}_{t_n}^q)|
  \,\big|\,\mathscr F_n^-
 \big]
 &=\int_{\mathbb T_L^3}|G_{\delta t}( y)|
   \Gamma_{2\delta t}^{\mu}
   ( y-\bar{ Z}_n^p+\bar{ Z}_n^q
                      - e_n^p+ e_n^q)
   \,d y\\
   &\le
   \|\Gamma_{2\delta t}^{\mu}\|_{L^\infty}
   \|G_{\delta t}\|_{L^1}
 \le C\beta^2.
\end{aligned}
\end{equation*}
where we use
$\|\Gamma_{2\delta t}^{\mu}\|_{L^\infty}
 \le C\|w_\beta\|_{L^\infty}
 \le C\beta^3$ and $\|G_{\delta t}\|_{L^1}\le2/\beta$,
which are obtained by \eqref{eq:w-properties}-\eqref{eq:gauss-weight} and \eqref{202609251}.
For the numerical history field, iteration of  \eqref{eq:c_green} gives
\[
 \widetilde c_{n-1}=R_{\delta t}^{n-1}\Pi_Hc_0
    +\sum_{m=1}^{n-1}\Pi_HR_{\delta t}^{n-1-m}Y_\beta^L*\widetilde\rho_m.
\]
Using \eqref{202609303} at
$q=\infty$ and Sobolev contraction of $R_{\delta t}$ and $\Pi_H$ yields
\[
 \epsilon\|\mathcal Q_H[G_{\delta t},R_{\delta t}^{n-1}\Pi_Hc_0]\|_{L^\infty}
 \le C\epsilon\beta^{-2}\|c_0\|_{H^{r+2}}\le C\delta t.
\]
Recall $\mathcal K_s$ defined in
\eqref{eq:memory-kernel}. 
Cauchy-Schwarz gives
\begin{equation}\label{202611273}
    \begin{aligned}
 &\epsilon\mathbb E\big[
  |\sum_{1\le m<n}(\mathcal K_{n-1-m}*\widetilde\rho_m)
                       (\widetilde{ X}_{t_n}^p)|
                              \,\big|\,\mathscr F_n^-\big]\\
 \le\;&\epsilon\|\Gamma_{\delta t}^{\mu}\|_{L^2}
                         \sum_{1\le m<n}\|\mathcal K_{n-1-m}*\widetilde\rho_m\|_{L^2}\le\epsilon M_0\|\Gamma_{\delta t}^{\mu}\|_{L^2}
                         \sum_{s\ge0}\|\mathcal K_s\|_{L^2}\le C.
\end{aligned}
\end{equation}
In the last line, we used the mass $M_0$ of the empirical measure,
the heat bound
$\|\Gamma_{\delta t}^{\mu}\|_{L^2}^2
 \le C_{L,\mu}(1+\delta t^{-3/2})\le C_{L,\mu,T}\delta t^{-3/2}$
for $0<\delta t\le T$, and \eqref{eq:history-L2}. Next, by \eqref{eq:reference-uniform} and the Sobolev embedding
$H^{r+1}(\mathbb T_L^3)\hookrightarrow L^\infty(\mathbb T_L^3)$,
we have
$\|V_n^H\|_{L^\infty}\le C\|V_n^H\|_{H^{r+1}}\le C_B$. Since $\delta t\beta^2\ge \epsilon$, \eqref{202611274}-\eqref{202611273} yield
\begin{equation}\label{eq:increment}
 \mathbb E\big[\frac1P\sum_p| e_{n+1}^p- e_n^p|
                        \,\big|\,\mathscr F_n^-\big]
      \le C(\delta t\beta^2+\delta t+1) \le C\delta t(1+\beta^2).
\end{equation}
To remove stopping, recall \eqref{eq:emp-error},
\eqref{eq:rstop}, and $m_n^\tau$ from \eqref{eq:stopped}.
For $n\ge1$, 
\[
a_n^{\rm emp}\le a_{n\wedge\tau}^{\rm emp}
   +\sum_{j=1}^{n-1}\mathbf1_{\{\tau\le j\}}\frac1P
                           \sum_p| e_{j+1}^p- e_j^p|.
\]
Since $\{\tau\le j\}$ is $\mathscr F_j^-$-measurable, the tower
property and \eqref{eq:increment} give
\[
\begin{aligned}
 m_{n_T}
 &\le m_{n_T}^\tau
       +C\delta t(1+\beta^2)\sum_{j=1}^{n_T-1}\mathbb P(\tau\le j)\\
 &\le m_{n_T}^\tau+C\beta^2\mathbb P(\tau\le n_T)\le C\beta^6P^{-\alpha_T/3} +C\beta^7e^{-c_BP/\beta^3}.
\end{aligned}
\]
where we use \eqref{eq:stopped-rate} and \eqref{eq:exit}.
This proves \eqref{eq:unwrapped-rate}.

 On $\{\tau>n\}$, the mean torus distance between the numerical particles
and their synchronously coupled reference particles is bounded by $a_n^{\rm emp}$.
On $\{\tau\le n\}$, it is bounded by the diameter $\sqrt3L/2$ of $\mathbb T_L^3$.
Thus
\[
\begin{aligned}
 \frac1P\sum_p\mathbb E\,d_{\mathbb T_L^3}
       (\widetilde{ X}_{t_n}^p,\bar{ X}_{t_n}^p)&\le\mathbb E[\mathbf1_{\{\tau>n\}}a_n^{\rm emp}]
                     +\tfrac{\sqrt3L}{2}\mathbb P(\tau\le n)\\
 &\le m_{n_T}^\tau+C\mathbb P(\tau\le n_T)\le C\beta^4m_{n_T}^\tau+C\beta^5e^{-c_BP/\beta^3}.
\end{aligned}
\]
We insert \eqref{eq:stopped-rate} and take the maximum over $n$ to
obtain \eqref{eq:torus-rate}. 
\end{proof}

\subsection{Full convergence and polynomial parameter choices}\label{sec:proof-main}
We now combine the deterministic consistency estimates in
Proposition~\ref{prop:uniform-intermediate} with the finite-particle
bounds in Proposition~\ref{prop:particle-final}. We first reconstruct
the chemical field using periodic distances as follows.

\begin{proposition}\label{20260928161}
For all $n\le n_T$,
\begin{equation}\label{eq:field-closure}
 \max_{j\le n}\mathbb E\|\widetilde c_j-\bar c_j\|_{C^1}
 \le C H^3\max_{j\le n}\frac1P\sum_p
     \mathbb E\,d_{\mathbb T_L^3}(\widetilde{ X}_{t_j}^p,\bar{ X}_{t_j}^p)
                +C H^2P^{-1/2}.
\end{equation}
\end{proposition}
\begin{proof}
 We use \eqref{eq:c_fourier}-\eqref{eq:rhohat_empirical} and their analogue for $\bar \rho_n$, with their common initial coefficients
For $\mathbf j\in\mathcal H$, where $\mathcal H$ is defined in
\eqref{eq:node_X}, we put
$\lambda_{\mathbf j}
  =(1+\frac{\delta t}{\epsilon}(|\omega_{\mathbf j}|^2+k^2))^{-1}$.
Subtracting and iterating the updates gives
\begin{equation}\label{202611276}
     \widetilde\alpha_{n;\mathbf j}-\bar\alpha_{n;\mathbf j}
 =\frac{\delta t}{\epsilon}\sum_{m=1}^n\lambda_{\mathbf j}^{n-m+1}
       (\mathcal F_{\mathbf j}[\widetilde\rho_m]
                             -\mathcal F_{\mathbf j}[\bar\rho_m]).
\end{equation}
The empirical Fourier formula \eqref{eq:rhohat_empirical} gives
\[
 \mathcal F_{\mathbf j}[\widetilde\rho_m]
                              -\mathcal F_{\mathbf j}[\bar\rho_m]=\frac{M_0}{PL^3}\sum_p
   (e^{-i\omega_{\mathbf j}\cdot\widetilde{ X}_{t_m}^p}
          -e^{-i\omega_{\mathbf j}\cdot\bar{ X}_{t_m}^p})+\big(\frac{M_0}{PL^3}\sum_p
        e^{-i\omega_{\mathbf j}\cdot\bar{ X}_{t_m}^p}
                                -\mathcal F_{\mathbf j}[\bar\rho_m]\big)
\]
By \eqref{202609262} and periodicity of the Fourier phase,
$\mathbb E e^{-i\omega_{\mathbf j}\cdot\bar{ X}_{t_m}^p}
 =\frac{L^3}{M_0}\mathcal F_{\mathbf j}[\bar\rho_m]$.
For $p\ne q$, independence gives
$\mathbb E
 e^{-i\omega_{\mathbf j}\cdot
       (\bar{ X}_{t_m}^p-\bar{ X}_{t_m}^q)}=
 (\mathbb E
 e^{-i\omega_{\mathbf j}\cdot\bar{ X}_{t_m}^p})
 \overline{(\mathbb E
 e^{-i\omega_{\mathbf j}\cdot\bar{ X}_{t_m}^q})}={L^6}/{M_0^2}
             |\mathcal F_{\mathbf j}[\bar\rho_m]|^2$.
For $p=q$, the integrand equals one. Therefore,
\[
\begin{aligned}
 \mathbb E\Big|
   \frac{M_0}{PL^3}\sum_{p=1}^P
    e^{-i\omega_{\mathbf j}\cdot\bar{ X}_{t_m}^p}
       -\mathcal F_{\mathbf j}[\bar\rho_m]
 \Big|^2&=\frac{M_0^2}{P^2L^6}
   \sum_{p,q=1}^P
   \mathbb E
   e^{-i\omega_{\mathbf j}\cdot
       (\bar{ X}_{t_m}^p-\bar{ X}_{t_m}^q)}
       -|\mathcal F_{\mathbf j}[\bar\rho_m]|^2\\
 &=\frac{M_0^2}{P^2L^6}
   \left[
     P+P(P-1)\frac{L^6}{M_0^2}
           |\mathcal F_{\mathbf j}[\bar\rho_m]|^2
   \right]
       -|\mathcal F_{\mathbf j}[\bar\rho_m]|^2\\
 &=\frac{M_0^2}{PL^6}
       -\frac1P|\mathcal F_{\mathbf j}[\bar\rho_m]|^2
 \le\frac{M_0^2}{PL^6}.
\end{aligned}
\]
Periodicity of the Fourier phases gives
$|e^{-i\omega_{\mathbf j}\cdot x}-e^{-i\omega_{\mathbf j}\cdot y}|
 \le|\omega_{\mathbf j}|\,d_{\mathbb T_L^3}(x,y)$. Thus,
\begin{equation}\label{202612246}
     \mathbb E|\mathcal F_{\mathbf j}[\widetilde\rho_m]
                              -\mathcal F_{\mathbf j}[\bar\rho_m]|\le\frac{M_0}{L^3}|\omega_{\mathbf j}|\frac1P\sum_p
       \mathbb E d_{\mathbb T_L^3}
            (\widetilde{ X}_{t_m}^p,\bar{ X}_{t_m}^p)
                +\frac{M_0}{L^3\sqrt P}.
\end{equation}
 The geometric sum satisfies
$ \frac{\delta t}{\epsilon}\sum_{a\ge1}\lambda_{\mathbf j}^a
 =\frac1{|\omega_{\mathbf j}|^2+k^2}$.
Then \eqref{202611276}-\eqref{202612246} yield
\[
\begin{aligned}
 \mathbb E|\widetilde\alpha_{n;\mathbf j}-\bar\alpha_{n;\mathbf j}|\le\frac C{|\omega_{\mathbf j}|^2+k^2}
 \big(|\omega_{\mathbf j}|\max_{m\le n}\frac1P\sum_p
     \mathbb E d_{\mathbb T_L^3}
       (\widetilde{ X}_{t_m}^p,\bar{ X}_{t_m}^p)+P^{-1/2}\big).
\end{aligned}
\]
From \eqref{eq:c_fourier} and its analogue for $\bar c_n$,
we derive $\mathbb E\|\widetilde c_n-\bar c_n\|_{C^1}
 \le\sum_{\mathbf j\in\mathcal H}(1+|\omega_{\mathbf j}|)
                  \mathbb E|\widetilde\alpha_{n;\mathbf j}-\bar\alpha_{n;\mathbf j}|$.
The required frequency sums satisfy
\[
 \sum_{\mathbf j\in\mathcal H}
   \frac{(1+|\omega_{\mathbf j}|)|\omega_{\mathbf j}|}
        {|\omega_{\mathbf j}|^2+k^2}\le CH^3,\quad
 \sum_{\mathbf j\in\mathcal H}
   \frac{1+|\omega_{\mathbf j}|}{|\omega_{\mathbf j}|^2+k^2}
 \le C(1+\sum_{a=1}^{CH}a^2/a)\le CH^2.
\]
The second bound follows by counting frequency shells.
We insert these two sums and take the maximum over $n$ to prove
\eqref{eq:field-closure}.
\end{proof}

We now present the proof of the main theorem.

\begin{proof}[\textbf{Proof of Theorem~\ref{main_thm}}]
Proposition~\ref{prop:uniform-intermediate}, Cauchy-Schwarz and
$H^{r+1}(\mathbb T_L^3)\hookrightarrow C^1(\mathbb T_L^3)$ for $r\ge3$ yield
\begin{equation}\label{2026112711}
     \max_n\mathbb E|\bar{ X}_{t_n}^p- X^p(t_n)|
       +\max_n\|\bar c_n-c(t_n)\|_{C^1}
 \le C\mathscr D_{H,\delta t}.
\end{equation}
The triangle inequality and \eqref{eq:unwrapped-rate} give \eqref{202612102}. For the field, we use \eqref{eq:torus-rate}
in \eqref{eq:field-closure} and add \eqref{2026112711} to obtain
\eqref{202612103}.

 Recall the product metric and $W_1^{(\ell)}$ from
\eqref{eq:W1}. The synchronously coupled exact
particles $[ X^1(t_n)]_L,\ldots, [X^\ell(t_n)]_L$ are independent
with common law $\rho(t_n)/M_0$, so their joint coupling with the
numerical particles is admissible in \eqref{eq:W1}. We derive
\[
\begin{aligned}
 &W_1^{(\ell)}\left(
  \mathcal L([\widetilde{ X}_{t_n}^1]_L,\ldots,
                    [\widetilde{ X}_{t_n}^{\ell}]_L),
                           [\rho(t_n)/M_0]^{\otimes\ell}\right)\\
 \le\;&\sum_{p=1}^{\ell}\mathbb E
          d_{\mathbb T_L^3}(\widetilde{ X}_{t_n}^p, X^p(t_n))\le\sum_{p=1}^{\ell}\mathbb E
          d_{\mathbb T_L^3}(\widetilde{ X}_{t_n}^p,\bar{ X}_{t_n}^p)
       +\sum_{p=1}^{\ell}\mathbb E|\bar{ X}_{t_n}^p- X^p(t_n)|.
\end{aligned}
\]
By exchangeability of the coupled system, the first sum equals $\ell$
times the average over all $P$ labels. Inserting \eqref{eq:torus-rate}
and \eqref{2026112711} gives
\[
 W_1^{(\ell)}
 \le C\ell\big(\mathscr D_{H,\delta t}
       +\beta^4P^{-\alpha_T/3}
       +\beta^5e^{-c_BP/\beta^3}\big).
\]
Taking the maximum over $n$ proves \eqref{202612104}.
\end{proof}

We further give sufficient conditions for first-order convergence in time.
\begin{corollary}[Polynomial sufficient particle counts]\label{cor:polynomial}
Suppose Assumption~\ref{assump1} holds, and let $\beta$, $\alpha_T$,
$C_*$, and $c_B$ be as in Theorem~\ref{main_thm}. Fix $\eta>1/2$ and choose
\begin{equation}\label{2026102315}
 H=2\left\lceil\beta L\delta t^{-\eta}/2\right\rceil,\quad
 P\ge\max\Big\{C_*\beta^{3/\alpha_T},\
             \Big(\frac{H^3\beta^4}{\delta t}\Big)^{3/\alpha_T},\
             \frac{H^4}{\delta t^2},\
             \frac{H^3\beta^8}{c_B\,\delta t}\Big\}.
\end{equation}
For sufficiently small $\delta t>0$, the conditions
\eqref{202612101} hold and $\mathscr D_{H,\delta t}\le C\delta t$.
The particle and chemical-field errors on the left-hand sides of
\eqref{202612102} and \eqref{202612103} are then
each bounded by $C\delta t$, and the marginal distance in
\eqref{202612104} is bounded by $C\ell\delta t$ for
$1\le\ell\le P$.
The particle requirement in \eqref{2026102315}
follows from the explicit polynomial bound
\begin{equation}\label{eq:P-dt-only}
 P\ge C_\sharp\,\delta t^{-p_T(\eta)},\quad
 p_T(\eta)={9(\eta+3/2)}/{\alpha_T},
\end{equation}
where $\Lambda:=L\sqrt{k^2+\epsilon}+2$ and
\[
 C_\sharp:=\max\big\{C_*(k^2+\epsilon)^{\frac{3}{2\alpha_T}},\
 \bigl(\Lambda^3(k^2+\epsilon)^2\bigr)^{\frac{3}{\alpha_T}},\
 \Lambda^4,\
 {\Lambda^3(k^2+\epsilon)^4}/{c_B}\big\}.
\]
The constant $C$ is independent of $P,H,\delta t$ and $\ell$.
\end{corollary}

The proof follows directly from Theorem~\ref{main_thm}
and is given in \rev{Section~\ref{202611285}}.

\section{Numerical experiments}\label{numerical}
In Subsection~\ref{202611101}, we investigate numerically the first-order
convergence in time presented by Theorem~\ref{main_thm} and study the convergence in $P$. In
Subsection~\ref{202611102}, we go beyond the smoothness assumption
and, following \cite{wang2025novel}, investigate the critical mass for blow-up; we also compare the computational cost of SIPF with that of a finite-difference method (FDM).

\subsection{Numerical convergence}\label{202611101}
We solve \eqref{ks_system} on $\mathbb T_L^3$
with $L=8$ and
\begin{equation}\label{eq:num_param}
 \mu=\chi=1,\quad \epsilon=10^{-2},\quad k=0.1,\quad
 \sigma=0.5,\quad M_0=40,\quad T=0.1 .
\end{equation}
To initialize the SIPF method, we draw $P$ independent samples
$Y^p$ from $\mathcal N(\mathbf 0,\sigma^2I_3)$ and set
$\widetilde X_0^p=[Y^p]_L$, $p=1,\ldots,P$.
Each particle carries a mass of $M_0/P$.
Thus, the initial particle positions are i.i.d.\ with
probability density $\rho_0/M_0$, where
\begin{equation}\label{eq:num_init}
 \rho_0(\mathbf x)=\frac{M_0}{(2\pi\sigma^2)^{3/2}}
 \sum_{\boldsymbol\ell\in\mathbb Z^3}
 e^{-|\mathbf x+L\boldsymbol\ell|^2/(2\sigma^2)} .
\end{equation}
We initialize the concentration at chemical equilibrium, $0=\Delta c_0-k^2c_0+\rho_0$.

To speed up the computation, we use the nonuniform fast Fourier transform (NUFFT)
\cite{BarnettMaglandAfKlinteberg2019} for the empirical Fourier
coefficients in \eqref{eq:rhohat_empirical} and the history term in
\eqref{202609143}, and Ewald summation \cite{SalinCaillol2000}
for the periodic pair force in \eqref{eq:pairwise_interaction}.
\rev{Section~\ref{app:ewald}} gives the implementation details.

For the reference solution, we extend the first-order positivity-preserving FDM of \cite{liu2018positivity} to three dimensions and treat the degradation term $-k^2c$ implicitly. We employ a uniform periodic grid of $256^3$ points with time step $T/2048$. At each time step, we first solve the chemical equation by FFT and then apply Jacobi
iteration to the linear system for the density.
With $c_{\rm FDM}$ obtained above, we compute the reference particles $X_{\rm FDM}^p$ by applying the Euler-Maruyama method to \eqref{2026073010}. We use periodic cubic splines to interpolate
$\nabla c_{\rm FDM}$ at the particle positions and take the same initial positions and Brownian paths as in SIPF.
At $T=n_T\delta t$, we measure the mean particle error
and the relative $C^1$ error of the field:
\begin{equation}\label{202612191}
 E_X=\frac1{P}\sum_{q=1}^{P}
 |\widetilde X_T^q-X_{\rm FDM}^q(T)|,\quad
 E_c=\frac{\|\widetilde c_{n_T}-c_{\rm FDM}(T)\|_{C^1}}
              {\|c_{\rm FDM}(T)\|_{C^1}} .
\end{equation}

\begin{figure}[!htbp]
\centering
\begin{subfigure}[t]{0.49\textwidth}\centering
\includegraphics[width=\linewidth]{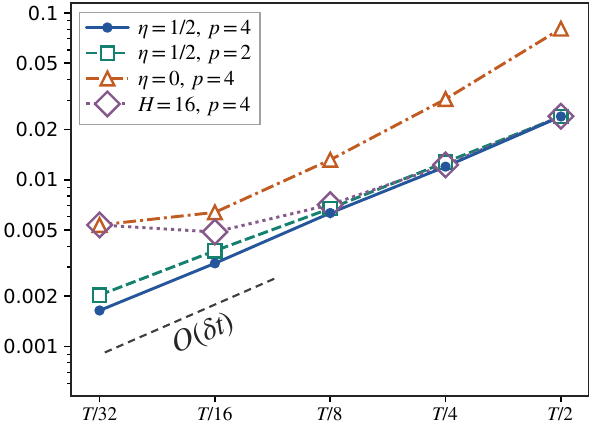}
\caption{$E_X$ vs. $\delta t$.}
\end{subfigure}\hfill
\begin{subfigure}[t]{0.49\textwidth}\centering
\includegraphics[width=\linewidth]{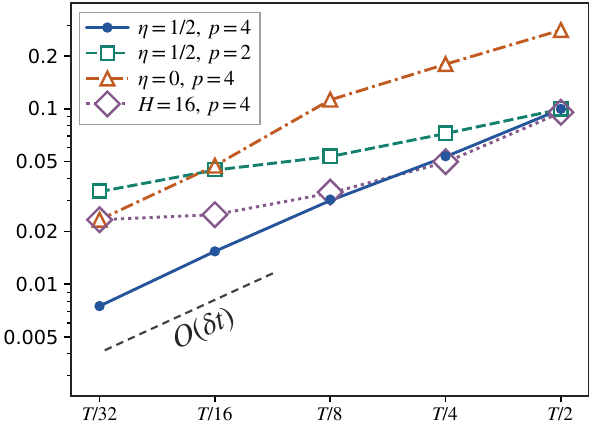}
\caption{$E_c$ vs. $\delta t$.}
\end{subfigure}
\caption{Errors in \eqref{202612191} at $T=0.1$ versus $\delta t$.}
\label{fig:num_dt}
\end{figure}

\emph{Convergence in time.}
We successively halve $\delta t$ from $T/2$ to $T/32$ and set
\[
 H=2\lceil\beta L(\delta t)^{-\eta}/2\rceil,\quad
 P=10^3(\tfrac{T}{2\delta t})^p,\quad
 \beta=\sqrt{k^2+\epsilon/\delta t}.
\]
We take $(\eta,p)=(1/2,4),(1/2,2),(0,4)$ and, for comparison,
fix $H=16$ with $p=4$.
In Fig.~\ref{fig:num_dt}(a), \(E_X\) converges at nearly first order in $\delta t$ for \((\eta,p)=(1/2,4)\). For fixed \(H=16\), however, it remains nearly unchanged as \(\delta t\) decreases from \(T/16\) to \(T/32\); for \((\eta,p)=(0,4)\), the convergence rate deteriorates over the same reduction. Fig.~\ref{fig:num_dt}(b) further shows that, for \(\eta=1/2\), the chemical field converges more slowly for \(p=2\) than for \(p=4\). These results indicate that \(H\) and \(P\) should be increased appropriately as \(\delta t\) decreases to achieve first-order convergence in time, consistent with the error estimates in Theorem~\ref{main_thm}. Notably, first-order convergence is observed for \((\eta,p)=(1/2,4)\) with substantially fewer particles than required by the sufficient conditions in Corollary~\ref{cor:polynomial}.

\begin{figure}[!htbp]
\centering
\begin{subfigure}[t]{0.49\textwidth}\centering
\includegraphics[width=\linewidth]{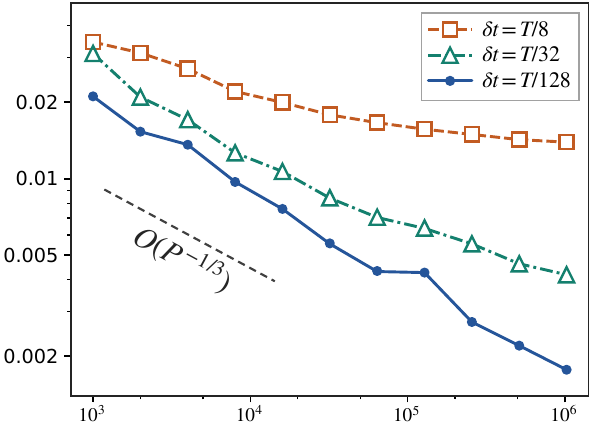}
\caption{$E_X$ vs. $P$.}
\end{subfigure}\hfill
\begin{subfigure}[t]{0.49\textwidth}\centering
\includegraphics[width=\linewidth]{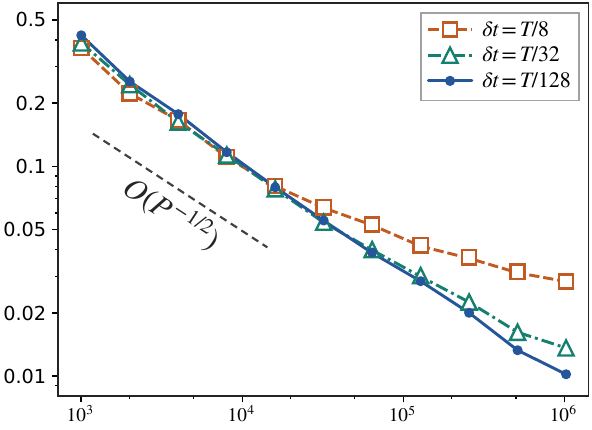}
\caption{$E_c$ vs. $P$.}
\end{subfigure}
\caption{Errors in \eqref{202612191} at $T=0.1$ versus $P$.}
\label{fig:num_P}
\end{figure}

\emph{Dependence on the particle number.}
We next investigate the convergence of the SIPF method with respect to the particle number $P$. To this end, we fix $H=128$ and successively double $P$ from $10^3$ to $2^{10}10^3$
for three different time steps, namely, $\delta t=T/8$, $T/32$, and $T/128$. As shown in Fig.~\ref{fig:num_P}, for $\delta t=T/128$, $E_X$ and $E_c$ decay approximately
as $P^{-1/3}$ and $P^{-1/2}$, respectively. These observed rates are consistent with the sampling error estimates for the pair
force in \eqref{202612241} and the Fourier coefficients in \eqref{202612246}, respectively, whereas the error estimates
in Theorem~\ref{main_thm} further account for the accumulation of these errors over time.

By comparing the three curves in Fig.~\ref{fig:num_P}(a),
we observe that the convergence of $E_X$ with respect to $P$
becomes slower as $\delta t$ increases, since the time
discretization error becomes increasingly significant as the
finite-particle error decreases. On the other hand, the three
curves in Fig.~\ref{fig:num_P}(b) almost coincide for small
$P$, indicating that the finite-particle error dominates the
error in the chemical field in this regime. These observations
suggest that the particle number should be increased accordingly
as the time step decreases, consistent with the error estimates
in Theorem~\ref{main_thm}.

\FloatBarrier
\subsection{Numerical investigation of the critical mass for blow-up}\label{202611102}
Following \cite{wang2025novel}, we compute the maximum
$\|c\|_{\infty,H}(t_n)$ of $|\widetilde c_n|$ over the particle
positions in separate SIPF runs with $H=32$ and $64$. We track
its sensitivity to $H$ and the peak on the FDM grid $\Omega_h$:
\[
 R(t_n):=\frac{\|c\|_{\infty,H=64}(t_n)}{\|c\|_{\infty,H=32}(t_n)},
 \qquad
 \|c\|_{\infty,\mathrm{FDM}}(t_n):=
 \max_{\mathbf x\in\Omega_h}|c_{\mathrm{FDM}}(\mathbf x,t_n)|.
\]
When both resolutions capture the peak, $R$ is close to one.
As the peak narrows, the finer resolution can give a higher maximum,
causing $R$ to increase. We retain $\mu,\chi,\epsilon,k$ from \eqref{eq:num_param}, use
$\delta t=1/2048$ for both methods, and take $384$ FDM grid points
per direction.

\begin{figure}[!htbp]
\centering
\begin{subfigure}[t]{0.32\textwidth}\centering
\includegraphics[width=\linewidth]{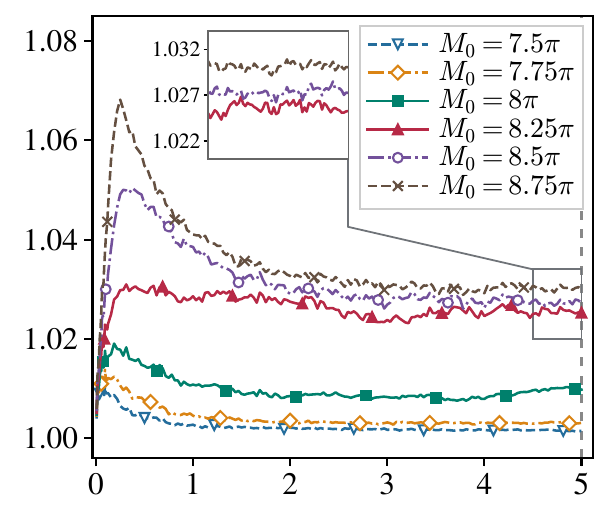}
\caption{$R(t)$ vs. $t$.}
\end{subfigure}\hfill
\begin{subfigure}[t]{0.32\textwidth}\centering
\includegraphics[width=\linewidth]{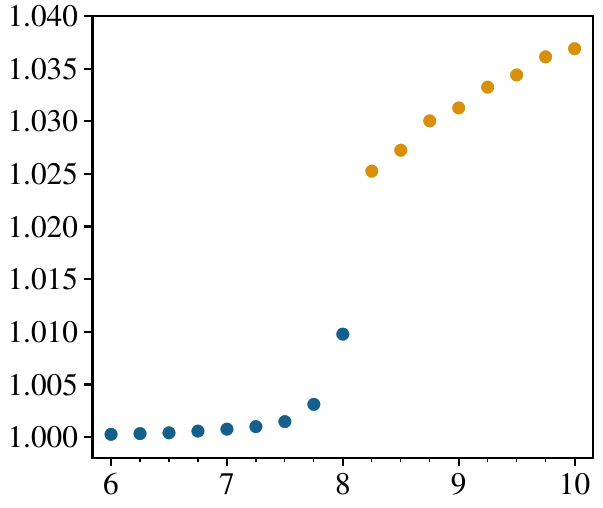}
\caption{$R(5)$ vs. $M_0/\pi$.}
\end{subfigure}\hfill
\begin{subfigure}[t]{0.32\textwidth}\centering
\includegraphics[width=\linewidth]{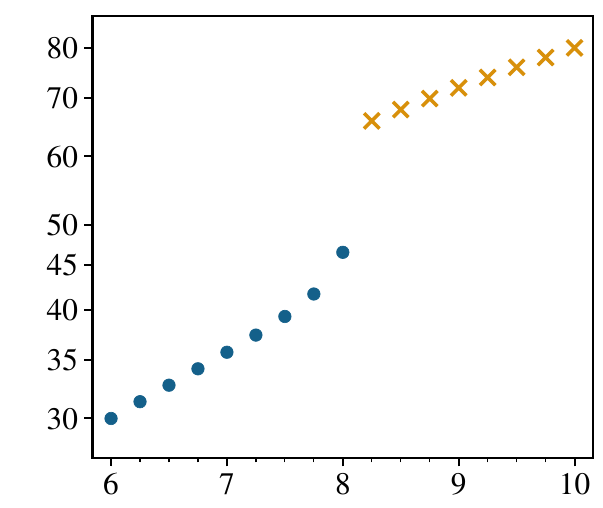}
\caption{$\|c\|_{\infty,\mathrm{FDM}}(5)$ vs. $M_0/\pi$.}
\end{subfigure}
\caption{Mass-dependent aggregation in two dimensions.}
\label{fig:num_pattern2}
\end{figure}

\emph{Two dimensions.}
We use $8\pi$, the critical mass of the parabolic-elliptic system
on $\mathbb R^2$ \cite{blanchet2006two}, as a benchmark.
For the fully parabolic problem on $\mathbb T_8^2$, we take the
two-dimensional analogue of \eqref{eq:num_init} with $\sigma=0.2$,
$c_0=0$, $P=2048$, and $M_0/\pi=6,6.25,\ldots,10$.
For smaller masses, $R$ stays close to one (Fig.~\ref{fig:num_pattern2}(a)).
At $T=5$, both indicators increase most as $M_0$ rises from $8\pi$
to $8.25\pi$: $R$ increases from $1.010$ to $1.025$ and the FDM
peak from $46.55$ to $65.90$ (Fig.~\ref{fig:num_pattern2}(b,c)).
Thus, the onset of strong aggregation detected by SIPF agrees
with the FDM results and is consistent with the classical
$8\pi$ benchmark.

\begin{figure}[!htbp]
\centering
\begin{subfigure}[t]{0.32\textwidth}\centering
\includegraphics[width=\linewidth]{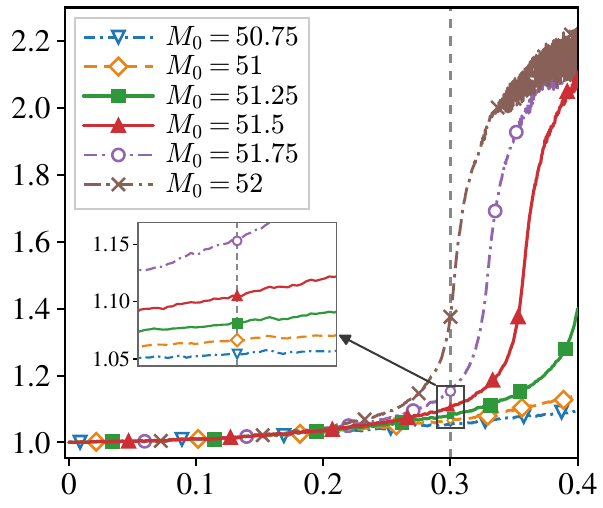}
\caption{$R(t)$ vs. $t$.}
\end{subfigure}\hfill
\begin{subfigure}[t]{0.32\textwidth}\centering
\includegraphics[width=\linewidth]{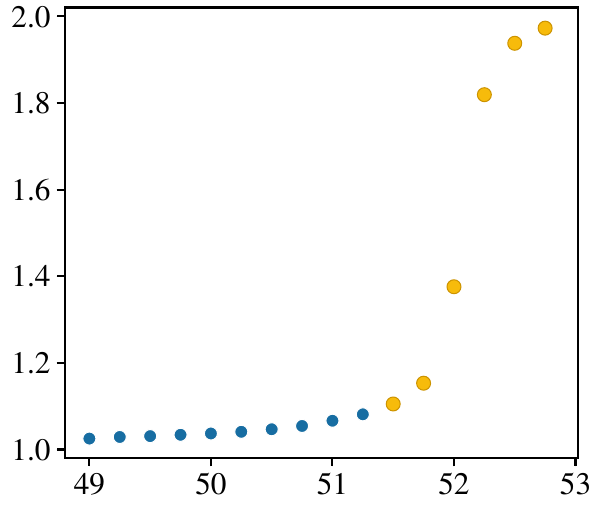}
\caption{$R(0.3)$ vs. $M_0$.}
\end{subfigure}\hfill
\begin{subfigure}[t]{0.32\textwidth}\centering
\includegraphics[width=\linewidth]{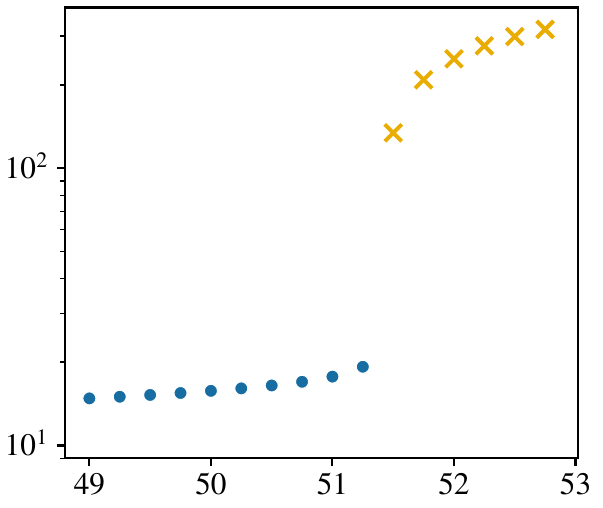}
\caption{$\|c\|_{\infty,\mathrm{FDM}}(0.3)$ vs. $M_0$.}
\end{subfigure}
\caption{Mass-dependent aggregation in three dimensions (times rounded to $0.1$).}
\label{fig:num_pattern}
\end{figure}

\emph{Three dimensions.}
We revisit the experiment of \cite{wang2025novel} on $\mathbb T_8^3$
with $P=20\,000$, $\sigma=0.5$ in \eqref{eq:num_init}, and $c_0$ at
equilibrium. We take $M_0=49,49.25,\ldots,52.75$.
The rise in $R$ occurs earlier for larger masses
(Fig.~\ref{fig:num_pattern}(a)). For $M_0=51.25$ and $51.50$,
the ratios are $1.081$ and $1.105$ at $t=0.3$ but reach $1.40$
and $2.06$ at $t=0.4$, respectively.
Unlike in two dimensions, the largest increases at $t=0.3$ occur
over different mass intervals (Fig.~\ref{fig:num_pattern}(b,c)).
The FDM peak rises from $19.23$ to $134.33$ as $M_0$ increases from
$51.25$ to $51.50$, whereas $R$ rises from $1.376$ to $1.819$
as $M_0$ increases from $52$ to $52.25$.
These results show that SIPF also captures the transition to
strong aggregation in three dimensions, although the SIPF ratio
indicates this transition at a higher initial mass than the FDM
peak does.

\emph{Computational cost.}
Table~\ref{tab:computational_cost} reports run times for
$(M_0,T)=(8.25\pi,5)$ in 2D and $(51.25,0.4)$ in 3D.
We run each method on an AMD Ryzen Threadripper PRO 5975WX CPU
(eight threads) and an NVIDIA RTX A6000 GPU.
For these discretizations, SIPF is faster on both devices,
particularly in three dimensions.

\begin{table}[!htbp]
\centering
\caption{Time per run (s) with $H=64$ for SIPF. Speedup = CPU time/GPU time.}
\label{tab:computational_cost}
\small
\setlength{\tabcolsep}{8pt}
\renewcommand{\arraystretch}{1.2}
\begin{tabular}{c rr rr}
\hline
 & \multicolumn{2}{c}{SIPF}
 & \multicolumn{2}{c}{FDM}\\
\cline{2-3}\cline{4-5}
Dimension & CPU & GPU (Speedup) & CPU & GPU (Speedup)\\
\hline
2D & $139.11$ & $23.59\;(5.9\times)$
   & $433.00$ & $33.38\;(13.0\times)$\\
3D & $735.73$ & $73.42\;(10.0\times)$
   & $17\,666.60$ & $800.67\;(22.1\times)$\\
\hline
\end{tabular}
\end{table}

\FloatBarrier
\section{Conclusions}\label{con}
In this paper, we analyzed the SIPF method for the three-dimensional parabolic-parabolic Keller-Segel system on a periodic domain.
By combining Gaussian smoothing with a local concentration estimate for the intermediate particles, we were able to control
the singular Yukawa interaction without mollifying the kernel. For sufficiently smooth solutions on $[0,T]$, we derived explicit
conditions on the Fourier resolution $H$ and the particle number $P$ in terms of $\delta t$ that ensure convergence of the SIPF method
and quantitative propagation of chaos for the numerical particles. Furthermore, we showed that first-order convergence in time can be
achieved with $H=O(\delta t^{-\eta-1/2})$ for any fixed $\eta>1/2$ and with $P$ growing polynomially in $1/\delta t$ as specified in
\eqref{eq:P-dt-only}.
Our numerical results showed first-order convergence in time for both the particle positions and the chemical field.
In two dimensions, the onset of strong aggregation observed in the
SIPF simulations was consistent with the classical critical mass of
$8\pi$. In three dimensions, our SIPF method also detects signs of blow-up as the initial mass increased. Moreover, the estimates of this paper may be extended to propagation of chaos for the time-continuous particle system, which we leave to future work.

\pdfbookmark[1]{Acknowledgments}{acknowledgments}
\section*{Acknowledgments}
ZZ was partially supported by the National Natural Science Foundation of China (Projects 92470103 and 12171406), the Hong Kong RGC grant (projects 17304324 and 17300325), the Seed Funding Programme for Basic Research (HKU), and the Hong Kong RGC Research Fellow Scheme 2025.  ZW was partially supported by NTU SUG-023162-00001 and MOE AcRF Tier 1 Grant RG17/24. JX was partially supported by NSF grant DMS-2309520, the Swedish Research Council grant no. 2021-06594 at the Institut Mittag-Leffler in Djursholm, Sweden, and the E. Schr\"odinger Institute in Vienna, Austria, during his stay in the Fall of 2025.

\pdfbookmark[1]{References}{references}
\bibliography{reference}

@article{keller1970initiation,
  author        = {Keller, Evelyn F. and Segel, Lee A.},
  title         = {Initiation of slime mold aggregation viewed as an instability},
  journal       = {J. Theoret. Biol.},
  volume        = {26},
  number        = {3},
  year          = {1970},
  pages         = {399--415}
}

@article{wang2025novel,
  author        = {Wang, Zhongjian and Xin, Jack and Zhang, Zhiwen},
  title         = {A novel stochastic interacting particle-field algorithm for {3D} parabolic-parabolic {Keller--Segel} chemotaxis system},
  journal       = {J. Sci. Comput.},
  volume        = {102},
  number        = {3},
  year          = {2025},
  eid           = {75}
}

@misc{HuWangXinZhang2026SIPFr,
  author        = {Hu, Boyi and Wang, Zhongjian and Xin, Jack and Zhang, Zhiwen},
  title         = {Convergence analysis of a stochastic interacting particle-field algorithm for {3D} parabolic-parabolic {Keller--Segel} systems},
  howpublished  = {Preprint},
  year          = {2026},
  archivePrefix = {arXiv},
  eprint        = {2504.10089v3}
}

@article{CarrilloChoiSalem2019,
  author        = {Carrillo, Jos{\'e} A. and Choi, Young-Pil and Salem, Samir},
  title         = {Propagation of chaos for the {Vlasov--Poisson--Fokker--Planck} equation with a polynomial cut-off},
  journal       = {Commun. Contemp. Math.},
  volume        = {21},
  number        = {4},
  year          = {2019},
  eid           = {1850039}
}

@incollection{Sznitman1991,
  author        = {Sznitman, Alain-Sol},
  title         = {Topics in propagation of chaos},
  booktitle     = {\'{E}cole d'\'{E}t\'{e} de Probabilit\'{e}s de {Saint-Flour XIX---1989}},
  editor        = {Hennequin, Paul-Louis},
  series        = {Lecture Notes in Math.},
  volume        = {1464},
  publisher     = {Springer},
  address       = {Berlin},
  year          = {1991},
  pages         = {165--251}
}

@article{BossyTalay1997,
  author        = {Bossy, Mireille and Talay, Denis},
  title         = {A stochastic particle method for the {McKean--Vlasov} and the {Burgers} equation},
  journal       = {Math. Comp.},
  volume        = {66},
  number        = {217},
  year          = {1997},
  pages         = {157--192}
}

@article{BudhirajaDelMoralRubenthaler2013,
  author        = {Budhiraja, Amarjit and {Del Moral}, Pierre and Rubenthaler, Sylvain},
  title         = {Discrete time {Markovian} agents interacting through a potential},
  journal       = {ESAIM Probab. Stat.},
  volume        = {17},
  year          = {2013},
  pages         = {614--634}
}

@article{BudhirajaFan2017,
  author        = {Budhiraja, Amarjit and Fan, Wai-Tong Louis},
  title         = {Uniform in time interacting particle approximations for nonlinear equations of {Patlak--Keller--Segel} type},
  journal       = {Electron. J. Probab.},
  volume        = {22},
  year          = {2017},
  eid           = {8},
  pagetotal     = {37}
}

@article{JabirTalayTomasevic2018,
  author        = {Jabir, Jean-Fran{\c c}ois and Talay, Denis and Toma{\v s}evi{\'c}, Milica},
  title         = {Mean-field limit of a particle approximation of the one-dimensional parabolic-parabolic {Keller--Segel} model without smoothing},
  journal       = {Electron. Commun. Probab.},
  volume        = {23},
  year          = {2018},
  eid           = {84},
  pagetotal     = {14}
}

@article{FournierTomasevic2023,
  author        = {Fournier, Nicolas and Toma{\v s}evi{\'c}, Milica},
  title         = {Particle approximation of the doubly parabolic {Keller--Segel} equation in the plane},
  journal       = {J. Funct. Anal.},
  volume        = {285},
  number        = {7},
  year          = {2023},
  eid           = {110064}
}

@article{liu2019propagation,
  author        = {Liu, Jian-Guo and Yang, Rong},
  title         = {Propagation of chaos for the {Keller--Segel} equation with a logarithmic cut-off},
  journal       = {Methods Appl. Anal.},
  volume        = {26},
  number        = {4},
  year          = {2019},
  pages         = {319--348}
}

@article{jin2020random,
  author        = {Jin, Shi and Li, Lei and Liu, Jian-Guo},
  title         = {Random batch methods ({RBM}) for interacting particle systems},
  journal       = {J. Comput. Phys.},
  volume        = {400},
  year          = {2020},
  eid           = {108877}
}

@article{patlak1953random,
  author        = {Patlak, Clifford S.},
  title         = {Random walk with persistence and external bias},
  journal       = {Bull. Math. Biophys.},
  volume        = {15},
  year          = {1953},
  pages         = {311--338}
}

@article{stevens2000derivation,
  author        = {Stevens, Angela},
  title         = {The derivation of chemotaxis equations as limit dynamics of moderately interacting stochastic many-particle systems},
  journal       = {SIAM J. Appl. Math.},
  volume        = {61},
  number        = {1},
  year          = {2000},
  pages         = {183--212}
}

@article{liu2017random,
  author        = {Liu, Jian-Guo and Yang, Rong},
  title         = {A random particle blob method for the {Keller--Segel} equation and convergence analysis},
  journal       = {Math. Comp.},
  volume        = {86},
  number        = {304},
  year          = {2017},
  pages         = {725--745}
}

@misc{cai2024convergence,
  author        = {Cai, Zhenhao and Liu, Jian-Guo and Wang, Yuliang},
  title         = {Convergence of random batch method with replacement for interacting particle systems},
  howpublished  = {Preprint},
  year          = {2024},
  archivePrefix = {arXiv},
  eprint        = {2407.19315}
}

@article{blanchet2006two,
  author        = {Blanchet, Adrien and Dolbeault, Jean and Perthame, Beno{\^\i}t},
  title         = {Two-dimensional {Keller--Segel} model: optimal critical mass and qualitative properties of the solutions},
  journal       = {Electron. J. Differential Equations},
  volume        = {2006},
  year          = {2006},
  eid           = {44},
  pagetotal     = {33}
}

@article{shen2020unconditionally,
  author        = {Shen, Jie and Xu, Jie},
  title         = {Unconditionally bound preserving and energy dissipative schemes for a class of {Keller--Segel} equations},
  journal       = {SIAM J. Numer. Anal.},
  volume        = {58},
  number        = {3},
  year          = {2020},
  pages         = {1674--1695}
}

@article{fatkullin2012study,
  author        = {Fatkullin, Ibrahim},
  title         = {A study of blow-ups in the {Keller--Segel} model of chemotaxis},
  journal       = {Nonlinearity},
  volume        = {26},
  number        = {1},
  year          = {2013},
  pages         = {81--94}
}

@article{liu2018positivity,
  author        = {Liu, Jian-Guo and Wang, Li and Zhou, Zhennan},
  title         = {Positivity-preserving and asymptotic preserving method for {2D} {Keller--Segel} equations},
  journal       = {Math. Comp.},
  volume        = {87},
  number        = {311},
  year          = {2018},
  pages         = {1165--1189}
}

@article{havskovec2011convergence,
  author        = {Ha{\v{s}}kovec, Jan and Schmeiser, Christian},
  title         = {Convergence of a stochastic particle approximation for measure solutions of the {2D} {Keller--Segel} system},
  journal       = {Comm. Partial Differential Equations},
  volume        = {36},
  number        = {6},
  year          = {2011},
  pages         = {940--960}
}

@article{chertock2018high,
  author        = {Chertock, Alina and Epshteyn, Yekaterina and Hu, Hengrui and Kurganov, Alexander},
  title         = {High-order positivity-preserving hybrid finite-volume-finite-difference methods for chemotaxis systems},
  journal       = {Adv. Comput. Math.},
  volume        = {44},
  year          = {2018},
  pages         = {327--350}
}

@article{havskovec2009stochastic,
  author        = {Ha{\v{s}}kovec, Jan and Schmeiser, Christian},
  title         = {Stochastic particle approximation for measure valued solutions of the {2D} {Keller--Segel} system},
  journal       = {J. Stat. Phys.},
  volume        = {135},
  year          = {2009},
  pages         = {133--151}
}

@article{godinho2015propagation,
  author        = {Godinho, David and Qui{\~n}inao, Crist{\'o}bal},
  title         = {Propagation of chaos for a subcritical {Keller--Segel} model},
  journal       = {Ann. Inst. Henri Poincar{\'e} Probab. Stat.},
  volume        = {51},
  number        = {3},
  year          = {2015},
  pages         = {965--992}
}

@book{Grafakos2014,
  author        = {Grafakos, Loukas},
  title         = {Classical {Fourier} Analysis},
  series        = {Grad. Texts in Math.},
  volume        = {249},
  edition       = {3rd},
  publisher     = {Springer},
  address       = {New York},
  year          = {2014}
}

@book{InciKappelerTopalov2013,
  author        = {Inci, Hasan and Kappeler, Thomas and Topalov, Peter},
  title         = {On the Regularity of the Composition of Diffeomorphisms},
  series        = {Mem. Amer. Math. Soc.},
  volume        = {226},
  publisher     = {American Mathematical Society},
  address       = {Providence, RI},
  year          = {2013},
  note          = {No.~1062}
}

@book{ShenTangWang2011,
  author        = {Shen, Jie and Tang, Tao and Wang, Li-Lian},
  title         = {Spectral Methods: Algorithms, Analysis and Applications},
  series        = {Springer Ser. Comput. Math.},
  volume        = {41},
  publisher     = {Springer},
  address       = {Berlin, Heidelberg},
  year          = {2011}
}

@book{Thomee2006,
  author        = {Thom{\'e}e, Vidar},
  title         = {Galerkin Finite Element Methods for Parabolic Problems},
  series        = {Springer Ser. Comput. Math.},
  volume        = {25},
  edition       = {2nd},
  publisher     = {Springer},
  address       = {Berlin, Heidelberg},
  year          = {2006}
}

@article{ChenLiuShen2022,
  author        = {Chen, Wenbin and Liu, Qianqian and Shen, Jie},
  title         = {Error estimates and blow-up analysis of a finite-element approximation for the parabolic-elliptic {Keller--Segel} system},
  journal       = {Int. J. Numer. Anal. Model.},
  volume        = {19},
  number        = {2--3},
  year          = {2022},
  pages         = {275--298}
}

@article{EpshteynXia2019,
  author        = {Epshteyn, Yekaterina and Xia, Qing},
  title         = {Efficient numerical algorithms based on difference potentials for chemotaxis systems in {3D}},
  journal       = {J. Sci. Comput.},
  volume        = {80},
  number        = {1},
  year          = {2019},
  pages         = {26--59}
}

@article{Winkler2013Blowup,
  author        = {Winkler, Michael},
  title         = {Finite-time blow-up in the higher-dimensional parabolic--parabolic {Keller--Segel} system},
  journal       = {J. Math. Pures Appl. (9)},
  volume        = {100},
  number        = {5},
  year          = {2013},
  pages         = {748--767}
}

@article{FournierJourdain2017,
  author        = {Fournier, Nicolas and Jourdain, Benjamin},
  title         = {Stochastic particle approximation of the {Keller--Segel} equation and two-dimensional generalization of {Bessel} processes},
  journal       = {Ann. Appl. Probab.},
  volume        = {27},
  number        = {5},
  year          = {2017},
  pages         = {2807--2861}
}

@article{Cazacu2026,
  author        = {Cazacu, Nicoleta},
  title         = {Stochastic numerical approximation for nonlinear {Fokker--Planck} equations with singular kernels},
  journal       = {Stoch. Partial Differ. Equ. Anal. Comput.},
  volume        = {14},
  year          = {2026},
  pages         = {2881--2915}
}

@article{BarnettMaglandAfKlinteberg2019,
  author        = {Barnett, Alex H. and Magland, Jeremy and af Klinteberg, Ludvig},
  title         = {A parallel nonuniform fast {Fourier} transform library based on an exponential of semicircle kernel},
  journal       = {SIAM J. Sci. Comput.},
  volume        = {41},
  year          = {2019},
  pages         = {C479--C504}
}

@article{SalinCaillol2000,
  author        = {Salin, G. and Caillol, J.-M.},
  title         = {Ewald sums for {Yukawa} potentials},
  journal       = {J. Chem. Phys.},
  volume        = {113},
  year          = {2000},
  pages         = {10459--10463}
}

@article{DGVW,
  author        = {D{\"u}mbgen, Lutz and van de Geer, Sara A. and Veraar, Mark C. and Wellner, Jon A.},
  title         = {{Nemirovski}'s inequalities revisited},
  journal       = {Amer. Math. Monthly},
  volume        = {117},
  number        = {2},
  year          = {2010},
  pages         = {138--160}
}

@book{DelMoral2004,
  author        = {{Del Moral}, Pierre},
  title         = {Feynman--Kac Formulae: Genealogical and Interacting Particle Systems with Applications},
  series        = {Probab. Appl.},
  publisher     = {Springer},
  address       = {New York},
  year          = {2004}
}

@article{FournierGuillin2015,
  author        = {Fournier, Nicolas and Guillin, Arnaud},
  title         = {On the rate of convergence in {Wasserstein} distance of the empirical measure},
  journal       = {Probab. Theory Related Fields},
  volume        = {162},
  number        = {3--4},
  year          = {2015},
  pages         = {707--738}
}

@misc{Vuckovic2026,
  author        = {Vuckovic, James},
  title         = {Propagation of chaos for nonlinear {Markov} chains},
  howpublished  = {Preprint},
  year          = {2026},
  archivePrefix = {arXiv},
  eprint        = {2602.07537}
}

@article{BolleyGuillinVillani2007,
  author        = {Bolley, Fran{\c c}ois and Guillin, Arnaud and Villani, C{\'e}dric},
  title         = {Quantitative concentration inequalities for empirical measures on non-compact spaces},
  journal       = {Probab. Theory Related Fields},
  volume        = {137},
  number        = {3--4},
  year          = {2007},
  pages         = {541--593}
}

@article{BreschJabinWang2023,
  author        = {Bresch, Didier and Jabin, Pierre-Emmanuel and Wang, Zhenfu},
  title         = {Mean-field limit and quantitative estimates with singular attractive kernels},
  journal       = {Duke Math. J.},
  volume        = {172},
  number        = {13},
  year          = {2023},
  pages         = {2591--2641}
}

\appendix
\numberwithin{equation}{section}
\section*{Appendix}
Section~\ref{sm:intermediateproofs} gives the proofs for the intermediate
system, including the transport and energy estimates used to control
the discretization error. Section~\ref{sm:finite} proves the auxiliary
estimates for the particle system and Corollary~\ref{cor:polynomial}.
Section~\ref{app:ewald} describes the three-dimensional numerical implementation.

\section{Auxiliary proofs for the intermediate system in Section~\ref{sec:sipf}}\label{sm:intermediateproofs}

\subsection{Proof of Lemma~\ref{lemma_G}}\label{202611253}
\begin{proof}
Recall from \eqref{eq:green} that
$Y_\beta(\mathbf x)=e^{-\beta|\mathbf x|}/(4\pi|\mathbf x|)$ and
$G_{\delta t}=\sum_{\ell\in\mathbb Z^3}\nabla Y_\beta(\cdot+L\ell)$. Differentiating the radial function gives
\begin{equation}\label{202609256}
|\nabla Y_\beta(\mathbf x)|={e^{-\beta|\mathbf x|}(|\mathbf x|^{-2}+\beta|\mathbf x|^{-1})}/(4 \pi), 
\end{equation}
Using $\mathbb{R}^3=\bigcup_{\ell\in\mathbb{Z}^3}([-L/2,L/2)^3+L\ell)$ and then spherical coordinates gives
\begin{equation}\label{202609258}
    \begin{aligned}
\|G_{\delta t}\|_{L^1} \leq \sum_{\ell \in \mathbb{Z}^3} \int_{[-L/2,L/2)^3}|\nabla Y_\beta(\mathbf x+L \ell)| \mathrm{d} {\mathbf x}  =\int_{\mathbb{R}^3}|\nabla Y_\beta(\mathbf x)| \mathrm{d} {\mathbf  x}=\frac{2}{\beta} . 
\end{aligned}
\end{equation}
Differentiating $\nabla Y_\beta$ gives, for \(m=0,1,2\),
\begin{equation}\label{202609254}
|D^m\nabla Y_\beta(\mathbf x)|
\leq
C_m e^{-\beta|\mathbf x|}
\sum_{a=0}^{m+1}
\frac{\beta^a}{|\mathbf x|^{m+2-a}},
\quad x\neq0.
\end{equation}
For $\mathbf x\in[-L/2,L/2)^3$,
$|\mathbf x+L\ell|\ge d_{\mathbb T_L^3}(\mathbf x,0)$ and $\beta\ge k$.
Grouping the images by $|\ell|_\infty:=\max_i|\ell_i|=n$ gives
\begin{equation*}
    \sup_{\mathbf x\in[-L/2,L/2)^3}
\sum_{\ell\in\mathbb Z^3}
e^{-\beta|\mathbf x+L\ell|/2} \leq 1+\sum_{n=1}^{\infty}(24 n^2+2) e^{-k L n / 4}
\leq C_{L,k}.
\end{equation*}
Splitting the exponential in \eqref{202609254} into two equal factors,
we use one to obtain $e^{-\beta d_{\mathbb T_L^3}(\mathbf x,0)/2}$
and sum the other as above. This proves \eqref{202609252}. For $m=0$, the inequality $(1+s)e^{-s/2}\le C$ for $s\ge0$ gives
$|G_{\delta t}(\mathbf x)|\le C_{L,k}d_{\mathbb T_L^3}(\mathbf x,0)^{-2}$
away from the origin. Integrating over the ball of radius $r<L/4$
gives the bound $4\pi C_{L,k}\int_0^r ds=4\pi C_{L,k}r$.
Together with \eqref{202609258}, this proves \eqref{202609251}.

Finally, periodicity and \eqref{202609258} imply
\begin{equation}\label{2026092510}
\|G_{\delta t}(\cdot-\xi)-G_{\delta t}\|_{L^1}
\leq
\int_{\mathbb R^3}
|
\nabla Y_\beta(\mathbf x-[\xi]_L)-\nabla Y_\beta(\mathbf x)
|\,\mathrm{d}x\le\frac{4}{\beta}.
\end{equation}
The case $d=0$ of \eqref{202609253} is immediate. For $d>0$, we split
the integral in \eqref{2026092510} at $|\mathbf x|=2d$.
By \eqref{202609256}, $|\nabla Y_\beta(\mathbf x)|\le C|\mathbf x|^{-2}$.
Translating the first term by $[\xi]_L$, we bound the integral over
$|\mathbf x|\le2d$ by $2\int_{|\mathbf x|\le3d}|\nabla Y_\beta(\mathbf x)|\,d\mathbf x
\le Cd$.
On \(|\mathbf x|>2d\), the mean value theorem and \eqref{202609254} give
\begin{equation}\label{2026092512}
\begin{aligned}
&\int_{|\mathbf x|>2d}
|
\nabla Y_\beta(\mathbf x-[\xi]_L)-\nabla Y_\beta(\mathbf x)
|\,\mathrm{d}\mathbf x\\
\le& \int_{|\mathbf x|>2d} Cd\,e^{-\beta|\mathbf x|/2}
\Big(
\frac{1}{|\mathbf x|^3}
+\frac{\beta}{|\mathbf x|^2}
+\frac{\beta^2}{|\mathbf x|}
\Big) \mathrm{d}\mathbf x
\leq 
Cd\Big(1+\log_+\frac{1}{\beta d}\Big).
\end{aligned}
\end{equation}
Combining \eqref{2026092510}-\eqref{2026092512} proves \eqref{202609253}.
\end{proof}

\subsection{Stability of the shifted quadrature}\label{202611257}
\begin{lemma}\label{202610301}
Let $L>0$, $\beta\ge k>0$, and $1\le q\le\infty$.
For every even integer $H\ge2$, the shifted midpoint rule
\eqref{202609295} with the force \eqref{eq:green} satisfies
\begin{align}
 \|\mathcal Q_H[G_{\delta t},f]\|_{L^q}
 &\le C_{L,k}\beta^{-1}\|f\|_{L^q},
 && f\in L^q(\mathbb T_L^3), \label{202609302}\\
 \|\mathcal Q_H[G_{\delta t},f]\|_{L^q}
 &\le C_{L,k}\beta^{-2}\|\nabla f\|_{L^q},
 && f\in W^{1,q}(\mathbb T_L^3). \label{202609303}
\end{align}
The constants $C_{L,k}$ are independent of $H$, $\beta$, and $q$.
\end{lemma}

\begin{proof}
Let $h=L/H$ and recall the nodes $\mathcal Z_H$ defined
in \eqref{202609304}. Since $|\mathbf z|\ge\sqrt3h/2$,
the shells
$(\ell-\tfrac12)h\le|\mathbf z|<(\ell+\tfrac12)h,
 (\ell\ge1)$,
cover all the nodes. The disjoint cubes of side $h$ centred
at the nodes in each shell lie in an enlarged shell of volume
at most $C\ell^2h^3$. Thus each shell contains at most
$C\ell^2$ nodes.

For $j=0,1$, using \eqref{202609252} with $m=0$ and
$|\mathbf z|\ge\ell h/2$, we obtain
\[
 h^3\sum_{\mathbf z\in\mathcal Z_H}
 |\mathbf z|^j|G_{\delta t}(\mathbf z)|
 \le C_{L,k}h^{j+1}
 \sum_{\ell\ge1}
 (\ell^j+\beta h\ell^{j+1})e^{-\beta h\ell/4}.
\]
For fixed $c>0$ and $a=0,1,2,3$, the boundedness of
$x^ae^{-cx/2}$ on $[0,\infty)$ gives
\begin{equation}\label{202611162}
\begin{aligned}
 u^{a+1}\sum_{\ell\ge1}\ell^ae^{-cu\ell}
 &\le C_{a,c}u\sum_{\ell\ge1}e^{-cu\ell/2}
 =C_{a,c}\frac{u}{e^{cu/2}-1}
 \le C_{a,c},\quad u>0,
\end{aligned}
\end{equation}
where we used $e^x-1\ge x$.
Applying \eqref{202611162} with $u=\beta h$, $c=1/4$,
and $a=j,j+1$, we obtain
\begin{equation}\label{202609301}
\begin{aligned}
 h^3\sum_{\mathbf z\in\mathcal Z_H}
 |\mathbf z|^j|G_{\delta t}(\mathbf z)|
 &\le C_{L,k}h^{j+1}(\beta h)^{-j-1}
 =C_{L,k}\beta^{-j-1},\quad j=0,1.
\end{aligned}
\end{equation}
The triangle inequality in $L^q$ and \eqref{202609301}
with $j=0$ yield \eqref{202609302}.
To prove \eqref{202609303}, we use the symmetry
$\mathcal Z_H=-\mathcal Z_H$ and the oddness of $G_{\delta t}$
to rewrite \eqref{202609295} as
\begin{equation}\label{202610157}
 \mathcal Q_H[G_{\delta t},f](\mathbf x)
 =h^3\sum_{\mathbf z\in\mathcal Z_H}
 G_{\delta t}(\mathbf z)
 [f(\mathbf x-\mathbf z)-f(\mathbf x)].
\end{equation}
The translation estimate
$\|f(\cdot-\mathbf z)-f\|_{L^q}
\le|\mathbf z|\|\nabla f\|_{L^q}$
and \eqref{202609301} with $j=1$ yield \eqref{202609303}.
\end{proof}

\subsection{Proof of Lemma~\ref{lem:shifted-quadrature}}\label{202611258}
\begin{proof}
Let $h=L/H$. For each node $\mathbf z\in\mathcal Z_H$ in \eqref{202609304},
set $Q_{\mathbf z}=\mathbf z+[-h/2,h/2)^3$.
These cells partition $\mathbb T_L^3$, each has volume $h^3$,
and their centres satisfy $d_{\mathbb T_L^3}(\mathbf z,0)\ge\sqrt3h/2$. We first prove a pointwise estimate for $f\in W^{2,\infty}(\mathbb T_L^3)$.
For fixed $\mathbf x$, set
\[
 \Psi_{\mathbf x}(\mathbf y)
    =G_{\delta t}(\mathbf y)[f(\mathbf x-\mathbf y)-f(\mathbf x)].
\]
For $r=d_{\mathbb{T}_L^3}(\mathbf{y}, 0)>0$, the case $m=0$ of \eqref{202609252} and the mean value theorem give
\begin{align}
    &|G_{\delta t}(\mathbf{y})| \leq C_{L, k} e^{-\beta r / 2}(r^{-2}+\beta r^{-1}) \leq {C_{L, k}}r^{-2},\notag\\
    &|f(\mathbf{x}-\mathbf{y})-f(\mathbf{x})| \leq r\|\nabla f\|_{L^\infty} ,\label{202610155}\\
    &|\Psi_{\mathbf x}(\mathbf y)| \leq Cr^{-1}{\|\nabla f\|_{L^\infty} }.\label{202610156}
    \end{align}
Since $\int_{\mathbb T_L^3}G_{\delta t}=0$, we can
subtract the integral from \eqref{202610157} in the form
\begin{equation}\label{202610091}
\mathcal{Q}_H[G_{\delta t}, f](\mathbf{x})-(G_{\delta t} * f)(\mathbf{x})=\sum_{\mathbf{z} \in \mathcal{Z}_H}(h^3 \Psi_{\mathbf{x}}(\mathbf{z})-\int_{Q_{\mathbf{z}}} \Psi_{\mathbf{x}}(\mathbf{y}) \mathrm{d} \mathbf{y}) . 
\end{equation}
To estimate \eqref{202610091}, we define the near and far index sets by
\begin{equation*}
\mathcal{Z}^{\mathrm{near}}_H:=\{\mathbf{z} \in \mathcal{Z}_H: \inf _{\mathbf{y} \in Q_{\mathbf{z}}} d_{\mathbb{T}_L^3}(\mathbf{y}, 0) \leq 2 h\}, \quad \mathcal{Z}^{\mathrm{far}}_H:=\mathcal{Z}_H \backslash \mathcal{Z}^{\mathrm{near}}_H . 
\end{equation*}
For $\mathbf{z} \in \mathcal{Z}_H^{\text {near }}$, we choose $\mathbf{y}_{\mathbf{z}} \in \bar Q_{\mathbf{z}}$ with $d_{\mathbb{T}_L^3}\left(\mathbf{y}_{\mathbf{z}}, 0\right) \leq 2 h$. If $\mathbf{y} \in Q_{\mathbf{z}}$, then
$$
\begin{aligned}
& d_{\mathbb{T}_L^3}(\mathbf{y}, 0) \leq d_{\mathbb{T}_L^3}\left(\mathbf{y}, \mathbf{y}_{\mathbf{z}}\right)+d_{\mathbb{T}_L^3}\left(\mathbf{y}_{\mathbf{z}}, 0\right) \leq(2+\sqrt{3}) h:=C_0h, \\
& d_{\mathbb{T}_L^3}(\mathbf{z}, 0) \leq d_{\mathbb{T}_L^3}\left(\mathbf{z}, \mathbf{y}_{\mathbf{z}}\right)+d_{\mathbb{T}_L^3}\left(\mathbf{y}_{\mathbf{z}}, 0\right) \leq(2+{\sqrt{3}}/{2}) h .
\end{aligned}
$$
Consequently, $
\bigcup_{\mathbf{z} \in \mathcal{Z}_H^{\text {near }}} Q_{\mathbf{z}}\subset\{\mathbf{y}: d_{\mathbb{T}_L^3}(\mathbf{y}, 0) \leq C_0 h\}$. Since the centers form an $h$-spaced grid, the second inequality also shows that
$
\# \mathcal{Z}_H^{\text {near }} \leq {(C_0h)^3}/{(h/2)^3} =(4+2\sqrt{3})^3.
$
Integrating \eqref{202610156} over the first ball gives
\begin{equation}\label{202610158}
\begin{aligned}
 \sum_{\mathbf z\in\mathcal Z_H^{\rm near}}
         \int_{Q_{\mathbf z}}|\Psi_{\mathbf x}(\mathbf y)|\,d\mathbf y
 \le C\|\nabla f\|_{L^\infty}\int_0^{C_0h}r\,dr
    \le Ch^2\|\nabla f\|_{L^\infty}.
\end{aligned}
\end{equation}
Similarly, since $d_{\mathbb{T}_L^3}(\mathbf{z}, 0) \geq(\sqrt{3} / 2) h\;(\mathbf{z}\in Q_{\mathbf{z}})$, we derive
\begin{equation}\label{202610159}
\begin{aligned}
\sum_{\mathbf{z} \in \mathcal{Z}_H^{\mathrm{near}}}h^3 |\Psi_{\mathbf{x}}(\mathbf{z})| & \leq C h^3 \sum_{\mathbf{z} \in \mathcal{Z}_H^{\text {near }}}h^{-1}\|\nabla f\|_{L^\infty}\leq C h^2\|\nabla f\|_{L^\infty}.
\end{aligned}
\end{equation}
Thus \eqref{202610158}-\eqref{202610159} give
\begin{equation}\label{2026101516}
    \Big|\sum_{\mathbf{z} \in \mathcal{Z}_H^{\mathrm{near}}}(h^3 \Psi_{\mathbf{x}}(\mathbf{z})-\int_{Q_{\mathbf{z}}} \Psi_{\mathbf{x}}(\mathbf{y}) \mathrm{d} \mathbf{y}) \Big| \leq C h^2\|\nabla f\|_{L^\infty} .
\end{equation}
For $\mathbf{z} \in \mathcal{Z}_H^{\text {far }}$, the midpoint rule on the symmetric cell $Q_{\mathbf{z}}$ gives
\begin{equation}\label{2026101511}
    |h^3 \Psi_{\mathbf{x}}(\mathbf{z})-\int_{Q_{\mathbf{z}}} \Psi_{\mathbf{x}}(\mathbf{y}) \mathrm{d} \mathbf{y}| \leq C h^5 \sup _{\mathbf{y} \in Q_{\mathbf{z}}}|D^2 \Psi_{\mathbf{x}}(\mathbf{y})| .
\end{equation}
The bounds \eqref{202609252} at orders $0,1,2$ and \eqref{202610155}
then give, with $r=d_{\mathbb T_L^3}(\mathbf y,0)$,
\begin{equation}\label{2026101512}
\begin{aligned}
 |D^2\Psi_{\mathbf x}(\mathbf y)|
 &\le C(r|D^2G_{\delta t}(\mathbf y)|
                 +|DG_{\delta t}(\mathbf y)|)
                 \|\nabla f\|_{L^\infty}
       +C|G_{\delta t}(\mathbf y)|\|\nabla^2f\|_{L^\infty}\\
 &\le C_{L,k}e^{-\beta r/4}
       (
       {r^{-3}}{\|\nabla f\|_{L^\infty}}
       +{r^{-2}}{\|\nabla^2f\|_{L^\infty}}
       ),
\end{aligned}
\end{equation}
To estimate the contribution of the far cells, we group the nodes
according to their distance from the origin. For $m\ge2$, set
\[
 \mathcal Z_{H,m}^{\rm far}
 :=
 \{\mathbf z\in\mathcal Z_H^{\rm far}:
 mh\le d_{\mathbb T_L^3}(\mathbf z,0)<(m+1)h\}.
\]
As in the proof of Lemma~\ref{202610301}, we have
$\#\mathcal Z_{H,m}^{\rm far}\le Cm^2$.
For $\mathbf z\in\mathcal Z_{H,m}^{\rm far}$ and
$\mathbf y\in Q_{\mathbf z}$, the triangle inequality gives
$r=d_{\mathbb T_L^3}(\mathbf y,0)
 \ge d_{\mathbb T_L^3}(\mathbf z,0)
       -d_{\mathbb T_L^3}(\mathbf y,\mathbf z)
 \ge mh-\sqrt3h/2\ge mh/2$.
Thus, by \eqref{2026101511} and \eqref{2026101512},
with $u=\beta h$, we obtain
\begin{equation}\label{2026101513}
\begin{aligned}
 &\Big|\sum_{\mathbf z\in\mathcal Z_H^{\rm far}}
 \Big(h^3\Psi_{\mathbf x}(\mathbf z)
 -\int_{Q_{\mathbf z}}\Psi_{\mathbf x}(\mathbf y)
 \,\mathrm d\mathbf y\Big)\Big|\le Ch^5\sum_{m=2}^{\infty}
 \sum_{\mathbf z\in\mathcal Z_{H,m}^{\rm far}}
 \sup_{\mathbf y\in Q_{\mathbf z}}
 |D^2\Psi_{\mathbf x}(\mathbf y)|\\
 \le\;& Ch^2\|\nabla f\|_{L^\infty}
 \sum_{m=1}^{\infty}\frac{e^{-um/8}}{m}
 +Ch^3\|\nabla^2f\|_{L^\infty}
 \sum_{m=1}^{\infty}e^{-um/8}\\
 \le\;&Ch^2(1+\log(1+(\beta h)^{-1}))
 \|\nabla f\|_{L^\infty}
 +C{h^2}/{\beta}\|\nabla^2f\|_{L^\infty},
\end{aligned}
\end{equation}
where we use $e^{u/8}-1\ge u/8$,
$\sum_{m=1}^{\infty}{e^{-um/8}}/{m}
 =-\log(1-e^{-u/8})\le C(1+\log(1+u^{-1}))$ and
 $\sum_{m=1}^{\infty}e^{-um/8}
={1}/{(e^{u/8}-1)}\le{8}/{u}$.
Substituting \eqref{2026101516} and \eqref{2026101513} into \eqref{202610091} gives the intermediate pointwise estimate
\begin{equation}\label{2026101514}
    \begin{aligned}
&\|\mathcal{Q}_H[G_{\delta t}, f]-(G_{\delta t} * f)\|_{L^{\infty}} \\
\leq \;& C_{L, k} \tfrac{L^2}{H^2}\big[1+\log \big(1+\tfrac{H}{\beta L}\big)\big]\|\nabla f\|_{L^{\infty}} +C_{L, k}\tfrac{L^2}{\beta H^2}\|\nabla^2 f\|_{L^{\infty}} .
\end{aligned}
\end{equation}
Now let $f \in W^{j+2, \infty}\left(\mathbb{T}_L^3\right)$. For every multi-index $\alpha$ with $|\alpha| \leq j$, one has $D^\alpha f \in W^{2, \infty}\left(\mathbb{T}_L^3\right)$. 
Applying \eqref{2026101514} to $D^\alpha f$, using $\|u\|_{L^2} \leq L^{3 / 2}\|u\|_{L^{\infty}}$, and summing over $|\alpha| \leq j$ ends the proof,
where we used the standard equivalence between the integer $H^j$ norm and the sum of the $L^2$ norms of derivatives of order at most $j$.
\end{proof}

\subsection{Proof of Lemma~\ref{202610087}}\label{2026112510}
\begin{proof}
The map
$\mathbf y\mapsto\mathbf y+\chi\delta t\nabla c(\mathbf y,t_n)$
transports the density $\rho(t_n)$. Convolution with
$\Gamma_{\delta t}^{\mu}$ then accounts for diffusion. Thus
\begin{equation}\label{sm:rho-star-pushforward}
\rho_{n+1}^*:=e^{\mu \delta t \Delta}\left(\operatorname{Id}+\chi \delta t \nabla c\left(\cdot, t_n\right)\right)_{\#} \rho(t_n) ,
\end{equation}
where $\operatorname{Id}(\mathbf{x})=\mathbf{x}$ and $\#$ denotes pushforward.
By \eqref{ks_system}, $\rho_t=\mu\Delta\rho-\chi\nabla\cdot(\rho\nabla c)$
and $\epsilon c_t=\Delta c-k^2c+\rho$. Differentiating the latter gives
$\epsilon c_{tt}=\Delta c_t-k^2c_t+\rho_t$.
Assumption~\ref{assump1} and the Sobolev product estimates then give
\begin{equation}\label{202612041}
     \sup_{t\le T}\bigl(
 \|\rho_t(t)\|_{H^{r+2}}+\|c_t(t)\|_{H^{r+4}}
 +\|c_{tt}(t)\|_{H^{r+2}}
 +\|\partial_t(\rho\nabla c)(t)\|_{H^{r+2}}\bigr)\le C.
\end{equation}
For $0\le\theta\le1$, set $b=\chi\nabla c$,
$\Phi_\theta=\operatorname{Id}+\theta\delta t\,b(\cdot,t_n)$, and
$g_\theta=(\Phi_\theta)_\#\rho(t_n)$.
Then $g_0=\rho(t_n)$ and $\rho_{n+1}^*=e^{\mu\delta t\Delta}g_1$.
Since Assumption~\ref{assump1} bounds $\|Db(t_n)\|_{L^\infty}$
uniformly in $n$, we may choose $\delta t_0$ so that for
$0<\delta t\le\delta t_0$,
\[
 \sup_{0\le\theta\le1}\|D\Phi_\theta-I\|_{L^\infty}\le 1/2,
 \quad \|D\Phi_\theta^{-1}\|_{L^\infty}\le2,
 \quad 2^{-3}\le\det D\Phi_\theta\le(3/2)^3.
\]
We use the composition and inverse results of
\cite[Lemmas~2.7-2.8 and Remark~1.3]{InciKappelerTopalov2013}.
Here $\Phi_\theta-\operatorname{Id}$ is bounded in $H^{r+3}$,
$r+3>3/2+1$, and the displayed Jacobian bounds are uniform.
The change-of-variables formula then gives
\begin{equation}\label{202611259}
     (\Phi_\theta)_\#v
   =\Big(\frac{v}{\det D\Phi_\theta}\Big)\circ\Phi_\theta^{-1},
 \quad
 \|(\Phi_\theta)_\#v\|_{H^{r+2}}
                 \le C_{T,\epsilon}\|v\|_{H^{r+2}}.
\end{equation}
 For a smooth periodic test function $\varphi$, the pushforward identity is
\begin{equation}\label{202610081}
 \int_{\mathbb T_L^3}\varphi(\mathbf y)g_\theta(\mathbf y)\,d\mathbf y
 =\int_{\mathbb T_L^3}\varphi(\Phi_\theta(\mathbf x))
                                      \rho(\mathbf x,t_n)\,d\mathbf x.
\end{equation}
Differentiation in $\theta$ and integration by parts give
$\partial_\theta g_\theta
   =-\delta t\sum_i\partial_i[(\Phi_\theta)_\#(\rho(t_n)b_i(t_n))]$ and $
 \partial_\theta g_\theta|_{\theta=0}
   =-\delta t\nabla\cdot(\rho b)(t_n)$.
Since $\partial_\theta\Phi_\theta=\delta t\,b(t_n)$ is independent of
$\theta$, a second differentiation gives
$\partial_\theta^2g_\theta
 =\delta t^2\sum_{i,j}\partial_i\partial_j
      [(\Phi_\theta)_\#(\rho(t_n)b_i(t_n)b_j(t_n))]$. Hence,
\eqref{202611259} and the Sobolev product estimate imply
\[
 \sup_{0\le\theta\le1}\|\partial_\theta^2g_\theta\|_{H^r}
 \le C_{T,\epsilon}\delta t^2
       \|\rho(t_n)b(t_n)\otimes b(t_n)\|_{H^{r+2}}
 \le C_{T,\epsilon}\delta t^2.
\]
The integral Taylor formula
$g_1-g_0-\partial_\theta g_\theta|_{\theta=0}
=\int_0^1(1-\theta)\partial_\theta^2g_\theta\,d\theta$ gives
\begin{equation}\label{202610083}
 \|g_1-\rho(t_n)+\delta t\nabla\cdot(\rho b)(t_n)\|_{H^r}
                                      \le C_{T,\epsilon}\delta t^2.
\end{equation}
Duhamel's formula for \eqref{ks_system} gives
\begin{equation}\label{202610084}
 \rho(t_{n+1})=e^{\mu\delta t\Delta}\rho(t_n)
   -\int_0^{\delta t}e^{\mu(\delta t-u)\Delta}
                           \nabla\cdot(\rho b)(t_n+u)\,du.
\end{equation}
We separate the change in the flux from the change in the semigroup.
Heat contraction and Assumption~\ref{assump1} yield
\[
\begin{aligned}
 &\Big\|\int_0^{\delta t}e^{\mu(\delta t-u)\Delta}
    \nabla\cdot[(\rho b)(t_n+u)-(\rho b)(t_n)]\,du\Big\|_{H^r}\\
 \le\;&\int_0^{\delta t}\int_0^u
       \|\partial_t(\rho b)(t_n+s)\|_{H^{r+1}}\,ds\,du
 \le C_{T,\epsilon}\delta t^2.
\end{aligned}
\]
For the semigroup difference, we use
$I-e^{\mu u\Delta}=-\mu\int_0^u e^{\mu s\Delta}\Delta\,ds$ to obtain
\[
\begin{aligned}
 &\Big\|\int_0^{\delta t}
  [e^{\mu(\delta t-u)\Delta}-e^{\mu\delta t\Delta}]
                      \nabla\cdot(\rho b)(t_n)\,du\Big\|_{H^r}\le\mu\int_0^{\delta t}u\,\|(\rho b)(t_n)\|_{H^{r+3}}\,du
 \le C_{T,\epsilon}\delta t^2.
\end{aligned}
\]
Substituting these bounds into \eqref{202610084} gives
\begin{equation}\label{202610085}
 \|\rho(t_{n+1})-e^{\mu\delta t\Delta}
       [\rho(t_n)-\delta t\nabla\cdot(\rho b)(t_n)]\|_{H^r}
 \le C_{T,\epsilon}\delta t^2.
\end{equation}
Finally, we use \eqref{sm:rho-star-pushforward} and the contraction
of the heat semigroup to combine \eqref{202610083} and \eqref{202610085}:
\[
\begin{aligned}
 \|\rho_{n+1}^*-\rho(t_{n+1})\|_{H^r}
 \le{} &\|e^{\mu\delta t\Delta}
    [g_1-\rho(t_n)+\delta t\nabla\cdot(\rho b)(t_n)]\|_{H^r}\\
 &+\|\rho(t_{n+1})-e^{\mu\delta t\Delta}
      [\rho(t_n)-\delta t\nabla\cdot(\rho b)(t_n)]\|_{H^r}\\
 \le{} &\|g_1-\rho(t_n)+\delta t\nabla\cdot(\rho b)(t_n)\|_{H^r}
                + C_{T,\epsilon}\delta t^2
 \le C_{T,\epsilon}\delta t^2.
\end{aligned}
\]
This proves \eqref{2026100426}.
\end{proof}

\subsection{Heat regularization of a divergence}\label{2026112511}
\begin{lemma}[Heat regularization of a divergence perturbation]
\label{lem:heat-divergence}
Let $d\ge1$, $L,\mu>0$, $s\in\mathbb R$, and $\delta t>0$.
For $u\in H^s(\mathbb T_L^d)$ and
$J\in H^s(\mathbb T_L^d;\mathbb R^d)$,
\begin{equation}\label{202610231}
 \|e^{\mu\delta t\Delta}(u-\delta t\nabla\cdot J)\|_{H^s}^2
 \le \|u\|_{H^s}^2+\frac{\delta t}{2\mu}\|J\|_{H^s}^2.
\end{equation}
\end{lemma}
\begin{proof}
For $a>0$ and $p,q\in\mathbb C$, the weighted Cauchy-Schwarz inequality gives
\[
 |p+q|^2
 \le e^{2a}|p|^2+\frac{e^{2a}}{e^{2a}-1}|q|^2.
\]
At each nonzero frequency $\omega_{\mathbf j}=2\pi\mathbf j/L$,
take $a=\mu\delta t|\omega_{\mathbf j}|^2$,
$p=\mathcal F_{\mathbf j}[u]$, and
$q=-i\delta t\,\omega_{\mathbf j}\cdot\mathcal F_{\mathbf j}[J]$.
Since $e^{2a}-1\ge2a$, we obtain
\[
 e^{-2\mu\delta t|\omega_{\mathbf j}|^2}
   |\mathcal F_{\mathbf j}[u]-i\delta t\,\omega_{\mathbf j}
                                      \cdot\mathcal F_{\mathbf j}[J]|^2
\le |\mathcal F_{\mathbf j}[u]|^2
       +\frac{\delta t^2|\omega_{\mathbf j}|^2}
                    {2\mu\delta t|\omega_{\mathbf j}|^2}
                                     |\mathcal F_{\mathbf j}[J]|^2=|\mathcal F_{\mathbf j}[u]|^2
                    +\frac{\delta t}{2\mu}|\mathcal F_{\mathbf j}[J]|^2.
\]
At $\mathbf j=\mathbf 0$, the divergence term vanishes and the heat
multiplier equals one, so
$\mathcal F_{\mathbf 0}[e^{\mu\delta t\Delta}(u-\delta t\nabla\cdot J)]
=\mathcal F_{\mathbf 0}[u]$.
Summing over all frequencies with the weights in \eqref{eq:sobolev-norms}
gives
\[
\begin{aligned}
 &\big\|e^{\mu\delta t\Delta}
       (u-\delta t\nabla\cdot J)\big\|_{H^s}^2\\
 =\;&L^d|\mathcal F_{\mathbf 0}u|^2+L^d\sum_{\mathbf j\ne\mathbf 0}
 (1+|\boldsymbol\omega_{\mathbf j}|^2)^s
 e^{-2\mu\delta t|\boldsymbol\omega_{\mathbf j}|^2}
 \left|\mathcal F_{\mathbf j}u
   -i\delta t\,\boldsymbol\omega_{\mathbf j}\cdot
                   \mathcal F_{\mathbf j}J\right|^2\\
 \le\;& L^d\sum_{\mathbf j\in\mathbb Z^d}
       (1+|\boldsymbol\omega_{\mathbf j}|^2)^s
                         |\mathcal F_{\mathbf j}u|^2+\frac{\delta t}{2\mu}L^d
       \sum_{\mathbf j\ne\mathbf 0}
       (1+|\boldsymbol\omega_{\mathbf j}|^2)^s
                         |\mathcal F_{\mathbf j}J|^2\\
 \le\;& \|u\|_{H^s}^2
       +\frac{\delta t}{2\mu}\|J\|_{H^s}^2.
\end{aligned}
\]
This proves \eqref{202610231}.
\end{proof}

\subsection{Stability of transport followed by diffusion}\label{2026112512}
\begin{lemma}[Stability of a transport-diffusion step]
\label{lem:transport-diffusion}
Fix $B>0$ and an integer $r\ge3$. Let $\rho_1,\rho_2\in H^r$ be real-valued and suppose that $v_1,v_2\in H^{r+1}(\mathbb T_L^3;\mathbb R^3)$ satisfy
$\|v_1\|_{H^{r+1}}+\|v_2\|_{H^{r+1}}\le B$.
For sufficiently small $\delta t>0$, the maps
$
 \Phi_i(\mathbf x)=\mathbf x+\delta t\,v_i(\mathbf x)\; (i=1,2)$,
are diffeomorphisms of $\mathbb T_L^3$, and
\begin{equation}\label{202610232}
\begin{aligned}
 &\|e^{\mu\delta t\Delta}
          [ (\Phi_1)_\#\rho_1-(\Phi_2)_\#\rho_2 ]\|_{H^r}^2\\
 \le\;& e^{C\delta t}\|\rho_1-\rho_2\|_{H^r}^2
       +C\delta t\|\rho_2\|_{H^r}^2\|v_1-v_2\|_{H^r}^2.
\end{aligned}
\end{equation}
The upper bound on $\delta t$ and the constant $C$ depend only on
$L,r,\mu,B$. Here $\#$ denotes pushforward, as in \eqref{sm:rho-star-pushforward}.
\end{lemma}
\begin{proof}
\emph{Step 1: bounds for the transport maps.}\par\nopagebreak
Since $r>3/2$, Sobolev embedding gives
$\|Dv_1\|_{L^\infty}+\|Dv_2\|_{L^\infty}\le C_{L,r}B$.
Choose $\delta t$ so that $\delta t\,C_{L,r}B\le1/2$.
For $0\le\theta\le1$, consider the maps
\[
\begin{aligned}
     &\Phi_{i,\theta}:=(1-\theta)\operatorname{Id}+\theta\Phi_i
       =\operatorname{Id}+\theta\delta t\,v_i
       \quad(i=1,2),\\
 &\Psi_\theta:=(1-\theta)\Phi_2+\theta\Phi_1
       =\operatorname{Id}
          +\delta t[(1-\theta)v_2+\theta v_1].
\end{aligned}
\]
The time-step condition implies, for each of these maps $\Phi$,
\[
 \|D\Phi-I\|_{L^\infty}
 \le\delta t(\|Dv_1\|_{L^\infty}
                  +\|Dv_2\|_{L^\infty})
 \le\tfrac12.
\]
Writing $\Phi=\operatorname{Id}+w$, the equation
$\Phi(\mathbf x)=\mathbf y$ becomes
$\mathbf x=\mathbf y-w(\mathbf x)$. Since
$\|Dw\|_{L^\infty}\le\tfrac12$, the contraction mapping theorem on $\mathbb R^3$ gives
a unique inverse. The periodicity of $w$ makes this inverse well-defined
on $\mathbb T_L^3$. Moreover, for every vector $\boldsymbol\xi$,
$ \tfrac12|\boldsymbol\xi|
 \le |D\Phi\,\boldsymbol\xi|
 \le\tfrac32|\boldsymbol\xi|$.
Hence $D\Phi$ is invertible and
\[
 \|D\Phi^{-1}\|_{L^\infty}\le2,
 \quad
 2^{-3}\le\det D\Phi\le(3/2)^3.
\]
Moreover, $\|\Phi-\operatorname{Id}\|_{H^{r+1}}\le\delta t B$.
The composition and inverse estimates in
\cite[Lemmas~2.7-2.8 and Remark~1.3]{InciKappelerTopalov2013}
therefore apply uniformly, since $r+1>3/2+1$ and the Jacobians have a
positive lower bound. In particular, for scalar or vector-valued $f\in H^r$,
\begin{equation}\label{202611171}
     \|\Phi_\# f\|_{H^r}
 =\Big\|\Big(\frac f{\det D\Phi}\Big)\circ\Phi^{-1}\Big\|_{H^r}
 \le C\|f\|_{H^r}.
\end{equation}

\emph{Step 2: propagation of the density difference under one map.}\par\nopagebreak
Set $g_\theta=(\Phi_{1,\theta})_\#(\rho_1-\rho_2)$
for $0\le\theta\le1$.
Differentiating against a test function as in \eqref{202610081} gives
\[
 \partial_\theta g_\theta
  +\delta t\nabla\cdot
       [(v_1\circ\Phi_{1,\theta}^{-1})g_\theta]=0.
\]
For smooth data, differentiate the transport equation through order
$r$, integrate the leading transport term by parts and use the
Leibniz rule on the remaining products. Weighting the squared
derivative norms by the coefficients of $(1+|\omega|^2)^r$ gives
the Fourier norm. Since $r>5/2$, the Sobolev product estimates
and Step 1 give, by approximation,
\[
 \frac d{d\theta}\|g_\theta\|_{H^r}^2
 \le C\delta t\|v_1\circ\Phi_{1,\theta}^{-1}\|_{H^{r+1}}
                  \|g_\theta\|_{H^r}^2
 \le C\delta t\|g_\theta\|_{H^r}^2.
\]
Integration over $0\le\theta\le1$ gives
\begin{equation}\label{202610235}
 \|(\Phi_1)_\#(\rho_1-\rho_2)\|_{H^r}^2
 \le e^{C\delta t}\|\rho_1-\rho_2\|_{H^r}^2.
\end{equation}

\emph{Step 3: the velocity difference and heat regularization.}\par\nopagebreak
For the interpolating map $\Psi_\theta$ defined in Step 1
and a smooth periodic test function $\varphi$, the pushforward identity gives
\[
\begin{aligned}
 \frac d{d\theta}\int_{\mathbb T_L^3}
                \varphi(\mathbf y)(\Psi_\theta)_\#\rho_2(\mathbf y)\,d\mathbf y
 &=\delta t\int_{\mathbb T_L^3}
       \nabla\varphi(\Psi_\theta(\mathbf x))\cdot
       (v_1-v_2)(\mathbf x)\rho_2(\mathbf x)\,d\mathbf x\\
 &=-\delta t\int_{\mathbb T_L^3}\varphi(\mathbf y)
       \nabla\cdot\bigl((\Psi_\theta)_\#[\rho_2(v_1-v_2)]\bigr)(\mathbf y)
                                                       \,d\mathbf y.
\end{aligned}
\]
We integrate in $\theta$ and separate the input density difference to obtain
\begin{equation*}
\begin{aligned}
 (\Phi_1)_\#\rho_1-(\Phi_2)_\#\rho_2
   &=(\Phi_1)_\#(\rho_1-\rho_2)-\delta t\nabla\cdot J,\\
 J&=\int_0^1(\Psi_\theta)_\#[\rho_2(v_1-v_2)]\,d\theta,\\
 \|J\|_{H^r}&\le C\|\rho_2(v_1-v_2)\|_{H^r}
       \le C\|\rho_2\|_{H^r}\|v_1-v_2\|_{H^r}.
\end{aligned}
\end{equation*}
The last line uses \eqref{202611171}.
Lemma~\ref{lem:heat-divergence}, with $u=(\Phi_1)_\#(\rho_1-\rho_2)$,
now yields
\[
\begin{aligned}
 &\|e^{\mu\delta t\Delta}[(\Phi_1)_\#\rho_1-(\Phi_2)_\#\rho_2]\|_{H^r}^2\\
 \le\;&\|(\Phi_1)_\#(\rho_1-\rho_2)\|_{H^r}^2
          +\frac{\delta t}{2\mu}\|J\|_{H^r}^2\\
\le\;& e^{C\delta t}\|\rho_1-\rho_2\|_{H^r}^2
          +C\delta t\|\rho_2\|_{H^r}^2\|v_1-v_2\|_{H^r}^2,
\end{aligned}
\]
where \eqref{202610235} applies. This proves \eqref{202610232}. 
\end{proof}

\emph{Proof of Lemma~\ref{lem:density-step}.}
Apply \eqref{202610232} with
$(\rho_1,v_1)=(\bar\rho_n,V_n^H)$ and
$(\rho_2,v_2)=(\rho(t_n),\chi\nabla c(t_n))$.
The two updates on the left are \eqref{202610012} and \eqref{sm:rho-star-pushforward}.
Assumption~\ref{assump1} bounds both $\|\rho(t_n)\|_{H^r}$ and
$\|\chi\nabla c(t_n)\|_{H^{r+1}}$ uniformly in $n$. Together with
$\|V_n^H\|_{H^{r+1}}\le B$, this gives the required velocity bound
after increasing the constant. Absorbing $\|\rho(t_n)\|_{H^r}^2$
into $C$ proves the result.

\subsection{Energy estimate for the field}\label{2026112515}
The operator $A=-\Delta+k^2$ in \eqref{202609142} is positive and
self-adjoint on $H^r$, with $D(A)=H^{r+2}$ and $D(A^{1/2})=H^{r+1}$.
Since the Fourier multiplier of $A^{1/2}$ is
$(|\omega_{\mathbf j}|^2+k^2)^{1/2}$, the field energy is
$\|A^{1/2}u\|_{H^r}^2=\|\nabla u\|_{H^r}^2+k^2\|u\|_{H^r}^2$
for $u\in H^{r+1}$.

\begin{lemma}[Energy estimate for an implicit Euler step]
\label{lem:implicit-euler-energy}
Let $u_n\in H^{r+1}$ and $g_{n+1}\in H^r$. For $\delta t>0$, the equation
\[
 ({u_{n+1}-u_n})/{\delta t}+ Au_{n+1}/\epsilon=g_{n+1}
\]
has a unique solution $u_{n+1}\in H^{r+2}$, and
\begin{equation}\label{202610234}
\begin{aligned}
 &\|A^{1/2}u_{n+1}\|_{H^r}^2
   +\|A^{1/2}(u_{n+1}-u_n)\|_{H^r}^2
   +({\delta t}/{\epsilon})\|Au_{n+1}\|_{H^r}^2\\
 &\quad\le\|A^{1/2}u_n\|_{H^r}^2
                         +\epsilon\delta t\|g_{n+1}\|_{H^r}^2.
\end{aligned}
\end{equation}
\end{lemma}
\begin{proof}
The Hilbert-space time-discretization framework is developed in
\cite[Chapters~7-8]{Thomee2006}. For the present operator on $H^r$,
the energy estimate follows from the calculation below.
The multiplier of $R_{\delta t}$ in \eqref{202609142} gives
$u_{n+1}=R_{\delta t}(u_n+\delta t\,g_{n+1})\in H^{r+2}$.
Taking the real $H^r$ inner product of
$u_{n+1}-u_n+(\delta t/\epsilon)Au_{n+1}=\delta t\,g_{n+1}$
with $2Au_{n+1}$, and using
$2\operatorname{Re}\langle a-b,a\rangle_{H^r}
=\|a\|_{H^r}^2-\|b\|_{H^r}^2+\|a-b\|_{H^r}^2$ in $H^r$, gives
\[
\begin{aligned}
 &\|A^{1/2}u_{n+1}\|_{H^r}^2-\|A^{1/2}u_n\|_{H^r}^2
   +\|A^{1/2}(u_{n+1}-u_n)\|_{H^r}^2
   +2({\delta t}/{\epsilon})\|Au_{n+1}\|_{H^r}^2\\
 &\quad=2\delta t\operatorname{Re}
                          \langle g_{n+1},Au_{n+1}\rangle_{H^r}.
\end{aligned}
\]
By Young's inequality,
\[
 2\delta t|\langle g_{n+1},Au_{n+1}\rangle_{H^r}|
 \le({\delta t}/{\epsilon})\|Au_{n+1}\|_{H^r}^2
                         +\epsilon\delta t\|g_{n+1}\|_{H^r}^2.
\]
Absorbing the first term proves \eqref{202610234}.
\end{proof}

\subsection{Local particle error}\label{2026112516}
\begin{lemma}[Conditional moments of the local particle error]
\label{lem:particle-local-defect}
Suppose Assumption~\ref{assump1} holds. Let $\mathscr F_t$ be the filtration
generated by the initial particles and all Brownian motions up to time $t$. Set $b(\mathbf x,t)=\chi\nabla c(\mathbf x,t)$. For each solution
$ X^p$ of \eqref{2026073010} and $0\le n<n_T$, define
\begin{equation}\label{eq:particle-local-defect}
  r_{n+1}^p
 :=\int_{t_n}^{t_{n+1}}
       [b( X^p(s),s)-b( X^p(t_n),t_n)]\,ds.
\end{equation}
Then integration of \eqref{2026073010} gives
\begin{equation}\label{eq:particle-exact-step}
\begin{aligned}
  X^p(t_{n+1})
 = X^p(t_n)+\delta t\,b( X^p(t_n),t_n)+\sqrt{2\mu}( W^p_{t_{n+1}}- W^p_{t_n})
       + r_{n+1}^p.
\end{aligned}
\end{equation}
For $0<\delta t\le1$, the following bounds hold almost surely.
\begin{equation}\label{eq:particle-local-moments}
\begin{aligned}
 \big|\mathbb E[ r_{n+1}^p\mid\mathscr F_{t_n}]\big|
       \le C_{T,\epsilon}\delta t^2,\quad
 \mathbb E[| r_{n+1}^p|^2\mid\mathscr F_{t_n}]
       \le C_{T,\epsilon}\delta t^3.
\end{aligned}
\end{equation}
The constant is independent of $n$, $p$, $P$, and $\delta t$.
\end{lemma}
\begin{proof}
The chemical equation in \eqref{ks_system} gives
$\partial_t b=(\chi/\epsilon)(\nabla\Delta c-k^2\nabla c+\nabla\rho)$.
By Assumption~\ref{assump1} and Sobolev embedding,
\[
 \sup_{0\le t\le T}
    (\|b(t)\|_{W^{2,\infty}}+\|\partial_tb(t)\|_{L^\infty})
 \le C_{T,\epsilon}.
\]
We apply It\^o's formula to $b( X^p(s),s)$ and substitute it into
\eqref{eq:particle-local-defect}. Stochastic Fubini is justified by the
bounded coefficients on the finite time interval. Hence
\[
\begin{aligned}
  r_{n+1}^p
 ={}&\int_{t_n}^{t_{n+1}}(t_{n+1}-s)
   [\partial_tb+(b\cdot\nabla)b+\mu\Delta b]( X^p(s),s)\,ds\\
 &+\sqrt{2\mu}\int_{t_n}^{t_{n+1}}(t_{n+1}-s)
                           \nabla b( X^p(s),s)\,d W_s^p.
\end{aligned}
\]
The stochastic integral has zero conditional mean. Since the drift
integrand in brackets is bounded and
$\int_{t_n}^{t_{n+1}}(t_{n+1}-s)\,ds=\delta t^2/2$,
we obtain the first bound in \eqref{eq:particle-local-moments}.
For the second, we use $|u+v|^2\le2|u|^2+2|v|^2$ and the
conditional It\^o isometry to get
\[
\begin{aligned}
 \mathbb E[| r_{n+1}^p|^2\mid\mathscr F_{t_n}]
 &\le C_{T,\epsilon}
       \Big(\int_{t_n}^{t_{n+1}}(t_{n+1}-s)\,ds\Big)^2
       +C_{T,\epsilon}\int_{t_n}^{t_{n+1}}(t_{n+1}-s)^2\,ds\\
 &\le C_{T,\epsilon}(\delta t^4+\delta t^3)
 \le C_{T,\epsilon}\delta t^3.
\end{aligned}
\]
This proves \eqref{eq:particle-local-moments}.
\end{proof}

\subsection{Proof of Proposition~\ref{prop:uniform-intermediate}}\label{2026112513}
\begin{proof}
\emph{Step 1: errors and the bootstrap region.}\par\nopagebreak
We take $\delta t_0\le\min\{1,T\}$, recall $A=-\Delta+k^2$ from
\eqref{202609142}, and set
\begin{equation}\label{2026100418}
\begin{aligned}
 f_n&=\bar\rho_n-\rho(t_n),\quad d_n=\bar c_n-c(t_n),\\
  E_n^2&=\max_{0\le j\le n}
        (\|f_j\|_{H^r}^2+\|A^{1/2}d_j\|_{H^r}^2),\\
 B_0&=\sup_{0\le t\le T}
        (\|\rho(t)\|_{H^r}+\|c(t)\|_{H^{r+2}}),\quad B=B_0+2.
\end{aligned}
\end{equation}
Since $k>0$, we have $\|A^{1/2}d\|_{H^r}\asymp_k\|d\|_{H^{r+1}}$
and $\|Ad\|_{H^r}\asymp_k\|d\|_{H^{r+2}}$.
For fixed $\delta t>0$, $\bar c_n$ is a finite Fourier sum and
\eqref{202610012} gives
$\|\bar\rho_n\|_{H^r}\le M_0\|\Gamma_{\delta t}^{\mu}\|_{H^r}<\infty$
for $n\ge1$. To obtain bounds uniform in $\delta t$ and $H$, set
\begin{equation*}
     n_*=\min\bigl(\{0\le n\le n_T:
    \|\bar\rho_n\|_{H^r}+\|\bar c_n\|_{H^{r+2}}>B\}
                          \cup\{n_T+1\}\bigr).
\end{equation*}
Since $\bar\rho_0=\rho_0$ and $\Pi_H$ is contractive on $H^{r+2}$,
the initial sum is at most $B_0$ and $n_*\ge1$.

\emph{Step 2: the implicit Euler residual of the exact field.}\par\nopagebreak
The chemical equation \eqref{ks_system} reads
$\epsilon c_t+Ac=\rho$. Variation of constants gives
\[
 c(t_n)=e^{-\delta t A/\epsilon}c(t_{n-1})
       +\frac1\epsilon\int_0^{\delta t}
               e^{-sA/\epsilon}\rho(t_n-s)\,ds.
\]
To compare with implicit Euler, we use the equation at the right endpoint
and define its residual by
\[
\begin{aligned}
 \tau_n
 &=(I+\tfrac{\delta t}{\epsilon}A)c(t_n)-c(t_{n-1})
                                 -\tfrac{\delta t}{\epsilon}\rho(t_n)\\
 &=c(t_n)-c(t_{n-1})-\delta t\,c_t(t_n)=-\int_{t_{n-1}}^{t_n}\int_s^{t_n}c_{tt}(u)\,du\,ds.
\end{aligned}
\]
Applying $R_{\delta t}$ from \eqref{202609142} gives
\begin{equation}\label{2026100421}
 c(t_n)=R_{\delta t}
       [c(t_{n-1})+\tfrac{\delta t}{\epsilon}\rho(t_n)]
                                      +R_{\delta t}\tau_n.
\end{equation}
For $m=r,r+1$, \eqref{202612041} gives
\begin{equation}\label{202610141}
 \|\tau_n\|_{H^m}
 \le\frac{\delta t^2}{2}\sup_{0\le t\le T}\|c_{tt}(t)\|_{H^m}
 \le C_{T,\epsilon}\delta t^2.
\end{equation}

\emph{Step 3: comparison of the reference and exact drifts.}\par\nopagebreak
Recall $V_n^H$ from \eqref{202609271} and write
$b(t_n)=\chi\nabla c(t_n)$. For $1\le n<n_*$, we subtract $\chi$ times the gradient
of \eqref{2026100421} from $V_n^H$ and use \eqref{202609142}:
\begin{equation}\label{202610151}
\begin{aligned}
 V_n^H-b(t_n)
 ={}&\chi\frac\epsilon{\delta t}\mathcal Q_H[G_{\delta t},d_{n-1}]
       +\chi G_{\delta t}*f_n\\
 &+\chi\frac\epsilon{\delta t}
   \bigl(\mathcal Q_H[G_{\delta t},c(t_{n-1})]
                       -G_{\delta t}*c(t_{n-1})\bigr)
       -\chi\nabla R_{\delta t}\tau_n.
\end{aligned}
\end{equation}
We estimate the four terms in \eqref{202610151} in turn.
For the first, we apply \eqref{202609303} with $q=2$ to the derivatives
of $d_{n-1}$ through order $r$. Since $d_{n-1}\in H^{r+1}$ and
$\epsilon/(\delta t\beta^2)\le1$, we have
\begin{equation}\label{202610161}
 \frac\epsilon{\delta t}\|\mathcal Q_H[G_{\delta t},d_{n-1}]\|_{H^r}
 \le C\frac\epsilon{\delta t\beta^2}\|d_{n-1}\|_{H^{r+1}}
 \le C E_n.
\end{equation}
For the second term, the multiplier of $G_{\delta t}*$ has modulus
$|\omega_{\mathbf j}|/(|\omega_{\mathbf j}|^2+\beta^2)\le1/(2\beta)$.
Parseval's identity and $\beta^2\ge\epsilon/\delta t$ yield
\begin{equation*}
\|G_{\delta t} * f_n\|_{H^r} \leq \|f_n\|_{H^r}/(2 \beta) \leq \sqrt{\delta t} {E}_n /(2 \sqrt{\epsilon}).
\end{equation*}
For the third term, Assumption~\ref{assump1} gives
$c(t_{n-1})\in H^{r+6}(\mathbb T_L^3)\hookrightarrow
W^{r+2,\infty}(\mathbb T_L^3)$.
We may therefore apply Lemma~\ref{lem:shifted-quadrature} with $j=r$.
Using $\beta\ge k$ and \eqref{202611174}, we obtain
\begin{equation*}
 \frac\epsilon{\delta t}
 \|\mathcal Q_H[G_{\delta t},c(t_{n-1})]-G_{\delta t}*c(t_{n-1})\|_{H^r}
 \le C\mathscr D_{H,\delta t}.
\end{equation*}
For the fourth term in \eqref{202610151}, we use the $H^{r+1}$ contraction of $R_{\delta t}$
and \eqref{202610141}:
\begin{equation}\label{202610164}
 \|\nabla R_{\delta t}\tau_n\|_{H^r}
 \le\|\tau_n\|_{H^{r+1}}
 \le C\delta t^2\le C\mathscr D_{H,\delta t}.
\end{equation}
Combining these four bounds in \eqref{202610151} gives
\begin{equation}\label{202610165}
 \|V_n^H-b(t_n)\|_{H^r}
       \le C( E_n+\mathscr D_{H,\delta t}).
\end{equation}
Transport stability requires one additional derivative.
We apply \eqref{202609303} through order $r+1$ to
$\bar c_{n-1}\in H^{r+2}$, and use the multiplier bound
$\sup_{s\ge0}s(1+s^2)^{1/2}/(s^2+\beta^2)\le\max\{1,k^{-2}\}$
for the convolution with $\bar\rho_n\in H^r$. The bootstrap condition gives
\begin{equation}\label{202610166}
 \|V_n^H\|_{H^{r+1}}
 \le C(\|\bar c_{n-1}\|_{H^{r+2}}+\|\bar\rho_n\|_{H^r})
 \le C_B.
\end{equation}
At $n=0$, recall $V_0^H=\chi\nabla\Pi_Hc_0$ from \eqref{202609271}. For real input, the multiplier of $\Pi_H$ is
$(\mathbf1_{\mathcal H}+\mathbf1_{-\mathcal H})/2$, which lies in
$[0,1]$ and equals one for $|\omega_{\mathbf j}|<\pi H/L$.
The standard Fourier tail estimate
\cite[Section~2.2.2]{ShenTangWang2011} therefore gives, for $s\ge0$ and real-valued $f\in H^{s+3}$,
\begin{equation}\label{202610153}
 \|(I-\Pi_H)f\|_{H^s}
       \le C_LH^{-3}\|f\|_{H^{s+3}}.
\end{equation}
Thus, Fourier contraction and \eqref{202610153} with $f=c_0$ and $s=r+1$ give
\[
\begin{aligned}
 \|V_0^H\|_{H^{r+1}}
 &\le\chi\|c_0\|_{H^{r+2}},\\
 \|V_0^H-b(0)\|_{H^r}
 &\le\chi\|(\Pi_H-I)c_0\|_{H^{r+1}}
 \le C_L\chi H^{-3}\|c_0\|_{H^{r+4}}
 \le CH^{-3}.
\end{aligned}
\]
The required regularity of $c_0$ follows from Assumption~\ref{assump1}.
Thus \eqref{202610165}-\eqref{202610166} also hold for the first step.

\emph{Step 4: propagation of the density error.}\par\nopagebreak
We split the density error as
\[
 f_{n+1}=(\bar\rho_{n+1}-\rho_{n+1}^*)+
                (\rho_{n+1}^*-\rho(t_{n+1})).
\]
The first difference accounts for the errors in the density and drift
at $t_n$ in \eqref{202610012}. Before the first exit, $\bar\rho_n\in H^r$ and
\eqref{202610166} bounds $\|V_n^H\|_{H^{r+1}}$ uniformly.
Thus Lemma~\ref{lem:density-step} and the drift estimate \eqref{202610165} give
\[
 \|\bar\rho_{n+1}-\rho_{n+1}^*\|_{H^r}^2
 \le e^{C\delta t}\|f_n\|_{H^r}^2
           +C\delta t( E_n+\mathscr D_{H,\delta t})^2.
\]
For the second difference, Lemma~\ref{202610087} gives \eqref{2026100426}.
Using
$\|u+v\|_{H^r}^2\le(1+\delta t)\|u\|_{H^r}^2+(1+\delta t^{-1})\|v\|_{H^r}^2$
together with $1+\delta t\le e^{\delta t}$ and
$\delta t^3\le\delta t\mathscr D_{H,\delta t}^2$, we obtain, after enlarging $C$,
\begin{equation}\label{202610236}
 \|f_{n+1}\|_{H^r}^2
 \le e^{C\delta t}\|f_n\|_{H^r}^2
        +C\delta t( E_n^2+\mathscr D_{H,\delta t}^2).
\end{equation}

\emph{Step 5: field energy and the coupled recursion.}\par\nopagebreak
Subtracting \eqref{2026100421} from the reference field update
(the analogue of \eqref{eq:c_ie} for $\bar\rho_n$) at time $t_{n+1}$ gives
\begin{equation*}
 d_{n+1}-d_n+({\delta t}/{\epsilon})Ad_{n+1}
 =({\delta t}/{\epsilon})
      (\Pi_Hf_{n+1}+(\Pi_H-I)\rho(t_{n+1}))-\tau_{n+1}.
\end{equation*}
To apply Lemma~\ref{lem:implicit-euler-energy}, take $u_n=d_n$,
$u_{n+1}=d_{n+1}$, and
\[
 g_{n+1}=
       (\Pi_Hf_{n+1}+(\Pi_H-I)\rho(t_{n+1}))/\epsilon
                         -{\tau_{n+1}}/{\delta t}.
\]
Here $d_n\in H^{r+1}$ by the smoothness of the reference and exact fields.
Fourier contraction, \eqref{202610153} with $s=r$, and
\eqref{202610141} at $m=r$ give
\[
\begin{aligned}
 \|g_{n+1}\|_{H^r}
 &\le\epsilon^{-1}\|f_{n+1}\|_{H^r}+C H^{-3}+C\delta t,\\
 \epsilon\delta t\|g_{n+1}\|_{H^r}^2
 &\le C\delta t\|f_{n+1}\|_{H^r}^2
                         +C\delta t H^{-6}+C\delta t^3\\
 &\le C\delta t\|f_{n+1}\|_{H^r}^2
                         +C\delta t\mathscr D_{H,\delta t}^2.
\end{aligned}
\]
The required regularity $\rho\in H^{r+3}$ follows from
Assumption~\ref{assump1}, thus $g_{n+1}\in H^r$. Lemma~\ref{lem:implicit-euler-energy} therefore yields
\begin{equation}\label{202610238}
\begin{aligned}
 &\|A^{1/2}d_{n+1}\|_{H^r}^2
       +\tfrac{\delta t}{\epsilon}\|Ad_{n+1}\|_{H^r}^2\le\|A^{1/2}d_n\|_{H^r}^2
       +C\delta t\|f_{n+1}\|_{H^r}^2
       +C\delta t\mathscr D_{H,\delta t}^2.
\end{aligned}
\end{equation}
We add \eqref{202610236} and \eqref{202610238}, and substitute
\eqref{202610236} once more for the term
$C\delta t\|f_{n+1}\|_{H^r}^2$. The inequalities
$1+x\le e^x$ and $e^{a\delta t}+b\delta t\le e^{(a+b)\delta t}$
for $a,b\ge0$ combine the nonnegative stability factors without
replacing an exponential by a linear upper bound.
Taking the running maximum in \eqref{2026100418} and enlarging $C_B$ gives
\begin{equation}\label{202610239}
  E_{n+1}^2
 \le e^{C\delta t} E_n^2
                         +C\delta t\mathscr D_{H,\delta t}^2,
 \quad 0\le n<\min\{n_*,n_T\}.
\end{equation}

\emph{Step 6: uniform regularity and exclusion of the first exit.}\par\nopagebreak
Initially, $f_0=0$ and $d_0=(\Pi_H-I)c_0$.
Since $c_0\in H^{r+6}$, \eqref{202610153} with $s=r+2$ gives
$\|d_0\|_{H^{r+2}}\le CH^{-3}$ and hence $E_0\le C\mathscr D_{H,\delta t}$.
Iterating \eqref{202610239} up to $n\le\min\{n_*,n_T\}$ yields
\[
  E_n^2
 \le e^{Cn\delta t} E_0^2
   +C\delta t\mathscr D_{H,\delta t}^2
                       \sum_{j=0}^{n-1}e^{Cj\delta t}\le e^{C_BT}( E_0^2+CT\mathscr D_{H,\delta t}^2)
 \le C\mathscr D_{H,\delta t}^2.
\]
We then retain the positive $\|Ad_n\|_{H^r}^2$ term in
\eqref{202610238}, at level $n$, to obtain
\[
 \tfrac{\delta t}{\epsilon}\|Ad_n\|_{H^r}^2
 \le\|A^{1/2}d_{n-1}\|_{H^r}^2
        +C\delta t\|f_n\|_{H^r}^2
        +C\delta t\mathscr D_{H,\delta t}^2
 \le C\mathscr D_{H,\delta t}^2.
\]
The norm equivalences in Step 1 then imply
\begin{equation}\label{2026102310}
  E_n\le C_B\mathscr D_{H,\delta t},\quad
 \|d_n\|_{H^{r+2}}\le C_B\delta t^{-1/2}\mathscr D_{H,\delta t},
 \quad 1\le n\le\min\{n_*,n_T\}.
\end{equation}
Since $\|f_n\|_{H^r}\le E_n$ and $\delta t\le1$,
\eqref{2026100417} gives
$\|f_n\|_{H^r}+\|d_n\|_{H^{r+2}}
 \le 2C_B\delta t^{-1/2}\mathscr D_{H,\delta t}\le1/2$
up to the first exit. The initial bound gives the same conclusion at $n=0$.
If $n_*\le n_T$, these bounds would imply
\[
 \|\bar\rho_{n_*}\|_{H^r}+\|\bar c_{n_*}\|_{H^{r+2}}
 \le B_0+\|f_{n_*}\|_{H^r}+\|d_{n_*}\|_{H^{r+2}}
 <B_0+1<B,
\]
contrary to the definition of $n_*$. Thus $n_*=n_T+1$ and
\eqref{2026102310} proves \eqref{2026100415}. Estimate \eqref{202610166}
now holds for every $1\le n\le n_T$. Together with the bound on $V_0^H$
in Step 3 and the definition of $n_*$, this proves
\eqref{eq:reference-uniform}.

\emph{Step 7: the reference-particle error.}\par\nopagebreak
Combining \eqref{202610165}, \eqref{2026102310}, and
$H^r\hookrightarrow L^\infty$ gives
\[
 \max_{n\le n_T}\|V_n^H-b(t_n)\|_{L^\infty}
                            \le C_{T,\epsilon}\mathscr D_{H,\delta t}.
\]
For a fixed label $p$, set
$ Z_n^p=\bar{ X}_{t_n}^p- X^p(t_n)$.
Subtracting the exact step \eqref{eq:particle-exact-step} from the reference
step \eqref{202609272} cancels their common Brownian increments:
\[
\begin{aligned}
  Z_{n+1}^p= Q_n^p-  r_{n+1}^p,\quad
  Q_n^p:= Z_n^p+\delta t
  [V_n^H(\bar{ X}_{t_n}^p)-b( X^p(t_n),t_n)].
\end{aligned}
\]
Here $ r_{n+1}^p$ is defined in \eqref{eq:particle-local-defect},
and $ Q_n^p$ is $\mathscr F_{t_n}$-measurable, with the filtration
defined in Lemma~\ref{lem:particle-local-defect}.
To estimate $ Q_n^p$, split the drift difference as
\[
 V_n^H(\bar{ X}_{t_n}^p)-b( X^p(t_n),t_n)
 =(V_n^H-b(t_n))(\bar{ X}_{t_n}^p)
       +b(\bar{ X}_{t_n}^p,t_n)-b( X^p(t_n),t_n).
\]
The preceding drift bound and the uniform Lipschitz bound on $b$ imply
\[
\begin{aligned}
 | Q_n^p|
 &\le(1+C_{T,\epsilon}\delta t)| Z_n^p|
                     +C_{T,\epsilon}\delta t\mathscr D_{H,\delta t},\\
 | Q_n^p|^2
 &\le(1+C_{T,\epsilon}\delta t)| Z_n^p|^2
                     +C_{T,\epsilon}\delta t\mathscr D_{H,\delta t}^2,
\end{aligned}
\]
where the second line follows from Young's inequality.
Conditioning the error identity on $\mathscr F_{t_n}$ now gives
\[
\begin{aligned}
 \mathbb E[| Z_{n+1}^p|^2\mid\mathscr F_{t_n}]
 &=| Q_n^p|^2-2 Q_n^p\cdot
       \mathbb E[ r_{n+1}^p\mid\mathscr F_{t_n}]
       +\mathbb E[| r_{n+1}^p|^2\mid\mathscr F_{t_n}]\\
 &\le(1+\delta t)| Q_n^p|^2
       +\delta t^{-1}|\mathbb E[ r_{n+1}^p\mid\mathscr F_{t_n}]|^2
       +C_{T,\epsilon}\delta t^3\\
 &\le(1+\delta t)| Q_n^p|^2+C_{T,\epsilon}\delta t^3,
\end{aligned}
\]
where we use \eqref{eq:particle-local-moments}.
Taking expectations and inserting the bound for $ Q_n^p$ yields
\begin{equation*}
\begin{aligned}
 \mathbb E| Z_{n+1}^p|^2
 \le(1+C_{T,\epsilon}\delta t)\mathbb E| Z_n^p|^2+C_{T,\epsilon}\delta t\mathscr D_{H,\delta t}^2
       +C_{T,\epsilon}\delta t^3.
\end{aligned}
\end{equation*}
We iterate from $ Z_0^p=0$ to obtain
\[
\begin{aligned}
 \mathbb E| Z_n^p|^2
 &\le C_{T,\epsilon}\delta t
       (\mathscr D_{H,\delta t}^2+\delta t^2)
       \sum_{j=0}^{n-1}(1+C_{T,\epsilon}\delta t)^j\\
 &\le C_{T,\epsilon}(\mathscr D_{H,\delta t}^2+\delta t^2)
 \le C_{T,\epsilon}\mathscr D_{H,\delta t}^2,
 \quad n\delta t\le T,
\end{aligned}
\]
where the last inequality uses $\delta t\le\mathscr D_{H,\delta t}$.
Taking square roots proves \eqref{2026100416}.
\end{proof}

\section{Auxiliary proofs for the finite-particle estimates in Section~\ref{sec:reference-continuous}}\label{sm:finite}

\subsection{Proof of Lemma~\ref{lem:kernel}}\label{202611279}
\begin{proof}
 Recall $Y_\beta$ from \eqref{eq:green}. For $r=|\mathbf x|>0$,
\begin{equation}\label{eq:g-derivs}
\begin{aligned}
 |\nabla Y_\beta(\mathbf x)|
    &=\frac{e^{-\beta r}}{4\pi}(r^{-2}+\beta r^{-1}),\\
 |\nabla^2Y_\beta(\mathbf x)|
    &\le Ce^{-\beta r}(r^{-3}+\beta r^{-2}+\beta^2r^{-1}).
\end{aligned}
\end{equation}
Integrating the first formula in spherical coordinates gives
\begin{equation}\label{eq:weighted-L1}
 \int_{\mathbb R^3}e^{\beta|\mathbf x|/8}|\nabla Y_\beta(\mathbf x)|\,d\mathbf x
 \le C\int_0^\infty e^{-7\beta r/8}(1+\beta r)\,dr
 \le C\beta^{-1}.
\end{equation}
 Fix $0<d=|\xi|\le\beta^{-1}$; the case $d=0$ is immediate.
On $|\mathbf x|\le2d$, we use \eqref{eq:g-derivs} and translate the
singularity at $-\xi$ into a ball of radius $3d$:
\[
 \int_{|\mathbf x|\le2d}e^{\beta|\mathbf x|/8}
   (|\nabla Y_\beta(\mathbf x+\xi)|+|\nabla Y_\beta(\mathbf x)|)\,d\mathbf x
 \le Cd.
\]
On $|\mathbf x|>2d$, the inequality $|\mathbf x+\theta\xi|\ge|\mathbf x|/2\;(\theta\in[0,1])$ holds.
The mean-value formula and the second estimate in \eqref{eq:g-derivs} give
\[
\begin{aligned}
 &\int_{|\mathbf x|>2d}e^{\beta|\mathbf x|/8}
  |\nabla Y_\beta(\mathbf x+\xi)-\nabla Y_\beta(\mathbf x)|\,d\mathbf x\\
 \le \;&Cd\int_{2d}^\infty
           e^{-\beta r/4}(r^{-1}+\beta+\beta^2r)\,dr
 \le Cd\Big(1+\log_+\frac1{\beta d}\Big).
\end{aligned}
\]
 The definition of $\phi_\beta$ in \eqref{eq:phi} therefore gives
\begin{equation}\label{eq:weighted-translation}
 \int_{\mathbb R^3}e^{\beta|\mathbf x|/8}
  |\nabla Y_\beta(\mathbf x+\xi)-\nabla Y_\beta(\mathbf x)|\,d\mathbf x
 \le C\phi_\beta(d),\quad\beta d\le1.
\end{equation}
 We use \eqref{eq:conditional-kernel-definition}, unfold the
periodization of $G_{\delta t}$, and apply Tonelli's theorem:
\[
\begin{aligned}
     J_{\delta t}(z,\xi)
& \le\int_{\mathbb R^3}\Gamma_{2\delta t}^\mu(\mathbf x-z)
   |\nabla Y_\beta(\mathbf x+\xi)-\nabla Y_\beta(\mathbf x)|\,d\mathbf x\\
 &\le Cw_\beta(z)\int_{\mathbb R^3}e^{\beta|\mathbf x|/8}
   |\nabla Y_\beta(\mathbf x+\xi)-\nabla Y_\beta(\mathbf x)|\,d\mathbf x,
\end{aligned}
\]
where we use \eqref{eq:weighted-gauss}. The bound \eqref{eq:weighted-translation} now proves \eqref{eq:J-small}.

 The same unfolding argument applied to \eqref{eq:weighted-L1} yields
\[
 \int_{\mathbb T_L^3}\Gamma_{2\delta t}^\mu(\mathbf y-z)
                     |G_{\delta t}(\mathbf y)|\,d\mathbf y
 \le C\beta^{-1}w_\beta(z).
\]
Thus
\[
 J_{\delta t}(z,\xi)
 \le C\beta^{-1}[w_\beta(z+\xi)+w_\beta(z)]
 \le C\beta^2,
\]
where the last inequality uses \eqref{eq:w-properties}. This proves \eqref{eq:J-global}.
\end{proof}

\subsection{Proof of Lemma~\ref{lem:concentration}}\label{202612012}
\begin{proof}
We first use the reference update \eqref{202609272} and the deterministic
drift \eqref{202609271}. Each reference path depends only on its own
initial position and Brownian increments. Their independence and identical
distribution therefore imply that the centres defined in \eqref{eq:centres}
are i.i.d. at each fixed $n$.

Let $\nu_n$ denote the common probability density of
$[\bar Z_n^p]_L$, $p=1,\ldots,P$, on $\mathbb T_L^3$.
To derive a uniform bound on $\nu_n$, we set
$\Phi_{n-1}=\operatorname{Id}+\delta t V_{n-1}^H$. 
Proposition~\ref{prop:uniform-intermediate} gives
\[
 \delta t\|DV_{n-1}^H\|_{L^\infty}\le\tfrac12,
 \quad \det D\Phi_{n-1}\ge2^{-3}.
\]
The inverse of $\Phi_{n-1}$ exists by the same contraction argument as in
Lemma~\ref{lem:transport-diffusion}. Since
$\mathcal L([\bar{ X}_{t_{n-1}}^p]_L)=\bar\rho_{n-1}/M_0$
by \eqref{202609262} and $\bar{ Z}_n^p=\Phi_{n-1}(\bar{ X}_{t_{n-1}}^p)$, we obtain
\begin{equation}\label{eq:centres-density}
 \nu_n(\mathbf z)
 =\frac{\bar\rho_{n-1}(\Phi_{n-1}^{-1}(\mathbf z))}
       {M_0\det D\Phi_{n-1}(\Phi_{n-1}^{-1}(\mathbf z))}
 \le\frac8{M_0}\|\bar\rho_{n-1}\|_{L^\infty}\le \frac{C_{\rm emb}C_B}{M_0},
\end{equation}
Here we used Proposition~\ref{prop:uniform-intermediate}, including $n=1$.
 For a fixed deterministic $x\in\mathbb T_L^3$, set
$\zeta_q=w_\beta(x-\bar{ Z}_n^q)$, with $w_\beta$ from
\eqref{eq:w} and the centres from \eqref{eq:centres}.
The variables are independent because the centres are i.i.d.
The bounds \eqref{eq:centres-density} and \eqref{eq:w-properties} give
\begin{equation}\label{eq:bern-parameters}
\begin{aligned}
 \mathbb E\zeta_q&\le\|\nu_n\|_{L^\infty}\|w_\beta\|_{L^1}\le 4096\pi {C_{\rm emb}C_B}/{M_0},\\
 \operatorname{Var}(\zeta_q)&\le\mathbb E\zeta_q^2
       \le\|w_\beta\|_{L^\infty}\mathbb E\zeta_q\le C_B\beta^3,\quad|\zeta_q-\mathbb E\zeta_q|\le \|w_\beta\|_{L^\infty}\le C_B\beta^3.
\end{aligned}
\end{equation}
Applying Bernstein's inequality \cite[Section~4]{DGVW} to the centred
variables $\zeta_q-\mathbb E\zeta_q$ with the bounds
in \eqref{eq:bern-parameters}, we obtain
\[
\begin{aligned}
 &\mathbb P\Big(\frac1P\sum_q w_\beta(x-\bar Z_n^q)>e^{-1/8}C_{\rm loc}\Big)\\
 \le\;&\mathbb P\Big(\frac1P\sum_q(\zeta_q-\mathbb E\zeta_q)>1\Big)
 \le\exp\Big(-\frac{P}{2(C_B\beta^3+C_B\beta^3/3)}\Big)
 =e^{-c_BP/\beta^3}.
\end{aligned}
\]
Here $e^{-1/8}C_{\rm loc}=4096\pi C_{\rm emb}C_B/M_0+1$ by the
choice of $C_{\rm loc}$ in \eqref{eq:Gevent}.
To pass from a fixed $x$ to the whole torus, take a uniform grid with
$\lceil\beta L\rceil$ points in each direction.
For any $x$, a nearest grid point $x_*$ satisfies
$d_{\mathbb T_L^3}(x,x_*)\le\sqrt3L/(2\lceil\beta L\rceil)\le\beta^{-1}$.
By \eqref{eq:w-properties},
\[
 \frac1P\sum_qw_\beta(x-\bar{ Z}_n^q)
 \le e^{1/8}\frac1P\sum_qw_\beta(x_*-\bar{ Z}_n^q).
\]
Thus, if $\mathcal G_n$ fails, the average exceeds
$e^{-1/8}C_{\rm loc}$ at some grid point.
A union bound over at most $(1+\beta L)^3$ grid points gives
\eqref{eq:Gfailure}. Summing over $1\le n\le n_T$ and using that
probabilities are at most one gives the bound in \eqref{eq:piG}.
\end{proof}

\subsection{Proof of Lemma~\ref{lem:projection}}\label{202611241}
\begin{lemma}\label{lem:projection}
Suppose \(f\in L^1(\mathbb T_L^3)\) is real-valued, and there exists a finite constant \(A_f\ge0\) such that $\|f(\cdot-y)-f\|_{L^1}\le A_fd_{\mathbb T_L^3}(y,0)^{1/2}$ for $y\in\mathbb T_L^3$. Then
\begin{equation}\label{eq:projection}
 \|\Pi_Hf\|_{L^1}\le\|f\|_{L^1}
       +C_L A_f(L/H)^{1/2}\log^3(2H).
\end{equation}
\end{lemma}
\begin{proof}
Set $M=\max\{1,\lfloor H/4\rfloor\}$ and use the standard Fej\'er kernel
\cite[Section~3.1.3]{Grafakos2014}:
\[
 k_M(x)=\frac1{LM}\Big(\frac{\sin(M\pi x/L)}{\sin(\pi x/L)}\Big)^2,
 \quad \kappa_M(\mathbf y)=\prod_{i=1}^3k_M(y_i),\quad
 \mathcal J_Hf=\kappa_M*f.
\]
This kernel is nonnegative, has unit integral, and has Fourier support
$|j|\le M-1$. 
Consequently,
\[
 \Pi_H\mathcal J_Hf=\mathcal J_Hf,
 \quad\|\mathcal J_Hf\|_{L^1}\le\|f\|_{L^1}.
\]
The standard pointwise bound is
$k_M(x)\le \min\{M/L,L/(4Mx^2)\}$ on $[-L/2,L/2)$.
Splitting the integral at $L/M$ gives
\[
\begin{aligned}
 \int_{-L/2}^{L/2}|x|^{1/2}k_M(x)\,dx
 \le \frac {2M}{L}\int_0^{L/M}x^{1/2}\,dx
       +\frac {L}{2M}\int_{L/M}^\infty x^{-3/2}\,dx\le C(L/M)^{1/2}.
\end{aligned}
\]
Since $M\asymp H$, and
$d_{\mathbb T_L^3}(\mathbf y,0)^{1/2}\le\sum_i|y_i|^{1/2}$, we obtain
\begin{equation}\label{eq:moment}
 \int_{\mathbb T_L^3}d_{\mathbb T_L^3}(\mathbf y,0)^{1/2}
                                      \kappa_M(\mathbf y)\,d\mathbf y
 \le C_L(L/H)^{1/2}.
\end{equation}
Using \eqref{eq:moment}, we obtain
\begin{equation}\label{202611255}
    \begin{aligned}
 \|f-\mathcal J_Hf\|_{L^1}
 &\le\int_{\mathbb T_L^3}\kappa_M(y)\|f-f(\cdot-y)\|_{L^1}\,dy\\
 &\le A_f\int_{\mathbb T_L^3}\kappa_M(y)
                              d_{\mathbb T_L^3}(y,0)^{1/2}\,dy
 \le C_LA_f(L/H)^{1/2}.
\end{aligned}
\end{equation}
Combining this bound with 
\begin{equation}\label{202611256}
    \begin{aligned}
    &\Pi_Hf=\mathcal J_Hf+\Pi_H(f-\mathcal J_Hf),\\
        &\|\mathcal J_Hf\|_{L^1}\le\|f\|_{L^1},\quad \|\Pi_Hv\|_{L^1}\le C\log^3(2H)\|v\|_{L^1}
    \end{aligned}
\end{equation}
 proves \eqref{eq:projection}.
\end{proof}

\subsection{Proof of Lemma~\ref{lem:memory}}\label{2026112717}
\begin{proof}
Recall \eqref{eq:green} and the history kernels $\mathcal K_s$ from \eqref{eq:memory-kernel}.
By periodizing \eqref{eq:weighted-translation} for
$d_{\mathbb T_L^3}(y,0)\le\beta^{-1}$ and using \eqref{202609258}
for larger translations, we obtain
\[
 \|G_{\delta t}(\cdot-y)-G_{\delta t}\|_{L^1}
 \le C\phi_\beta(d_{\mathbb T_L^3}(y,0))
 \le C\beta^{-1/2}d_{\mathbb T_L^3}(y,0)^{1/2}.
\]
The last step uses $\min\{1,u(1+\log_+(1/u))\}\le C\sqrt u$.
We apply Lemma~\ref{lem:projection}, using $\|G_{\delta t}\|_{L^1}\le2/\beta$:
\[
 \|\Pi_HG_{\delta t}\|_{L^1}
 \le C\beta^{-1}+C\beta^{-1/2}(L/H)^{1/2}\log^3(2H)
 \le C\beta^{-1}(1+\Theta_{H,\beta}).
\]
Since $\nabla Y_\beta^L=G_{\delta t}$, applying \eqref{202609302} with $q=1$ gives
\begin{equation}\label{eq:s-zero}
 \epsilon\|\nabla\mathcal K_0\|_{L^1}
 =\epsilon\|\mathcal Q_H[G_{\delta t},\Pi_HG_{\delta t}]\|_{L^1}
 \le C\epsilon\beta^{-1}\|\Pi_HG_{\delta t}\|_{L^1}
 \le C\delta t(1+\Theta_{H,\beta}).
\end{equation}
For $s\ge1$, we denote $\lambda=\delta t/\epsilon$. The elementary Gamma integral gives
\begin{equation}\label{202611242}
 \frac1{s!}\int_0^\infty u^s
      e^{-[1+\lambda(k^2+|\omega|^2)]u}\,du
 =[1+\lambda(k^2+|\omega|^2)]^{-s-1}.
\end{equation}
By \eqref{202609142}, the right-hand side is the multiplier of
$R_{\delta t}^{s+1}$. Since convolution with $Y_\beta^L$ equals
$\lambda R_{\delta t}$, we obtain
\begin{equation}\label{eq:gamma}
 R_{\delta t}^sY_\beta^L
 =\frac{\lambda}{s!}\int_0^\infty
   u^se^{-(1+k^2\lambda)u}
                  \Gamma^1_{\lambda u}\,du.
\end{equation}
Recall the heat kernel from \eqref{202609287}, differentiating the Gaussian and unfolding its periodic sum give
\begin{equation}\label{202611243}
     \|\nabla^2\Gamma_t^1\|_{L^1}\le Ct^{-1},\quad
 \|\nabla^3\Gamma_t^1\|_{L^1}\le Ct^{-3/2}.
\end{equation}
We combine these two bounds and use $\min\{a,b\}\le\sqrt{ab}$ to obtain
\begin{equation}\label{eq:heat-modulus}
\begin{aligned}
 \|\nabla^2\Gamma_t^1(\cdot-y)-\nabla^2\Gamma_t^1\|_{L^1}
 &\le C\min\{d_{\mathbb T_L^3}(y,0)\;t^{-3/2},t^{-1}\}\\
 &\le Cd_{\mathbb T_L^3}(y,0)^{1/2}t^{-5/4}.
\end{aligned}
\end{equation}
We write $f_s=\nabla^2R_{\delta t}^sY_\beta^L$.
Inserting the $t^{-1}$ heat bound from \eqref{202611243} into \eqref{eq:gamma} gives
\[
 \|f_s\|_{L^1}
 \le\frac C{s!}\int_0^\infty u^{s-1}e^{-(1+k^2\lambda)u}\,du
 =\frac Cs(1+k^2\lambda)^{-s},
\]
where the last term uses \eqref{202611242}. Summing this series gives
\begin{equation}\label{eq:hessian-sum}
 \sum_{s\ge1}\|f_s\|_{L^1}
 \le C\sum_{s\ge1}\frac{(1+k^2\lambda)^{-s}}s
 =C\log\left(1+\frac1{k^2\lambda}\right).
\end{equation}
We next apply \eqref{eq:heat-modulus} inside \eqref{eq:gamma}.
Tonelli's theorem and $\sum_{s\ge1}u^s/s!=e^u-1$ yield
\begin{equation}\label{eq:hessian-moduli}
\begin{aligned}
 \sum_{s\ge1}\|f_s(\cdot-y)-f_s\|_{L^1}
 &\le Cd_{\mathbb T_L^3}(y,0)^{1/2}\lambda^{-1/4}
   \int_0^\infty u^{-5/4}(e^u-1)e^{-(1+k^2\lambda)u}\,du\\
 &\le Cd_{\mathbb T_L^3}(y,0)^{1/2}\lambda^{-1/4}
       \Big(\int_0^1u^{-1/4}\,du+\int_1^\infty u^{-5/4}\,du\Big)\\
 &\le C\beta^{1/2}d_{\mathbb T_L^3}(y,0)^{1/2},
\end{aligned}
\end{equation}
where the last line uses $\lambda^{-1/4}\le\beta^{1/2}$.
Applying the same argument in \eqref{202611255}-\eqref{202611256} to each member of a family $(f_s)$, based on \eqref{eq:hessian-sum}-\eqref{eq:hessian-moduli}, we obtain
\begin{equation*}
\begin{split}
 \sum_{s\ge1}\|\Pi_Hf_s\|_{L^1}
 &\le\sum_{s\ge1}\|f_s\|_{L^1}+C\log^3(2H)\int_{\mathbb T_L^3}\kappa_M(y)
                       \sum_{s\ge1}\|f_s-f_s(\cdot-y)\|_{L^1}\,d y .\\
 &\le C\log\Big(1+\frac1{k^2\lambda}\Big)
                                      +C\Theta_{H,\beta}.
\end{split}
\end{equation*}
We now use \eqref{202609303} at $q=1$.
It follows that
\[
\begin{aligned}
 \epsilon\sum_{s\ge1}\|\nabla\mathcal K_s\|_{L^1}
 \le C\epsilon\beta^{-2}\sum_{s\ge1}\|\Pi_Hf_s\|_{L^1}\le C\delta t\Big(
       \log\big(1+\frac\epsilon{k^2\delta t}\big)+\Theta_{H,\beta}\Big).
\end{aligned}
\]
Adding the $s=0$ estimate \eqref{eq:s-zero} proves \eqref{eq:memory-L1}.

Next we prove \eqref{eq:history-L2}.
The multiplier of $Y_\beta^L$ and Parseval give
\[
 \|Y_\beta^L\|_{L^2}^2
 =L^{-3}\sum_{\mathbf j\in\mathbb Z^3}
                    (|\omega_{\mathbf j}|^2+\beta^2)^{-2}
 \le C_L(\beta^{-4}+\beta^{-1})\le C_{L,k}\beta^{-1}.
\]
The middle bound follows by separating the zero mode and comparing
the remaining shells with $\int_0^\infty r^2(r^2+\beta^2)^{-2}\,dr$.
The bound \eqref{202609302} and the $L^2$ contraction of $\Pi_H$ give
\[
 \|\mathcal K_0\|_{L^2}
 \le C\beta^{-1}\|\Pi_HY_\beta^L\|_{L^2}
 \le C\beta^{-3/2}\le C(\delta t/\epsilon)^{3/4}.
\]
 For the periodic heat kernel defined in \eqref{202609287}, we use
\[
 \|\nabla\Gamma_t^1\|_{L^2}^2
 =L^{-3}\sum_{\mathbf j\ne0}|\omega_{\mathbf j}|^2
                                  e^{-2t|\omega_{\mathbf j}|^2}
 \le C_Lt^{-5/2}.
\]
This bound follows from Gaussian scaling for small $t$ and the
spectral gap for large $t$. Inserting it into \eqref{eq:gamma} gives
\[
 \|\nabla R_{\delta t}^sY_\beta^L\|_{L^2}
 \le\frac{C(\delta t/\epsilon)^{-1/4}}{s!}
                 \int_0^\infty u^{s-5/4}e^{-u}\,du,
 \quad s\ge1.
\]
Since $\Pi_H$ commutes with differentiation and is contractive in
$L^2$, \eqref{202609303} with $q=2$ gives
$\|\mathcal K_s\|_{L^2}\le C\beta^{-2}\|\nabla R_{\delta t}^sY_\beta^L\|_{L^2}$.
To sum over $s\ge1$, we use Tonelli's theorem:
\[
 \sum_{s\ge1}\frac1{s!}\int_0^\infty u^{s-5/4}e^{-u}\,du
 =\int_0^\infty u^{-5/4}(1-e^{-u})\,du<\infty.
\]
It follows that
 $\sum_{s\ge1}\|\mathcal K_s\|_{L^2}
 \le C\beta^{-2}(\delta t/\epsilon)^{-1/4}
 \le C(\delta t/\epsilon)^{3/4}$.
Adding the bound for $s=0$ proves \eqref{eq:history-L2}.
\end{proof}

\subsection{Proof of Corollary~\ref{cor:polynomial}}\label{202611285}
\begin{proof}
For $0<\delta t\le1$, the definition of $\beta$ gives
$\sqrt\epsilon\,\delta t^{-1/2}\le\beta\le\sqrt{k^2+\epsilon}\,\delta t^{-1/2}$.
By \eqref{2026102315}, $\beta L\delta t^{-\eta}\le H<\beta L\delta t^{-\eta}+2$.
Consequently,
\begin{equation}\label{202611281}
    \begin{aligned}
 &H^{-3}\le C\delta t^{3\eta+3/2},\quad
 \frac{\epsilon L^2}{\delta t H^2}\le\delta t^{2\eta},
 \quad
 \frac{\epsilon L^3}{\delta t H^3}
      \le C\delta t^{3\eta+1/2},\\
 &\log\Big(1+\frac H{\beta L}\Big)+\log(2H)
      \le C(1+|\log\delta t|).
\end{aligned}
\end{equation}
Substituting \eqref{202611281} into \eqref{202611174}, we obtain
\[
 \mathscr D_{H,\delta t}
 \le C\big(\delta t+\delta t^{3\eta+3/2}
               +\delta t^{2\eta}(1+|\log\delta t|)\big)
 \le C\delta t,
\]
since $\eta>1/2$. Thus $\delta t^{-1/2}\mathscr D_{H,\delta t}\to0$.
Moreover, $\Theta_{H,\beta}\le C\delta t^{\eta/2}(1+|\log\delta t|)^3\to0$.
Both conditions in \eqref{202612101} therefore hold for sufficiently
small $\delta t$.

The first lower bound on $P$ in \eqref{2026102315} ensures that
Theorem~\ref{main_thm} applies. The other three give
\[
 H^3\beta^4P^{-\alpha_T/3}\le\delta t,\quad
 H^2P^{-1/2}\le\delta t,\quad
 H^3\beta^5e^{-c_BP/\beta^3}\le{H^3\beta^8}/{(c_BP)}\le\delta t,
\]
where we used $e^{-x}\le1/x$ for $x>0$. This bounds the field error
in \eqref{202612103} by $C\delta t$.
For the particle and marginal errors, the choice of $H$ gives
$\beta^2/H^3\le\delta t^{3\eta}/(\beta L^3)\le1/(kL^3)$.
Hence
\[
\begin{aligned}
 \beta^6P^{-\alpha_T/3}+\beta^7e^{-c_BP/\beta^3}
 &=\frac{\beta^2}{H^3}
   \bigl(H^3\beta^4P^{-\alpha_T/3}+H^3\beta^5e^{-c_BP/\beta^3}\bigr)
 \le\frac{2\delta t}{kL^3},\\
 \beta^4P^{-\alpha_T/3}+\beta^5e^{-c_BP/\beta^3}
 &=H^{-3}
   \bigl(H^3\beta^4P^{-\alpha_T/3}+H^3\beta^5e^{-c_BP/\beta^3}\bigr)
 \le\frac{\delta t}{4},
\end{aligned}
\]
where the last inequality uses $H\ge2$.
Together with $\mathscr D_{H,\delta t}\le C\delta t$, these estimates
bound the right-hand sides of \eqref{202612102} and \eqref{202612104}
by $C\delta t$ and $C\ell\delta t$, respectively.

Finally, the bounds on $\beta$ and $H$ at the start of the proof give
$H\le\Lambda\,\delta t^{-\eta-1/2}$ with $\Lambda=L\sqrt{k^2+\epsilon}+2$.
Thus the four thresholds in \eqref{2026102315} satisfy
\[
\begin{aligned}
 C_*\beta^{3/\alpha_T}
 &\le C_*(k^2+\epsilon)^{3/(2\alpha_T)}\,\delta t^{-3/(2\alpha_T)},\\
 \Big(\frac{H^3\beta^4}{\delta t}\Big)^{3/\alpha_T}
 &\le\bigl[\Lambda^3(k^2+\epsilon)^2\bigr]^{3/\alpha_T}
              \,\delta t^{-p_T(\eta)},\\
 \frac{H^4}{\delta t^2}
 &\le\Lambda^4\,\delta t^{-(4\eta+4)},\\
 \frac{H^3\beta^8}{c_B\,\delta t}
 &\le c_B^{-1}\Lambda^3(k^2+\epsilon)^4\,\delta t^{-(3\eta+13/2)}.
\end{aligned}
\]
Since $0<\alpha_T<1$,
\[
 p_T(\eta)=\frac{9\eta+27/2}{\alpha_T}
 >\max\Big\{\frac{3}{2\alpha_T},\ 4\eta+4,\ 3\eta+\frac{13}{2}\Big\},
\]
and $\delta t^{-a}\le\delta t^{-p_T(\eta)}$ for $0\le a\le p_T(\eta)$ and
$0<\delta t\le1$. Therefore $C_\sharp\delta t^{-p_T(\eta)}$ dominates all
four thresholds, which proves that \eqref{eq:P-dt-only} implies
\eqref{2026102315}.
\end{proof}

\section{Implementation of the SIPF algorithm in Section~\ref{numerical}}\label{app:ewald}
In this section, we describe how to implement and accelerate
the SIPF method presented in Section~\ref{sec:sipf} without
modifying the underlying numerical scheme.

We advance the particles by \eqref{202610251} for the first step and
\eqref{202609143} thereafter. Since the particles do not lie on a
uniform grid, we use a type-1 NUFFT
\cite{BarnettMaglandAfKlinteberg2019} to compute
$\mathcal F_{\mathbf j}[\widetilde\rho_n]$ in \eqref{eq:rhohat_empirical}
from all $P$ particle positions. We then update $c$ by
\eqref{eq:c_fourier}-\eqref{eq:rhohat_empirical}. For the history term in \eqref{202609143},
substituting \eqref{eq:c_fourier} into \eqref{202609295} gives
\[
 \mathcal Q_H[G_{\delta t},\widetilde c_{n-1}](\widetilde X_{t_n}^p)
 =\operatorname{Re}\sum_{\mathbf j\in\mathcal H}
 \widetilde\alpha_{n-1;\mathbf j}
 \Big(\frac{L^3}{H^3}\sum_{\mathbf z\in\mathcal Z_H}
 G_{\delta t}(\mathbf z)e^{-i\omega_{\mathbf j}\cdot\mathbf z}\Big)
 e^{i\omega_{\mathbf j}\cdot\widetilde X_{t_n}^p}.
\]
For fixed $H$ and $\delta t$, the sum in parentheses is independent
of $p$ and $n$. Thus we compute it only once by a fast Fourier
transform (FFT) and use a type-2 NUFFT to evaluate the outer sum
at all particle positions at each time step.

We next consider the interaction of particle $p$ with the other
$P-1$ particles in \eqref{eq:pairwise_interaction}. In
\cite{wang2025novel,HuWangXinZhang2026SIPFr}, this interaction
is computed using the free-space kernel $\nabla Y_\beta$.
Here we use the periodic kernel $G_{\delta t}=\nabla Y_\beta^L$
defined in \eqref{eq:green}. More precisely,
\[
 G_{\delta t}(\widetilde X_{t_n}^p-\widetilde X_{t_n}^q)
 =
 \sum_{\boldsymbol\ell\in\mathbb Z^3}
 \nabla Y_\beta(\widetilde X_{t_n}^p
                -\widetilde X_{t_n}^q+L\boldsymbol\ell).
\]
Thus, owing to the periodic boundary conditions, particle $p$
interacts with all periodic copies of particle $q$, located at
$\widetilde X_{t_n}^q-L\boldsymbol\ell$,
$\boldsymbol\ell\in\mathbb Z^3$.

To avoid evaluating this infinite sum for each pair of particles,
we employ Ewald summation \cite{SalinCaillol2000}. The idea is
to decompose the interaction into a short-range part, which
retains the singularity of the original kernel but decays rapidly
with distance, and a smooth long-range part, whose Fourier
coefficients decay rapidly.

More precisely, for $a>0$ and $\beta^2=k^2+\epsilon/\delta t$,
we write the periodic Yukawa potential in \eqref{eq:green} as
\begin{equation}\label{eq:ewald-pot}
 Y_\beta^L(\mathbf x)
 =\sum_{\boldsymbol\ell\in\mathbb Z^3}
 U_a(\mathbf x+L\boldsymbol\ell)
 +\frac{1}{L^3}\sum_{\mathbf j\in\mathbb Z^3}
 b_a(\omega_{\mathbf j})e^{i\omega_{\mathbf j}\cdot\mathbf x},
\end{equation}
where, with $r=|\mathbf x|>0$,
\[
 U_a(\mathbf x)=\frac{1}{8\pi r}\sum_{\pm}
 e^{\pm\beta r}\operatorname{erfc}
 \Big(ar\pm\frac{\beta}{2a}\Big),
 \quad
 b_a(\omega)=
 \frac{e^{-(|\omega|^2+\beta^2)/(4a^2)}}
 {|\omega|^2+\beta^2}.
\]
Here $\operatorname{erfc}$ denotes the complementary error
function, and $a$ controls the relative computational costs
of the two sums.

Taking the gradient of \eqref{eq:ewald-pot} and using
\eqref{eq:rhohat_empirical}, we obtain
\begin{equation}\label{eq:ewald-pair}
\begin{aligned}
 \frac{M_0}{P}\sum_{q\ne p}
 G_{\delta t}(\widetilde X_{t_n}^p-\widetilde X_{t_n}^q)=\;&\frac{M_0}{P}\sum_{q\ne p}
 \sum_{\boldsymbol\ell\in\mathbb Z^3}
 \nabla U_a(\widetilde X_{t_n}^p
             -\widetilde X_{t_n}^q+L\boldsymbol\ell)\\
 &+\operatorname{Re}\sum_{\mathbf j\in\mathbb Z^3}
 i\omega_{\mathbf j}b_a(\omega_{\mathbf j})
 \mathcal F_{\mathbf j}[\widetilde\rho_n]\,
 e^{i\omega_{\mathbf j}\cdot\widetilde X_{t_n}^p}.
\end{aligned}
\end{equation}
Since $\nabla U_a$ decays rapidly, we evaluate the short-range term in
\eqref{eq:ewald-pair} by direct summation over $q\ne p$ and
$\boldsymbol\ell\in\mathbb Z^3$ satisfying
$|\widetilde X_{t_n}^p-\widetilde X_{t_n}^q+L\boldsymbol\ell|<r_{\rm cut}$,
where $r_{\rm cut}$ is the truncation radius.
For the long-range interaction, the exponential decay of
$b_a(\omega_{\mathbf j})$ allows us to retain only a finite
number of Fourier modes. We compute
$\mathcal F_{\mathbf j}[\widetilde\rho_n]$ by a type-1 NUFFT,
multiply it by $i\omega_{\mathbf j}b_a(\omega_{\mathbf j})$,
and evaluate the resulting Fourier sum at all particle positions
by a type-2 NUFFT. 

Increasing $a$ reduces the number of particle pairs involved
in the short-range interaction but requires more Fourier modes
to resolve the long-range interaction.
For instance, in the three-dimensional experiments of
Subsection~\ref{202611102}, we choose
$a=3.25$, $r_{\rm cut}=6/a$ and retain the Fourier modes
$|\mathbf j|_\infty\le50$. We use the same truncation
parameters for $H=32$ and $H=64$.

We emphasize that the truncation in physical space removes
only the rapidly decaying tail of the short-range interaction
and leaves its singularity at the origin unchanged.

\end{document}